\documentclass[11pt,reqno]{amsart}
\usepackage[T1]{fontenc}
\usepackage{lmodern,amsmath,amssymb,mathtools,microtype,mathrsfs}
\usepackage[a4paper,margin=28mm]{geometry}
\usepackage{enumitem,booktabs}
\usepackage[colorlinks=true,linkcolor=blue,citecolor=blue,urlcolor=blue]{hyperref}
\numberwithin{equation}{section}
\newtheorem{theorem}{Theorem}[section]
\newtheorem{proposition}[theorem]{Proposition}
\newtheorem{lemma}[theorem]{Lemma}
\newtheorem{corollary}[theorem]{Corollary}
\newtheorem*{citedtheorem}{Theorem}
\newtheorem*{citedproposition}{Proposition}
\theoremstyle{definition}
\newtheorem{definition}[theorem]{Definition}
\theoremstyle{remark}
\newtheorem{remark}[theorem]{Remark}
\newcommand{\R}{\mathbb R}
\newcommand{\C}{\mathbb C}
\newcommand{\CP}{\mathbb{CP}}
\newcommand{\SU}{\operatorname{SU}}
\newcommand{\Sp}{\operatorname{Sp}}
\newcommand{\Lie}{\mathcal L}
\newcommand{\cE}{\mathcal E}
\newcommand{\cD}{\mathcal D}
\newcommand{\cL}{\mathcal L}
\newcommand{\cN}{\mathcal N}
\newcommand{\cF}{\mathcal F}
\newcommand{\cG}{\mathcal G}
\newcommand{\cK}{K}
\newcommand{\vol}{\operatorname{vol}}
\newcommand{\Id}{\operatorname{Id}}
\DeclareMathOperator{\im}{im}
\DeclareMathOperator{\End}{End}
\DeclareMathOperator{\Diff}{Diff}
\newcommand{\ex}{\mathrm{ex}}
\newcommand{\Hh}{\mathcal H}
\newcommand{\ip}[2]{\langle #1,#2\rangle}
\newcommand{\norm}[1]{\lVert #1\rVert}
\newcommand{\fullform}[1]{\tfrac13d\bigl(D\Hh_3(\rho_0)[d(D\Hh_4(S_0)[#1])]\bigr)+4#1}
\newcommand{\fullvolume}[1]{\tfrac12\omega_0^2\wedge D\Hh_4(S_0)[#1]-\tfrac16d(D\Hh_4(S_0)[#1])\wedge\widehat\rho_0}

\allowdisplaybreaks[2]
\title[Nearly K\"ahler structures for near-equal weights]{Nearly K\"ahler structures on weighted projective three-spaces with near-equal weights}
\author{Yuanbo Zhou}
\address{Zhejiang University}
\email{hengfuzhou128@gmail.com}
\date{November 14, 2026}
\hypersetup{
  pdfauthor={Yuanbo Zhou},
  pdftitle={Nearly K\"ahler structures on weighted projective three-spaces with near-equal weights},
  pdfsubject={Nearly Kahler geometry and orbifold deformation theory},
  bookmarksnumbered=true
}
\newcommand{\Z}{\mathbb Z}
\newcommand{\PP}{\mathbb P}
\newcommand{\Spin}{\operatorname{Spin}}
\begin{document}
\begin{abstract}
We construct nearly K\"ahler structures on weighted projective
three-spaces with near-equal weights. For  primitive positive
integral weights $a\le b\le c\le d$ sufficiently close to one another,
the  effective orbifold $\PP(a,b,c,d)$ admits such a
structure if and only if $a+d=b+c$. 

We determine the cone holonomy and continuous symmetry of the
constructed structures. For weights in a smaller near-equal
neighborhood, we prove infinitesimal and local rigidity on each
fixed orbifold. We also establish volume asymptotics,
curvature bounds and Gromov--Hausdorff limits.
\end{abstract}

\maketitle
\setcounter{tocdepth}{1}
\begingroup\small\tableofcontents\endgroup
\section{Introduction}\label{sec:introduction}

Nearly K\"ahler geometry in dimension six relates special
holonomy to Einstein metrics and spin geometry. A nearly
K\"ahler structure is a positive $\SU(3)$-structure
$(\omega,\rho,\widehat\rho)$ satisfying
\begin{equation}\label{eq:nk}
 d\omega=3\rho,\qquad d\widehat\rho=-2\omega^2.
\end{equation}
Its induced metric $g$ and almost complex structure $J$ satisfy
$\operatorname{Ric}(g)=5g$ (scalar curvature $30$), and $(g,J)$ carries
real Killing spinors with Killing constant $\pm\tfrac12$; see
\cite{Grunewald} and \cite[Section~2]{Foscolo}. The corresponding
Riemannian cone has metric and three-form
\[
 g_C=dr^2+r^2g,\qquad
 \varphi=r^2\,dr\wedge\omega+r^3\rho.
\]
Equations \eqref{eq:nk} make $\varphi$ a torsion-free
$G_2$-structure. Thus constructing nearly K\"ahler structures
also produces positive Einstein metrics and links of Riemannian
cones with holonomy contained in $G_2$.

\subsection{Main results}
For positive integers $w=(a,b,c,d)$ with $\gcd(a,b,c,d)=1$, write
\[
 X_w=\PP(a,b,c,d)=S^7/S^1_w,\qquad
 e^{it}\cdot(z_1,z_2,z_3,z_4)
 =(e^{iat}z_1,e^{ibt}z_2,e^{ict}z_3,e^{idt}z_4).
\]
Here $S^7\subset\C^4$ is the unit sphere and
$S^1_w=\{\operatorname{diag}(e^{iat},e^{ibt},e^{ict},e^{idt}):t\in\R\}
\subset\mathrm U(4)$. The circle action is effective and locally free,
equipping $X_w$ with an effective orbifold structure. A smooth
differential form on the orbifold means one whose lifts to orbifold
charts are smooth and invariant under the local isotropy groups.

Begin with the ordinary Hopf projection $\pi:S^7\to M=\CP^3$, whose
circle action is generated by $H$. Let $\widetilde T_1$ and
$\widetilde T_2$ be the infinitesimal generators on $S^7$ of the
commuting circles
\[
 \{\operatorname{diag}(e^{is},1,1,e^{-is}):s\in\R\},\qquad
 \{\operatorname{diag}(1,e^{it},e^{-it},1):t\in\R\},
\]
which generate the two-torus
\[
 K=\{\operatorname{diag}(e^{is},e^{it},e^{-it},e^{-is}):s,t\in\R\}
 \subset\Sp(2),
\]
where $\Sp(2)$ preserves $dz_1\wedge dz_4-dz_2\wedge dz_3$. For
$v=(x,y)\in\R^2$, write $\|v\|_\infty=\max(|x|,|y|)$ and set
\[
 H_v=H+x\widetilde T_1+y\widetilde T_2,
\]
whose four rotation weights are $(1+x,1+y,1-y,1-x)$. For
$\|v\|_\infty<1$, $H_v$ defines a nonsingular one-dimensional
foliation $\mathcal F_v$ on $S^7$. A transverse nearly K\"ahler
structure consists of basic forms inducing a positive $\SU(3)$-structure
on $TS^7/\R H_v$ and satisfying \eqref{eq:nk} with the basic
differential; see Definitions~\ref{def:transverse-su3} and
\ref{def:transverse-nk}.

\begin{theorem}\label{thm:main}
There exists $\delta\in(0,1/2)$ such that, for every
$v=(x,y)\in\R^2$ with $\|v\|_\infty<\delta$, the foliated sphere
$(S^7,\mathcal F_v)$ admits a smooth transverse nearly K\"ahler
structure. The structure is invariant under the Hopf circle and $K$.
At $v=0$, it is the lift of the homogeneous nearly K\"ahler structure
on $\CP^3$.
\end{theorem}

The weights in this family satisfy $a+d=b+c$. For such ordered weights, write
\begin{equation}\label{intro:eq:parameters}
 \mu=\frac{a+d}{2}=\frac{b+c}{2},\qquad
 v=\left(\frac{a-d}{a+d},\frac{b-c}{b+c}\right).
\end{equation}
Then $\mu H_v$ generates the weighted circle $S^1_w$, and
$\|v\|_\infty=(d-a)/(d+a)$.

\begin{samepage}
\begin{theorem}\label{thm:near}
Let $\delta$ be as in Theorem~\ref{thm:main}, and let
$w=(a,b,c,d)$ be primitive positive integral weights with
$a\le b\le c\le d$ satisfying
\[
 \frac{d-a}{d+a}<\delta.
\]
Then $X_w$ admits a smooth nearly K\"ahler structure satisfying
\eqref{eq:nk} if and only if $a+d=b+c$. In this case, the
transverse structures in Theorem~\ref{thm:main} descend to $X_w$.
Each resulting structure is invariant under the effective action
of the two-dimensional torus $K/(K\cap S^1_w)$ on $X_w$.
\end{theorem}
\end{samepage}

\begin{corollary}\label{cor:paired-near}
There exists $\delta_0>0$ such that, for every pair of coprime
positive integers $a,b$ with
$\left|\frac ab-1\right|<\delta_0$, $\PP(a,a,b,b)$
admits an orbifold nearly K\"ahler structure.
The structure is invariant under the diagonal $\SU(2)$-action on
$\C^2\oplus\C^2$ and the $S^1$-action induced by rotation of the first
summand.
\end{corollary}

The restriction
$\delta<1/2$ is not
an explicit estimate for the analytic construction. The necessary
condition follows from a global algebraic result.

\begin{remark}
Although the proofs presented here do not specify explicit values
for $\delta$ and $\delta_0$ in Theorem~\ref{thm:near} and Corollary~\ref{cor:paired-near} respectively, estimates obtained with AI assistance
at each stage of the proof allow us to take
\[
 \delta=\frac{103}{4000},
 \qquad
 \delta_0=\frac{6574}{103287}.
\]
We have since constructed nearly K\"ahler structures on every $X_w$
with $a+d=b+c$ and are now writing up the proof.
\end{remark}

\begin{theorem}
\label{thm:global-summary}
Let $w=(a,b,c,d)$ be primitive positive integral weights with
$a\le b\le c\le d$. The orbifold $X_w$ admits a smooth
$\SU(3)$-structure, with no prescribed orientation, if and only if
\[
 a+d=b+c\qquad\text{or}\qquad d=a+b+c.
\]
\end{theorem}
See Theorem~\ref{spin:thm:classification}. The second alternative
cannot occur sufficiently near equal weights, since it gives $d\ge3a$.

The topology of $X_w$ is useful in studying its holonomy.
We write $|X_w|$ for the underlying topological space of $X_w$.
Let $\operatorname{Sing}(X_w)$ be the set of points with nontrivial
local isotropy group, and write
\[
 (X_w)_{\mathrm{reg}}
 =|X_w|\setminus\operatorname{Sing}(X_w)
\]
for the regular locus, regarded as a smooth manifold. For a point
$p=[z_1:z_2:z_3:z_4]\in X_w$, define
$A(p)=\{i\in\{1,2,3,4\}:z_i\ne0\}$.
For a positive integer $m$, let
\[
 \mu_m=\{\zeta\in S^1:\zeta^m=1\}.
\]

We use $\pi_1^{\mathrm{orb}}(X_w)$ and
$H^*_{\mathrm{orb}}(X_w;\Z)$ for the fundamental group and
cohomology of the orbifold classifying space.
Let $I$ be the standard integrable complex structure on $X_w$,
and put
\[
 u=c_1(\mathcal O_{X_w}(1))
 \in H^2_{\mathrm{orb}}(X_w;\Z),
\]
where $\mathcal O_{X_w}(1)$ is the orbifold hyperplane line bundle.
We write $\chi_{\mathrm{ES}}$ for the Euler--Satake characteristic
and $\chi(|X_w|)$ for the ordinary topological Euler characteristic.

\begin{proposition}
\label{intro:topology}
Let $w=(w_1,w_2,w_3,w_4)=(a,b,c,d)\ne(1,1,1,1)$ be
primitive positive integral weights. Then
\[
 \pi_1^{\mathrm{orb}}(X_w)=\pi_1(|X_w|)=0,
 \qquad H^2(|X_w|;\R)\cong\R.
\]
The local isotropy group at $p=[z_1:z_2:z_3:z_4]$ is
\[
 \mu_{\gcd(w_i:i\in A(p))}.
\]
If either relation in Theorem~\ref{thm:global-summary} holds, then
\[
 \operatorname{codim}_{\R}\operatorname{Sing}(X_w)\ge4,
 \qquad \pi_1((X_w)_{\mathrm{reg}})=0.
\]

In degrees at most six, $H^*_{\mathrm{orb}}(X_w;\Z)=\Z[u]$,
where $u$ has degree two. The characteristic classes satisfy
\[
 c(TX_w,I)=\prod_{i=1}^4(1+w_i u),
 \qquad
 p_1(TX_w)=\left(\sum_{i=1}^4w_i^2\right)u^2,
\]
where the Chern-class identity is read in degrees at most six.
Moreover, with orbifold integration and the orientation induced by $I$,
\[
 \int_{X_w}u^3=\frac1{abcd},
 \qquad
 \chi_{\mathrm{ES}}(X_w)=\sum_{i=1}^4\frac1{w_i},
 \qquad
 \chi(|X_w|)=4.
\]
\end{proposition}
The proof is in Section~\ref{sup:topology}.

The next result applies to any nearly K\"ahler structure on $X_w$
satisfying \eqref{eq:nk}, whenever one exists. Write
$C(X_w)=(0,\infty)\times X_w$ for the punctured cone, with regular
locus $C(X_w)_{\mathrm{reg}}=(0,\infty)\times(X_w)_{\mathrm{reg}}$,
and let $\operatorname{Hol}_{\mathrm{orb}}$ and $\operatorname{Hol}^0$
denote the  orbifold and restricted holonomy groups
(Definition~\ref{sup:holonomy-definition}).

\begin{samepage}
\begin{theorem}[Cone holonomy]\label{intro:holonomy}
Let $X_w$ carry a nearly K\"ahler structure satisfying \eqref{eq:nk},
with metric $g$. Its punctured cone, with metric $g_C=dr^2+r^2g$,
satisfies
\[
 \operatorname{Hol}(g_C|_{C(X_w)_{\mathrm{reg}}})
 =\operatorname{Hol}_{\mathrm{orb}}(g_C)=G_2.
\]
For every nonempty connected open subset
$U\subset C(X_w)_{\mathrm{reg}}$,
$\operatorname{Hol}^0(g_C|_U)=G_2$.
\end{theorem}
\end{samepage}
See Theorem~\ref{sup:cone-holonomy}.

Near equal weights, the constructed metrics have a spectral gap.
Let $g$ be one of the nearly K\"ahler metrics on $X_w$ obtained in
Theorem~\ref{thm:near}, with almost complex structure $J$. Let
$\mathscr E(X_w)$ be the space of primitive coclosed real $(1,1)$-forms,
and let $\mathscr T(X_w)$ be the space of smooth trace-free
divergence-free symmetric two-tensors. Write $\Delta=dd^*+d^*d$ for the
Hodge Laplacian and $\Delta_E=\nabla^*\nabla-2\mathring R=\Delta_L-10$
for the Einstein operator on symmetric two-tensors, with the curvature
and Laplacian conventions of Section~\ref{sup:spectrum-section}.

\begin{theorem}\label{intro:spectrum}
Let $\delta$ be as in Theorem~\ref{thm:main}. There is
$\delta_*\in(0,\delta]$ such that each metric on $X_w$ constructed
in Theorem~\ref{thm:near} whose parameter $v$ in
\eqref{intro:eq:parameters} satisfies $\|v\|_\infty<\delta_*$ has the
following properties.
\begin{enumerate}[label=\textup{(\roman*)}]
\item On primitive coclosed real $(1,1)$-forms,
\[
 \operatorname{Spec}(\Delta|_{\mathscr E(X_w)})\cap(0,12]
 =\varnothing.
\]
The space of real harmonic two-forms is one-dimensional and consists
of primitive $(1,1)$-forms.
\item On $\mathscr T(X_w)$,
\[
 \operatorname{Spec}(\Delta_E)\cap(-\infty,0)=\{-4\},\qquad
 \dim\ker(\Delta_E+4)=1,\qquad \ker\Delta_E=0.
\]
The negative eigenspace consists of the tensors $-\eta(J\cdot,\cdot)$
for harmonic two-forms $\eta$.
\end{enumerate}
\end{theorem}
See Section~\ref{sup:spectrum-section}.

\begin{corollary}[Infinitesimal and local rigidity]
\label{intro:rigidity}
\label{intro:local-rigidity}
Let $(\omega,\rho,\widehat\rho)$ be a nearly K\"ahler structure on
$X_w$ in Theorem~\ref{intro:spectrum}. Every variation
$(\dot\omega,\dot\rho,\dot{\widehat\rho})$ tangent to the space of
positive $\SU(3)$-structures and satisfying
\[
 d\dot\omega=3\dot\rho,\qquad
 d\dot{\widehat\rho}=-4\omega\wedge\dot\omega
\]
has the form
\[
 (\dot\omega,\dot\rho,\dot{\widehat\rho})
 =(\Lie_V\omega,\Lie_V\rho,\Lie_V\widehat\rho)
\]
for a smooth orbifold vector field $V$ on $X_w$.
Thus the structure is infinitesimally rigid modulo diffeomorphisms.

For every integer $k\ge6$ and $0<\alpha<1$, every sufficiently
$C^{k,\alpha}$-close smooth nearly K\"ahler structure
$(\omega',\rho',\widehat\rho')$ on $X_w$, satisfying
\eqref{eq:nk} and inducing the same orientation, satisfies
\[
 (\omega',\rho',\widehat\rho')
 =(f^*\omega,f^*\rho,f^*\widehat\rho)
\]
for an orbifold diffeomorphism $f:X_w\to X_w$ isotopic to the
identity. Thus the structure is locally rigid modulo diffeomorphisms.
\end{corollary}

We denote by $\operatorname{Isom}(X_w,g)$ the group of orbifold
diffeomorphisms $f:X_w\to X_w$ satisfying $f^*g=g$, and by
$\operatorname{Isom}_0(X_w,g)$ its identity component. The
cohomogeneity of a group action is the codimension of its principal
orbits. A torus action is effective if only the identity acts trivially
on all of $X_w$, and isometric if every element acts by an isometry.
Motivated by Madnick's question on the existence of compact simply
connected nearly K\"ahler six-manifolds of cohomogeneity two
\cite[p.~2, introduction, 2017 author version]{sup:Madnick}, we study
the continuous symmetry of the nearly K\"ahler orbifolds $X_w$.

\begin{theorem}\label{intro:symmetry}
Let $w=(a,b,c,d)$ be primitive positive integral weights with
$a\le b\le c\le d$, and let $g$ be a nearly K\"ahler metric on $X_w$.
\begin{enumerate}[label=\textup{(\roman*)}]
\item Every effective isometric torus acting on $(X_w,g)$ has dimension
at most two, and every effective isometric two-torus has exactly four
fixed points, all isolated.
\item If $w\ne(1,1,1,1)$, then
\[
 \dim\operatorname{Isom}_0(X_w,g)\le 4.
\]
\item Suppose further that $g$ is one of the nearly K\"ahler metrics
constructed in Theorem~\ref{thm:near}, with $w\ne(1,1,1,1)$ and
$d/a<3/2$. If $a<b<c<d$, then $\operatorname{Isom}_0(X_w,g)\cong T^2$,
acting with cohomogeneity four. If some weights coincide, the relation
$a+d=b+c$ implies that either $a<b=c<d$ or $a=b<c=d$, and
\[
\operatorname{Isom}_0(X_w,g)\cong
\begin{cases}
 \mathrm U(2),&a<b=c<d,\quad a\text{ odd},\\
 \mathrm{SO}(3)\times S^1,&a<b=c<d,\quad a\text{ even},\\
 \mathrm U(2),&a=b<c=d,\quad a+c\text{ odd},\\
 \mathrm{SO}(3)\times S^1,&a=b<c=d,\quad a+c\text{ even},
\end{cases}
\]
acting with cohomogeneity two in each case.
\end{enumerate}
\end{theorem}

More generally, Remark~\ref{sup:cohomogeneity-two-madnick} shows that
Madnick's local classification \cite{sup:Madnick} extends to complete
connected effective nearly K\"ahler six-orbifolds without boundary
satisfying \eqref{eq:nk}: any closed connected Lie group acting
effectively with cohomogeneity two and preserving the nearly K\"ahler
structure has Lie algebra isomorphic to $\mathfrak{su}(2)\oplus\mathfrak u(1)$
(equivalently, is a finite central quotient of $\SU(2)\times\mathrm U(1)$).
In particular, the paired-weight examples $\PP(a,a,b,b)$ and the
other repeated-weight examples in Theorem~\ref{intro:symmetry} realize
this symmetry algebra.

Acharya and Witten noted in \cite{AW} that $\PP(a,a,b,b)$ appears not
to be a twistor space; we prove that no nontrivially weighted
projective three-space is orbifold-diffeomorphic to a Riemannian
twistor space.

\begin{theorem}
\label{thm:twistor-summary}
\label{intro:twistor-obstructions}
The orbifold $X_w$ is orbifold-diffeomorphic to the
Riemannian twistor sphere bundle of an oriented effective Riemannian
four-orbifold without boundary if and only if $w=(1,1,1,1)$.
\end{theorem}
The proof is in Section~\ref{sec:twistor}. This permits either orientation
and any change of almost complex structure in the proposed identification.

We next describe the metric geometry of the constructed examples.
Let $(\omega_v,\rho_v,\widehat\rho_v)$ be the family of positive
$\SU(3)$-structures on $M=\CP^3$ used in either construction (from
Sections~\ref{sec:analytic} and~\ref{sec:direct}, outlined below);
see \eqref{eq:descent-equations}. Write $g_v$ for its induced
metric and $\nu_v=\tfrac16\omega_v^3$ for its volume form.
For integral weights $w$, let $g_w$ be the nearly K\"ahler metric
on $X_w$ obtained in Theorem~\ref{thm:near}. Put
\[
 h_1=|z_1|^2-|z_4|^2,\qquad h_2=|z_2|^2-|z_3|^2,
 \qquad k_v=1+xh_1+yh_2,
\]
which descend from $S^7$ to $M$ by the Hopf projection.

\begin{theorem}\label{intro:metric-degeneration}
For either construction and integral weights sufficiently near equal
weights, the volume and diameter satisfy
\begin{align*}
 V_w:=\operatorname{Vol}(X_w,g_w)
 &=\frac1\mu\int_M\frac{\nu_v}{k_v}
 =\frac{2\pi^3}{3\mu}\bigl(1+O(\|v\|_\infty^2)\bigr),\\
 \operatorname{diam}(X_w,g_w)
 &=\frac\pi{\sqrt2}+O(\|v\|_\infty),
\end{align*}
uniformly in the weights.
\end{theorem}
Sections~\ref{geo:sec:volume} and~\ref{geo:sec:diameter} give the
exact integration formula, the parameter symmetries, and the
comparison estimates used here.

We describe the Gromov--Hausdorff limits via closed subgroups of the
diagonal torus. Let $\alpha=\operatorname{Im}\sum_{j=1}^4\overline z_j\,dz_j$
be the standard Hopf connection on $S^7$, put
$\widetilde T=\{\operatorname{diag}(u_1,u_2,u_3,u_4):u_i\in S^1,\ u_1u_4=u_2u_3\}$,
and let $G_0=\alpha^2+\pi^*g_0$ on $S^7$.

\begin{theorem}[Gromov--Hausdorff limits]\label{intro:GH}
Let $w_j\ne(1,1,1,1)$ be primitive positive integral weights
satisfying $a_j+d_j=b_j+c_j$ and $v_j\to0$.
After passing to a subsequence, the weighted circles $S^1_{w_j}$
converge as closed subsets to a subtorus $L\subset\widetilde T$
containing the Hopf circle, and
\[
 (X_{w_j},g_{w_j})\longrightarrow(S^7,G_0)/L
\]
in Gromov--Hausdorff distance. The subtorus $L$ has dimension
two or three.
\end{theorem}
Section~\ref{geo:sec:GH} identifies the limiting subtori and
proves the metric comparison. Along every such sequence the volumes
tend to zero and the diameters tend to $\pi/\sqrt2$.

The following estimates apply beyond the construction whenever
metrics with the stated properties exist.

\begin{theorem}
\label{intro:metric-bounds}
\label{intro:curvature}
Let $g$ be an orbifold metric on $X_w$ satisfying
$\operatorname{Ric}(g)\ge5g$, and put $M_w=\max_iw_i$. Then
\[
 0<\operatorname{Vol}(X_w,g)\le\frac{16\pi^3}{15M_w},\qquad
 \operatorname{diam}(X_w,g)\le\pi.
\]
With the real four-index curvature norm
$|\operatorname{Rm}(g)|^2=\sum_{i,j,k,l=1}^6 R_{ijkl}^2$,
\[
 \sup_{X_w}|\operatorname{Rm}(g)|^3
 \ge 4M_w\sum_{i=1}^4\frac1{w_i}.
\]
If $g$ is nearly K\"ahler and an effective two-torus preserves its
 structure, then also
\[
 \operatorname{diam}(X_w,g)\ge\frac\pi{\sqrt{24}}.
\]
\end{theorem}
In particular, suppose nearly K\"ahler metrics exist along
a sequence of weights with
\[
 \frac{\max_iw_i}{\min_iw_i}\longrightarrow\infty.
\]
Then their Riemann and Weyl curvature tensors are unbounded.

\begin{corollary}\label{intro:constructed-bounds}
By Theorem~\ref{thm:near}, the effective action of
$K/(K\cap S^1_w)$ preserves the  nearly K\"ahler structure. Thus
every nearly K\"ahler metric $g_w$ obtained in Theorem~\ref{thm:near}
satisfies
\[
 0<\operatorname{Vol}(X_w,g_w)
 \le\frac{16\pi^3}{15M_w},
 \qquad
 \frac{\pi}{\sqrt{24}}
 \le\operatorname{diam}(X_w,g_w)\le\pi,
\]
where $M_w=\max_iw_i$.
\end{corollary}

\subsection{Motivation from \texorpdfstring{$M$}{M}-theory}\label{intro:sec:motivation}

The original motivation for this work comes from Bobby Acharya and
Edward Witten's construction of local models of chiral matter in
$M$-theory \cite{AW}. The construction singles out the weighted projective spaces
$\PP(p,p,q,q)$ and predicts a conical metric with holonomy contained
in $G_2$, which can be reduced to a nearly K\"ahler structure on $\PP(p,p,q,q)$. Constructing that metric is the starting
point of our work.

To understand the role of $\PP(p,p,q,q)$ in this
construction, suppose first that $p,q>1$ are coprime.
The orbifold $\PP(p,p,q,q)$ has two disjoint singular
loci
\[
 L_p=\{[z_1:z_2:0:0]\},\qquad
 L_q=\{[0:0:z_3:z_4]\},
\]
each diffeomorphic to $\CP^1$ as a smooth manifold,
with isotropy groups $\Z_p$ and $\Z_q$, respectively.
The punctured cone over $\PP(p,p,q,q)$ therefore has two
three-dimensional singular strata $C(L_p)$ and $C(L_q)$,
with transverse singularities of types $A_{p-1}$ and $A_{q-1}$,
respectively. Their closures meet at the cone vertex.

In $M$-theory, a three-dimensional locus of transverse
$A_{n-1}$ singularities supports gauge fields with Lie
algebra $\mathfrak{su}(n)$. Thus the two singular loci
give rise to $\SU(p)$ and $\SU(q)$ gauge symmetries.
In the description of the cone as a family of
four-dimensional spaces over $\R^3$, the two
singularities merge at the origin to form an
$A_{p+q-1}$ singularity. Using duality with the heterotic string and a local
analysis of the Dirac equation, Acharya and Witten
\cite[Sections~2.1--2.3]{AW} predict that this
enhancement gives rise to a chiral multiplet localized
at the cone vertex, transforming in the bifundamental
representation $\C^p\otimes(\C^q)^*$ of
$\SU(p)\times\SU(q)$ or its conjugate.

To see how the two singularities merge, consider
the following family of complex surfaces in $\C^3$,
\begin{equation}\label{eq:motivation-unfolding}
 xy=(z-q\zeta)^p(z+p\zeta)^q,\qquad \zeta\in\C.
\end{equation}
For $\zeta\ne0$, the surface has two singular points
at $(0,0,q\zeta)$ and $(0,0,-p\zeta)$, of types
$A_{p-1}$ and $A_{q-1}$, respectively.
As $\zeta$ tends to zero, the two singular points
merge at the origin, where the limiting surface
$xy=z^{p+q}$ has an $A_{p+q-1}$ singularity.

In the hyper-K\"ahler construction of Acharya and
Witten, one also allows the K\"ahler class to vary,
introducing an additional real parameter $t$.
This gives a family of four-dimensional spaces
parametrized by
\[
 (\zeta,t)\in\C\times\R\cong\R^3.
\]
For coprime $p,q$, Acharya and Witten \cite[Section~2.2]{AW}
identify the total space $\mathcal X$ of this family with the
cone over $\PP(p,p,q,q)$. Writing $o$ for the vertex, we have
\[
 \mathcal X\setminus\{o\}\cong C(Y_{p,q}),\qquad
 Y_{p,q}=S^7/S^1_{(p,p,q,q)}\cong\PP(p,p,q,q).
\]
We regard the link as a real orbifold with its effective quotient
structure.

More recently, Cveti\v c, Donagi, Heckman, H\"ubner
and Torres \cite[Section~4.2]{phys:CDHHT} used the
same cones $C(Y_{p,q})$ to study global symmetries
and anomaly inflow in four-dimensional theories of
chiral matter. The existence of conical metrics with
holonomy $G_2$ on these cones was conjectured in
their work.

For coprime $p,q>1$ with $|p/q-1|<\delta_0$,
Corollary~\ref{cor:paired-near}, proved in Section~\ref{sec:descent},
gives a nearly K\"ahler metric on $Y_{p,q}$. In
Section~\ref{sup:sec:cone-holonomy} we show that the resulting cone
has holonomy exactly $G_2$ (Theorem~\ref{sup:cone-holonomy}) and
that its two singular strata $C(L_p)$ and $C(L_q)$ are associative.

The generalization of $\PP(a,a,b,b)$ leads naturally to $X_w=\PP(a,b,c,d)$. The additional condition $a+d=b+c$ used in this paper has a spinorial interpretation; see Section~\ref{sec:global}.

This extension is also motivated
by supersymmetric solutions of type IIA supergravity in which a
six-dimensional weighted projective space forms the internal
geometry. Conti--Macpherson construct such solutions by weighted
circle reduction and identify
\[
 a+d=b+c
\]
as one of the conditions under which the reduction preserves
supersymmetry \cite[(3.36), (4.21)]{CM}. Thus the relation used
in our construction also occurs in a concrete physical construction
of anti-de Sitter backgrounds. In a supersymmetric circle reduction, $a+d=b+c$ allows
the corresponding supersymmetry parameter to descend to the
quotient.

The sine-cones of nearly K\"ahler six-manifolds
\cite[Section~3]{phys:BM} also occur in Freund--Rubin
compactifications \cite[Section~3]{phys:ADHL}.
In massive type IIA supergravity, nearly K\"ahler structures are used in
both $\mathrm{AdS}_4$ compactifications
\cite[Section~4]{LT}, \cite[Section~2]{phys:KLT} and the consistent
truncation of Terrisse and Tsimpis \cite[Section~3]{phys:TT}.

\subsection{Outline of the construction}

The main idea of our proof is to deform a transverse nearly
K\"ahler structure together with its underlying foliation.
While revising this paper, we learned that Gavin Ball had
independently arrived at the same idea for transverse
nearly parallel $G_2$-structures \cite[Definition~2.1 and Theorem~A]{Ball}.
In both settings, basic forms define the structure on the normal
bundle and satisfy the corresponding equations with respect to the
basic differential. Ball varies a circle foliation on $\SU(3)$
to study bifurcation at the squashed structure on the
Aloff--Wallach space $N_{1,1}$,
while we vary the Hopf foliation on $S^7$ to construct nearly
K\"ahler structures on weighted projective spaces.

More generally, given a foliation admitting a transverse
nearly K\"ahler structure, one may ask which deformations
of the foliation admit a corresponding deformation of the
transverse nearly K\"ahler structure. We are currently
investigating this question in greater generality.

In the present setting, we start with the Hopf foliation
on $S^7$, equipped with the transverse nearly K\"ahler
structure obtained by pulling back the homogeneous nearly
K\"ahler structure $(\omega_0,\rho_0,\widehat\rho_0)$
on $M=\CP^3$. We deform the Hopf foliation by replacing
its generator $H$ with
\[
 H_v=H+x\widetilde T_1+y\widetilde T_2,
 \qquad v=(x,y)\in\R^2.
\]
Our aim is to deform the transverse nearly K\"ahler
structure along this two-parameter family of foliations.

The choice of these deformations is motivated by the
observation that, whenever $a+d=b+c$, the generator of
the weighted circle action can be written as $\mu H_v$,
where $\mu$ and $v$ are given by \eqref{intro:eq:parameters}.
Moreover, the vector fields $\widetilde T_1,\widetilde T_2$
project to infinitesimal automorphisms $T_1,T_2$ of the
homogeneous nearly K\"ahler structure on $M$. Thus the
pullbacks of the homogeneous nearly K\"ahler forms remain
invariant under the flow of $H_v$, although they are
generally no longer horizontal with respect to $H_v$.
Writing $T_v=xT_1+yT_2$, we have
\[
 \iota_{H_v}\pi^*\beta=\pi^*(\iota_{T_v}\beta)
\]
for every differential form $\beta$ on $M$.

The Hopf connection $\alpha$ satisfies
$\alpha(H_v)=k_v>0$. Hence the fixed distribution
$\ker\alpha$ is transverse to every $H_v$. Given a
$K$-invariant form $\beta$ on $M$, there is a unique form
on $S^7$ which agrees with $\pi^*\beta$ on $\ker\alpha$
and annihilates $H_v$, namely
\[
 P_v\beta=\pi^*\beta
 -k_v^{-1}\alpha\wedge\pi^*(\iota_{T_v}\beta).
\]
This form is invariant under the Hopf circle and $K$, and
is therefore basic for $H_v$. In this way we identify the
normal bundle $TS^7/\R H_v$ with $\pi^*TM$ and preserve
all the algebraic relations defining an $\SU(3)$-structure.
Writing $\pi^*F=d\alpha$, we obtain
\[
 dP_v\beta=P_vd_v\beta,\qquad
 d_v\beta=d\beta-k_v^{-1}F\wedge\iota_{T_v}\beta
\]
(Lemma~\ref{lem:transport}). In particular, $d_v^2=0$ on $K$-invariant forms
$\Omega^\bullet(M)^K$, and $d_v-d$ is a zeroth-order
operator of size $O(\|v\|_\infty)$.

We have thus reduced the problem to solving the nearly
K\"ahler equations on a fixed compact manifold with a
varying differential. Writing $R$ for the three-form and
$S=\tfrac12\omega^2$, the nearly K\"ahler equations become
\[
 d_v\omega=3R,\qquad d_v\widehat R=-4S.
\]
In particular, both $R$ and $S$ must be $d_v$-exact.
We take $R$ and $S$ to be independent stable forms near
$\rho_0$ and $S_0=\tfrac12\omega_0^2$, respectively, and
recover $\widehat R$ and $\omega$ by the algebraic duality maps
\[
 \widehat R=\Hh_3(R),\qquad
 \omega=\Hh_4(S)
\]
of Definition~\ref{def:duality-maps}. The compatibility
of $R$ and $\omega$ will follow from the differential
equations.

Indeed, if $d_vR=d_vS=0$ and $d_v\omega=3R$, then
$3\omega\wedge R=d_vS=0$, so $\omega$ has type $(1,1)$
with respect to $J_R$. Lemma~\ref{lem:closed-stable-derivation} tells us that
the remaining error $E=d_v\widehat R+4S$ has type $(2,2)$.
Hence, for every vector field $V$,
\[
 (\iota_VR)\wedge E=0,\qquad
 \omega\wedge E=2\omega^3-3R\wedge\widehat R,
\]
where the second identity follows by applying $d_v$ to
$\omega\wedge\widehat R=0$. In particular, $E=0$ gives the
volume normalization $\tfrac16\omega^3=\tfrac14R\wedge\widehat R$.
We use the two identities to eliminate the auxiliary terms in
both proofs below.

\medskip
\noindent\emph{The formal solution and its convergence.}
We first construct a formal solution along each line
$v=tu$ through the origin, where $u\in\R^2$ is fixed.
Write $d_t=d_{tu}$ and seek formal series of the form
\[
 R=d_tA,\qquad S=d_tB,\qquad
 A_0=\frac13\omega_0,\qquad
 B_0=-\frac14\widehat\rho_0.
\]
Following Foscolo, we introduce an auxiliary vector field
$Z$ with $Z_0=0$ and consider the equations
\begin{align*}
 d_t\omega-3R&=0,\\
 d_t\widehat R+4S+d_t *_0d_t(\iota_ZR)&=0,
\end{align*}
where $*_0$ denotes the Hodge star of the homogeneous
metric $g_0$.

The advantage of introducing $Z$ is that the linearization
of this system at the homogeneous structure is surjective
onto pairs of ordinary exact three- and four-forms.
Indeed, by \cite[Proposition~4.12]{Foscolo}, the only
obstruction to solving the linearized equations comes
from the space
\[
 \mathcal O_{12}
 =\{\xi\in\Omega^2_8:
       d^*\xi=0,\ \Delta\xi=12\xi\},
\]
where $\Omega^2_8$ denotes the primitive real $(1,1)$-forms.
This space is identified with the space of infinitesimal
nearly K\"ahler deformations by \cite{MNS} and vanishes
on the homogeneous $\CP^3$ by \cite{MS}.

There is a difficulty in applying this linear result
successively. Both errors in the nonlinear equations
are $d_t$-exact, whereas the linearized equations require
ordinary $d$-exact forms on their right-hand sides.
We show that the leading coefficient of each error is
always $d$-exact
(Lemma~\ref{lem:leading-exactness}).

Having established the $d$-exactness of the leading
coefficients of both errors, we can now apply Foscolo's
solvability result for the linearized equations
\cite[Proposition~4.12]{Foscolo} recursively to construct
a formal solution of our augmented system.

Suppose that we have solved the equations up to order
$n-1$, and let $(u_n,v_n)$ be the coefficient of order
$n$ of the error. Since $d_t=d+O(t)$, a correction of
the form
\[
 (A,B,Z)\longmapsto
 (A+t^na,B+t^nb,Z+t^nz)
\]
changes this coefficient to
\[
 (u_n,v_n)+\mathcal A(da,db,z),
\]
where $\mathcal A$ is the linearized operator at the
homogeneous structure defined in \eqref{eq:aug-linear}.
By Corollary~\ref{cor:range}, we can choose $a,b,z$
so that this expression vanishes, without affecting
any lower-order coefficient. Averaging over $K$ at
each step gives a $K$-invariant formal solution to
every order. 

Using the weighted integration by parts formula in
Lemma~\ref{lem:stokes}, we show that $d_t(\iota_ZR)=0$
to every order. Thus the auxiliary term vanishes, and
$(\omega,R,\widehat R)$ defines a formal nearly K\"ahler
structure (Proposition~\ref{prop:formal-NK}).

To prove convergence, we solve a different equation. Let $\gamma$
be the coordinate of a positive $\SU(3)$-structure
$(\omega,\rho,\widehat\rho)$ in the algebraic chart
of Lemma~\ref{lem:chart}, centered at the homogeneous
structure. Define
\[
 \cF(v,\gamma)=
 \begin{pmatrix}
 d_v\omega-3\rho\\
 d_v\rho\\
 d_v\widehat\rho+2\omega^2
 \end{pmatrix},
 \qquad
 \cD=D_\gamma\cF(0,0),
\]
and let $\cL$ denote the infinitesimal action of
diffeomorphisms on the homogeneous structure.

The equation $d_v\rho=0$ is a differential consequence
of the first equation on invariant forms. Including it
in the system allows us to prove the symbol identity
\[
 \ker\sigma_\xi(\cD)=\im\sigma_\xi(\cL),
 \qquad \xi\ne0
\]
(Lemma~\ref{lem:symbol}). We consider the  equation
\[
 \cD^*\cF(v,\gamma)+\cL\cL^*\gamma=0,
\]
whose linearization at the origin is the strongly
elliptic operator
\[
 \cN=\cD^*\cD+\cL\cL^*.
\]
Infinitesimal rigidity of the homogeneous nearly K\"ahler
structure gives $\ker\cD=\im\cL$. Hence
\[
 \ker\cN=\ker\cD\cap\ker\cL^*=0.
\]
Since $\cN$ is self-adjoint and elliptic on compact $M$,
it has a bounded inverse between the corresponding
Sobolev spaces (Proposition~\ref{prop:normal-inverse}).
The analytic implicit function theorem gives a unique
small solution $\gamma_*(v)$ satisfying $\cD^*\cF(v,\gamma_*(v))+\cL\cL^*\gamma_*(v)=0$,
real analytic in $(x,y)$ and $K$-invariant by uniqueness.

It remains to show that this solution satisfies
$\cF(v,\gamma_*(v))=0$. This is where we use the
formal construction. Along each line $v=tu$, we put
the formal solution in the fixed gauge
$\cL^*\gamma=0$
(Lemma~\ref{lem:formal-gauge}).

The formal nearly K\"ahler solution in this gauge
also solves $\cD^*\cF(v,\gamma)+\cL\cL^*\gamma=0$. At each order $n$,
the coefficient equation has the form
\[
 \cN\gamma_n+
 R_n(u,\gamma_1,\ldots,\gamma_{n-1})=0,
\]
where $R_n$ is determined by the preceding coefficients.
Since $\cN$ is invertible, the coefficients are uniquely
determined. They must therefore agree with the Taylor
coefficients of $\gamma_*(tu)$.

It follows that every homogeneous Taylor coefficient
of $\cF(v,\gamma_*(v))$ vanishes in every direction
$u\in\R^2$. Joint real analyticity now gives
$\cF(v,\gamma_*(v))=0$ on a neighborhood of the origin.
Elliptic regularity for the normal equation gives
smoothness on $M$, completing the first proof
(Proposition~\ref{prop:exact-NK}).

\medskip
\noindent\emph{The direct implicit-function proof.}
In the second proof we solve the  nearly K\"ahler
equation  directly. Let $s$ be an  exact
four-form and let $G_4$ denote the Green operator of
the Hodge Laplacian on four-forms. Set
\[
 S=d_v\bigl(-\tfrac14\widehat\rho_0+d^*G_4s\bigr),
 \qquad
 \omega=\Hh_4(S),\qquad
 R=\tfrac13d_v\omega.
\]
Since $dd^*G_4s=s$, at $v=0$ we have $S=S_0+s$.
For invariant forms, the identities
$d_vS=d_vR=0$ and $\omega\wedge R=0$ are automatic.
We are left with the single four-form equation
\[
 E=d_v\widehat R+4S=0.
\]

The identity $(\iota_VR)\wedge E=0$ imposes six
independent constraints on the linearization of $E$
at the homogeneous structure. As in the first proof,
we introduce an auxiliary vector field $Z$ to recover
these six directions. However, the identity for
$\omega\wedge E$ leaves one further component missing
from the principal symbol, which motivates the
introduction of an auxiliary function $\psi$
(Section~\ref{direct:sec:symbol}). The resulting
system is
\begin{align*}
 E+d_v *_0d_v(\iota_Z\rho_0+\psi\omega_0)&=0,\\
 \frac16\omega^3-\frac14R\wedge\widehat R&=0.
\end{align*}

To apply the implicit function theorem, we need a
fixed target space for the four-form equation.
Its left-hand side is $d_v$-exact, so we project it
onto the space of  exact four-forms by
\[
 P_{\ex}=dd^*G_4.
\]
We show that this projection is injective on invariant
$d_v$-exact four-forms for small $v$
(Lemma~\ref{direct:lem:target}).

We now wish to apply the implicit function theorem
with $v$ as the parameter and $(s,Z,\psi)$ as the
unknown. For this purpose, we need to establish the
invertibility of the linearized operator after a
suitable gauge fixing.

Let $L$ denote the linearization of the augmented
system \eqref{direct:eq:Q} at the homogeneous structure.
We first prove that $L$ is surjective on smooth sections.
The idea is to use the auxiliary variables $Z$ and $\psi$
to remove the constraints imposed by the two identities
for $E$ on the right-hand side of the linearized equations.
We can then apply Foscolo's solvability result
\cite[Proposition~4.12]{Foscolo} to solve for the
remaining unknown $s$ (Proposition~\ref{direct:prop:onto}).

To obtain the estimates required by the implicit
function theorem, we further show that the principal
symbol of $L$ is surjective
(Proposition~\ref{direct:prop:full-symbol}).
Combining these two surjectivity results with elliptic
theory, we construct a bounded right inverse of $L$
whose image is the $L^2$-orthogonal complement
of $\ker L$ (Proposition~\ref{direct:prop:inverse}).

Thus, imposing the gauge condition
\[
 (s,Z,\psi)\perp\ker L
\]
makes the linearized operator invertible. The analytic
implicit function theorem then gives a unique small
solution $(s_v,Z_v,\psi_v)$ in this gauge for every
sufficiently small $v$.

To prove joint smoothness, we identify the parameter
$v=(x,y)$ with
\[
 A_v=i\operatorname{diag}(x,y,-y,-x)
 \in\mathfrak k=\operatorname{Lie}(K)
 \subset\mathfrak{sp}(2)
\]
and extend the equation to all sufficiently small
$X\in\mathfrak{sp}(2)$ (Lemma~\ref{direct:lem:smoothness}).
Denote the corresponding solution by $U(X)$, so that
$U(A_v)=(s_v,Z_v,\psi_v)$. The extended equation is
$\Sp(2)$-equivariant, and uniqueness gives
\[
 g^*U(X)=U(\operatorname{Ad}_{g^{-1}}X),
 \qquad g\in\Sp(2),
\]
where $U(X)$ denotes the solution at $X$. Fix $p_0\in M$.
By Sobolev embedding, evaluation at $p_0$ is continuous, so
$U(X)_{p_0}$ depends real analytically on $X$. By transitivity
we can locally choose $g(p)\in\Sp(2)$ smoothly in $p$ with
$g(p)\cdot p_0=p$. Evaluating the identity above at $p_0$ with
$g=g(p)$ then gives joint smoothness of $U(X)_p$ in $(p,X)$.
Restricting to $X\in\operatorname{Lie}(K)$ also gives
$K$-invariance (Lemma~\ref{direct:lem:smoothness}).
The injectivity of $P_{\ex}$ proved above now recovers
the  four-form equation.

Finally, the two identities for $E$ and the volume
equation imply
\[
 (\iota_ZR+\psi\omega)\wedge E=0.
\]
As in the first proof, we test the four-form equation
with $\iota_ZR+\psi\omega$ and use weighted integration
by parts. We show that, under our gauge condition and
for sufficiently small $v$, the resulting integral
vanishes only if $Z=\psi=0$. This completes the second
proof (Proposition~\ref{direct:prop:auxiliary-vanishing}).

\medskip
\noindent\emph{Passage to the quotient and the weight
condition.}
Applying $P_v$ to either solution gives the transverse
nearly K\"ahler structure in Theorem~\ref{thm:main}.
For integral weights satisfying $a+d=b+c$, the leaves
of $\mathcal F_v$ are precisely the orbits of $S^1_w$.
The basic forms restrict to invariant forms on each
slice and agree under changes of slice. They therefore
define a smooth nearly K\"ahler structure on the entire
orbifold $X_w$, preserved by the effective two-torus
$K/(K\cap S^1_w)$.

For paired weights we have $x=y$, so the diagonal
$\SU(2)$-action on $\C^2\oplus\C^2$ commutes with
$H_v$ and preserves the homogeneous structure.
Uniqueness in either gauge gives the additional
symmetry in Corollary~\ref{cor:paired-near}
(Lemma~\ref{sup:sp2-equivariance}).

For the converse, the radial and orbit directions on
$S^7$ give an isomorphism of real orbifold vector bundles
\[
 TX_w\oplus\underline{\R}^{\,2}
 \cong (S^7\times\R^8)/S^1_w,
\]
where the circle acts on $\R^8=\C^4$ with weights
$(a,b,c,d)$. An $\SU(3)$-structure on $X_w$ induces a
spin structure and a nowhere-zero half-spinor on this
rank-eight bundle. At $[0:0:0:1]$, the value of the
spinor must be fixed by the stabilizer $\mu_d$.
Thus one of the half-spin weights in \eqref{spin:eq:weights}
must belong to $d\Z$. It follows that
\[
 \pm a\pm b\pm c\equiv d\pmod{2d}
\]
for some choice of signs.

Unless all weights coincide, we have $a+b+c<3d$,
so the signed sum must equal $\pm d$. The ordering
$a\le b\le c\le d$ leaves only the two possibilities
\[
 a+d=b+c\qquad\text{or}\qquad d=a+b+c.
\]
The second relation
implies $d\ge3a$ and therefore
\[
 \frac{d-a}{d+a}\ge\frac12.
\]
It is excluded by the near-equal hypothesis, completing
the proof of Theorem~\ref{thm:near}.

\subsection{Scope of the paper and guide to the reader}
Readers interested only in the main conclusions may restrict
their first reading to the statements in this introduction.
Sections~\ref{sec:preliminaries}--\ref{sec:linear} supply the preliminaries for the existence proofs: the algebra of
$\SU(3)$-structures and the homogeneous background on $\CP^3$,
transverse structures and the differential and integration identities,
and the linear theory on exact forms and compatible variations.
From there, readers may follow either the formal construction and
convergence argument in Sections~\ref{sec:formal}--\ref{sec:analytic}
or the direct implicit-function proof in Section~\ref{sec:direct}
(which also uses Lemma~\ref{lem:closed-stable} and
Corollary~\ref{cor:transported-closed-stable} from
Section~\ref{sec:formal}), and then read orbifold descent in
Section~\ref{sec:descent}.

Section~\ref{sec:global} establishes the global weight obstruction and
completes the equivalence in Theorem~\ref{thm:near}.
The later geometric sections---Section~\ref{sup:topology} on orbifold
topology and cone holonomy, Section~\ref{sec:twistor} on the twistor
obstruction, Section~\ref{sup:spectrum-section} on spectrum and deformation
rigidity, Section~\ref{sup:symmetry} on isometries,
Section~\ref{geo:sec:volume} on metrics and volume,
Section~\ref{geo:sec:GH} on Gromov--Hausdorff limits,
Section~\ref{geo:sec:diameter} on diameter, and
Section~\ref{sup:curvature} on curvature---can be read independently
according to the reader's interests.

\subsection*{Use of AI tools}

The author began work on this paper in August 2026 and completed
a  draft in mid-October. Since then, he has been checking the
proofs and revising the manuscript.

The author used AI tools to help prove several lemmas, write this
paper, and calculate some basic topological invariants and metric
properties of the weighted projective spaces considered here.
The following account describes their role in the construction
of the nearly K\"ahler structures.

The author first used Foscolo's analysis of the linearized nearly
K\"ahler equations \cite{Foscolo} to construct a formal solution.
In the subsequent convergence argument, AI tools assisted with
the lengthy calculations needed to verify the ellipticity of
the relevant operators and related technical properties. Classical implicit-function and elliptic
theory then provided existence, analytic dependence on the
parameters, and smoothness of the resulting solutions.

The direct application of the implicit function theorem was
suggested by Professor Song Sun. Following this suggestion,
the author used AI tools to assist with the principal-symbol
calculations for the operators appearing in the direct approach.
These calculations form part of the verification of the analytic
hypotheses used to obtain local existence and uniqueness in the
chosen gauge.

AI assistance accelerated the estimates and
calculations required by the nearly K\"ahler structures.
It reduced the time spent on lengthy algebraic manipulations
and technical simplifications, allowing the author to devote
more attention to the geometric ideas, the structure of the
arguments, and the questions motivating the work.
In this way, AI tools helped make more time and effort available
for problems of greater mathematical depth.

In the author's view, learning to use AI critically and effectively
is becoming an essential skill for mathematicians.
A productive collaboration combines human mathematical direction
and judgment with AI assistance in calculations, simplifications,
and the examination of technical details.
The mathematician chooses the questions, develops the guiding
ideas, and evaluates the arguments. AI can support this work
and accelerate its execution.

AI is also a tool that requires care: it may produce convincing
but incorrect calculations and arguments. Its use therefore
requires mathematical scrutiny and a clear understanding of
the claims being made. The author believes that integrating
AI into the study of questions one understands and cares about
can be a productive way to pursue mathematics while retaining
independent thought and judgment. 

\section*{Acknowledgements}

The author is grateful to his advisor, Professor Song Sun, for
introducing him to this problem and for his thoughtful guidance
throughout this work. He also thanks Professor Bobby Acharya
for sharing the problem to his advisor. He also thanks IASM for providing an excellent
environment for study and research.

\section{Preliminaries}\label{sec:preliminaries}

We begin with the algebraic structures used in the proof. We then recall the homogeneous nearly K\"ahler
structure on $\CP^3$ and specify the symmetry and basicness conditions.

\subsection{Positive \texorpdfstring{$\SU(3)$}{SU(3)}-structures}
Throughout this subsection, $E$ is an oriented real vector space of
dimension six. We write
$e^{ij\cdots k}=e^i\wedge e^j\wedge\cdots\wedge e^k$.

\begin{definition}\label{def:su3}
A \emph{positive $\SU(3)$-structure} on $E$ is a triple
$(\omega,\rho,\widehat\rho)$ for which there is an oriented coframe
$(e^1,\ldots,e^6)$ with
\begin{align}\label{eq:standard-forms}
 \omega&=e^{12}+e^{34}+e^{56},\notag\\
 \rho&=e^{135}-e^{146}-e^{236}-e^{245},\\
 \widehat\rho&=e^{136}+e^{145}+e^{235}-e^{246}.\notag
\end{align}
A positive $\SU(3)$-structure on an oriented six-manifold is a smooth
triple of forms having this description in each tangent space.
\end{definition}

The common stabilizer of $(\omega,\rho,\widehat\rho)$ is $\SU(3)$. A positive $\SU(3)$-structure canonically defines a metric $g$ and an almost complex structure $J$. The
metric $g$ for which the coframe in \eqref{eq:standard-forms} is orthonormal is independent
of the choice of such a coframe. The same is true of the endomorphism
$J$ defined by
$Je_1=e_2$, $Je_3=e_4$, and $Je_5=e_6$, with $J^2=-\Id$.
These conventions give
\[
 \omega(u,v)=g(Ju,v),\qquad
 g(u,v)=\omega(u,Jv),\qquad
 \Omega:=\rho+i\widehat\rho
       =(e^1+ie^2)\wedge(e^3+ie^4)\wedge(e^5+ie^6).
\]
Thus $\Omega$ is a complex volume form. Here a complex one-form
$\zeta$ has type $(1,0)$ if $\zeta(Jv)=i\zeta(v)$; forms of type
$(p,q)$ are exterior products of $p$ such forms and $q$ of their
conjugates. 

The positive $\SU(3)$-structure 
$(\omega,\rho,\widehat\rho)$ satisfies
\begin{equation}\label{eq:compatibility}
 \omega\wedge\rho=0,\qquad
 \frac16\omega^3=\frac14\rho\wedge\widehat\rho=\vol_g.
\end{equation}
Positivity
means that the symmetric form $\omega(\,\cdot,J\,\cdot)$ is positive
definite. The space of positive $\SU(3)$-structures
on $E$ is
\[
 \mathrm{GL}^+(E)/\SU(3),\qquad
 \dim\bigl(\mathrm{GL}^+(E)/\SU(3)\bigr)=36-8=28.
\]

\begin{definition}\label{def:nk}
A \emph{nearly K\"ahler structure} on a six-manifold
is a positive $\SU(3)$-structure satisfying
\[
 d\omega=3\rho,\qquad d\widehat\rho=-2\omega^2.
\]
\end{definition}

Throughout this paper we work with Definition~\ref{def:nk}; for
reference, we record six standard equivalent characterizations.

\begin{proposition}\label{rem:nk-equivalences}
Let $(\omega,\rho,\widehat\rho)$ be a positive $\SU(3)$-structure
on a connected six-manifold $M$, with induced metric $g$,
almost complex structure $J$, Levi--Civita connection $\nabla$, and
complex volume form $\Omega=\rho+i\widehat\rho$.
The structure is nearly K\"ahler if and only if any of the following
conditions holds.
\begin{enumerate}
\item \emph{Almost Hermitian.} $(\nabla_XJ)X=0$ for every $X\in TM$,
$\nabla_XJ=0\Rightarrow X=0$, $\operatorname{Scal}_g=30$, and the phase
of $\Omega$ is chosen so that $\rho=\frac13d\omega$; see \cite[Section~2]{MS}.

\item \emph{Killing two-form.} $\nabla_X\omega=\iota_X\rho$ for every
$X\in TM$ (equivalently, $g((\nabla_XJ)Y,Z)=\rho(X,Y,Z)$ and
$\nabla_X\omega=\frac13\iota_Xd\omega$); see \cite[Section~4]{NagyTorsion}.

\item \emph{Characteristic connection.} There is a metric connection
$\nabla^c$ preserving the $\SU(3)$-structure whose torsion three-form
$T^c(X,Y,Z)=g(\nabla^c_XY-\nabla^c_YX-[X,Y],Z)$ satisfies
$T^c=-\widehat\rho$; see \cite[Section~4]{NagyTorsion}.

\item \emph{Real Killing spinor.} For the induced spin structure, there
is a unit real spinor $\psi$ inducing $(g,J)$ and satisfying
$\nabla^\Sigma_X\psi=\lambda_K\,X\cdot\psi$ with $|\lambda_K|=\frac12$,
where $\nabla^\Sigma$ is the spin connection and $\cdot$ denotes
Clifford multiplication, with $\rho=\frac13d\omega$
\cite{Grunewald,Foscolo}.

\item \emph{Torsion-free cone.} On the metric cone
$C(M)=(0,\infty)\times M$ with $g_C=dr^2+r^2g$, the positive three-form
$\varphi=r^2\,dr\wedge\omega+r^3\rho$ satisfies $d\varphi=0$ and
$d(*_C\varphi)=0$ (equivalently, $\nabla^{g_C}\varphi=0$, so
$\operatorname{Hol}(g_C)\subseteq G_2$); see \cite{Bar} and
\cite[Section~2]{Foscolo}.
\end{enumerate}
\end{proposition}

\subsection{Stable forms and Hitchin duality}

\begin{definition}\label{def:stable-form}
A form $\tau\in\Lambda^kE^*$ is \emph{stable} if its orbit under
$\mathrm{GL}(E)$ is open in $\Lambda^kE^*$. A stable three-form
is \emph{of complex type} if it can be written as the form $\rho$
in \eqref{eq:standard-forms}. A differential form on a manifold
is stable of this type if it has this property at every point.
\end{definition}

Following \cite[Section~2]{HitchinStable}, each open orbit of stable
forms whose stabilizer preserves a volume form carries an equivariant
volume map and dual form.

\begin{definition}[Hitchin dual]\label{def:hitchin-dual}
Let $E$ be an oriented $n$-dimensional vector space, and let
$\mathcal U\subset\Lambda^pE^*$ ($1\leq p\leq n$) be an open
$\mathrm{GL}^+(E)$-orbit of stable forms whose stabilizer preserves a
volume form. Fix $\varphi_0\in\mathcal U$ and a positive volume form
$\nu_0\in\Lambda^nE^*$, and set $\mathcal V(A^*\varphi_0):=A^*\nu_0$ for
$A\in\mathrm{GL}^+(E)$. This well-defined equivariant map
$\mathcal V:\mathcal U\to\Lambda^nE^*$ is homogeneous of degree $n/p$.
The \emph{Hitchin dual} of $\varphi\in\mathcal U$ is the unique
$(n-p)$-form $\widehat\varphi$ satisfying
\[
 D\mathcal V_\varphi(\dot\varphi)=\dot\varphi\wedge\widehat\varphi
 \qquad\text{for every }\dot\varphi\in\Lambda^pE^*;
\]
in particular, $\varphi\wedge\widehat\varphi=\frac np\,\mathcal V(\varphi)$.
\end{definition}

In dimension six, we use the following conventions, as in
\cite[Section~2.1]{Foscolo}:
\begin{enumerate}
\item For a nondegenerate two-form $\omega$, $\widehat\omega=\frac12\omega^2$.

\item For a stable three-form $R$ of complex type, $\widehat R$ is
characterized by requiring $\Omega_R=R+i\widehat R$ to be a complex
volume form inducing the chosen orientation; it determines a complex
structure $J_R$ for which $\Omega_R$ has type $(3,0)$ (in the coframe
of \eqref{eq:standard-forms},
$\Omega_R=(e^1+ie^2)\wedge(e^3+ie^4)\wedge(e^5+ie^6)$). See
\cite[Section~2]{Hitchin}.

\item For a four-form $S$ in the open orbit containing
$S_0=\frac12\omega_0^2$, its dual is the nondegenerate two-form
$\widehat S=\omega_S$ satisfying
\begin{equation}\label{eq:stable-four}
 S=\frac12\omega_S^2,
\end{equation}
with the sign fixed by requiring $\omega_S^3$ to be positive.
\end{enumerate}

The dual maps are purely algebraic and real analytic on the relevant
open orbits. A pair $(R,S)$ defines a positive $\SU(3)$-structure
precisely when it satisfies the compatibility conditions
\[
 \omega_S\wedge R=0,\qquad
 \frac16\omega_S^3=\frac14R\wedge\widehat R,
 \qquad
 g(u,v):=\omega_S(u,J_Rv)>0.
\]
In our construction, compatibility of the independently chosen forms
$R$ and $S$ will be established from the equations.

\subsection{Decomposition of forms and torsion}
Fix a positive triple $(\omega,\rho,\widehat\rho)$ with metric $g$
and complex structure $J$. A real two-form $\beta$ has type $(1,1)$
if $\beta(Ju,Jv)=\beta(u,v)$. It is \emph{primitive} if
$\beta\wedge\omega^2=0$. For a real three-form of type
$(2,1)+(1,2)$, primitivity means $\tau\wedge\omega=0$.
The subscripts in the following notation indicate real dimensions:
\begin{align*}
 \Lambda^2_8&=\{\beta:\beta\text{ is real, primitive, and of type }(1,1)\},\\
 \Lambda^3_{12}&=\{\tau:\tau\text{ is real, primitive, and of type }(2,1)+(1,2)\}.
\end{align*}
The $\SU(3)$-action gives the orthogonal decompositions
\begin{align}\label{eq:form-decomposition}
 \Lambda^2E^*
   &=\R\omega\ \oplus\ \{\iota_v\rho:v\in E\}
                       \ \oplus\ \Lambda^2_8,\notag\\
 \Lambda^3E^*
   &=\R\rho\ \oplus\ \R\widehat\rho
       \ \oplus\ \{\theta\wedge\omega:\theta\in E^*\}
       \ \oplus\ \Lambda^3_{12},\\
 \Lambda^4E^*
   &=\R\omega^2\ \oplus\ \{\theta\wedge\rho:\theta\in E^*\}
       \ \oplus\ \{\beta\wedge\omega:\beta\in\Lambda^2_8\}.
       \notag
\end{align}
These facts follow by calculation in
\eqref{eq:standard-forms}; see also \cite[Lemmas~2.6 and~2.9]{Foscolo}.
The notation $\Omega^k_\ell(M)$ denotes smooth sections of the
corresponding subbundle of $\Lambda^kT^*M$. In particular
$\Omega^4_8=*\Omega^2_8$.

To eliminate the auxiliary terms in Sections~\ref{sec:formal}
and~\ref{sec:direct}, we need the following identity for both the
exterior derivative $d$ and the operator $d_v$ in \eqref{eq:de}.

By a \emph{local real graded derivation of degree $+1$} on $M$ we
mean a family of $\C$-linear maps
$\delta:\Omega^p(U;\C)\to\Omega^{p+1}(U;\C)$, defined for every
open set $U\subset M$ and every $p$, which commute with restriction
to smaller open sets and satisfy
\[
 \delta\overline{\alpha}=\overline{\delta\alpha},\qquad
 \delta(\alpha\wedge\beta)
 =\delta\alpha\wedge\beta+(-1)^p\alpha\wedge\delta\beta
\]
for $\alpha\in\Omega^p(U;\C)$ and $\beta\in\Omega^\bullet(U;\C)$.

\begin{lemma}\label{lem:closed-stable-derivation}
Let $M$ be an oriented six-manifold and $\delta$ a local real
graded derivation of degree $+1$ on $M$.
If $R\in\Omega^3(M)$ is a smooth stable three-form of complex type
satisfying $\delta R=0$, then $\delta\widehat R$ has type $(2,2)$
with respect to $J_R$, and
\[
 (\iota_V R)\wedge\delta\widehat R=0
\]
for every smooth vector field $V$ on $M$.
\end{lemma}
\begin{proof}
Choose local $(1,0)$-forms $\theta^1,\theta^2,\theta^3$ for $J_R$
such that $\Omega=R+i\widehat R=\theta^1\wedge\theta^2\wedge\theta^3$.
By the graded Leibniz rule,
\[
 \delta\Omega
 =(\delta\theta^1)\wedge\theta^2\wedge\theta^3
  -\theta^1\wedge(\delta\theta^2)\wedge\theta^3
  +\theta^1\wedge\theta^2\wedge(\delta\theta^3).
\]
Each term contains two $(1,0)$-factors. Since the complex dimension
is three, only types $(3,1)$ and $(2,2)$ can occur. Now $\delta R=0$
gives $\delta\Omega=i\,\delta\widehat R$. As $\delta$ commutes with
complex conjugation, $\delta\widehat R$ is real. Its $(3,1)$-component
is therefore the conjugate of its $(1,3)$-component, which vanishes.
Thus $\delta\widehat R$ has type $(2,2)$.

Since $R=\operatorname{Re}\Omega$, the two-form $\iota_V R$ has type
$(2,0)+(0,2)$. Its wedge product with $\delta\widehat R$ vanishes
because $\Lambda^{4,2}=\Lambda^{2,4}=0$.
\end{proof}

\begin{definition}\label{def:duality-maps}
Fix a positive triple $(\omega_0,\rho_0,\widehat\rho_0)$ and put
$S_0=\tfrac12\omega_0^2$. Denote the algebraic Hitchin duality maps by
\[
 \mathcal H_3(R)=\widehat R,
 \qquad
 \mathcal H_4(S)=\omega_S,
 \qquad S=\tfrac12\omega_S^2.
\]
Here $R$ is stable of complex type, and the second map is taken
near $S_0$ on the branch with $\mathcal H_4(S_0)=\omega_0$. For 
$r\in\Omega^3(M)$ and $s\in\Omega^4(M)$, their derivatives at
the background forms are
\begin{equation}\label{eq:stable-linear}
 \begin{aligned}
 D\mathcal H_3(\rho_0)[r]
   &=\left.\frac{d}{dt}\right|_{t=0}\widehat{\rho_0+tr},\\
 D\mathcal H_4(S_0)[s]
   &=\left.\frac{d}{dt}\right|_{t=0}\omega_{S_0+ts}.
 \end{aligned}
\end{equation}
These derivatives are linear in $r$ and $s$, respectively.
\end{definition}

If $r=r_\rho+r_{\widehat\rho}+r_6+r_{12}$ and
$s=s_1+s_6+s_8$ are their decompositions from
\eqref{eq:form-decomposition}, then
\begin{equation}\label{eq:dual-derivatives}
 \begin{aligned}
 D\mathcal H_3(\rho_0)[r]
   &=*_0(r_\rho+r_{\widehat\rho}+r_6-r_{12}),\\
 D\mathcal H_4(S_0)[s]
   &=\tfrac12*_0s_1+*_0s_6-*_0s_8;
 \end{aligned}
\end{equation}
see \cite[Proposition~2.12]{Foscolo}. Both derivatives are pointwise
linear isomorphisms;
in particular $\omega_0\wedge D\mathcal H_4(S_0)[s]=s$.

\subsection{The homogeneous nearly K\"ahler structure on
  \texorpdfstring{$\CP^3$}{CP3}}
The classical example used here is the homogeneous space
\[
 M=\CP^3=\Sp(2)/(\Sp(1)\times\mathrm U(1)).
\]
It is also the twistor space of the round four-sphere, with fibration
$\CP^1\longrightarrow\CP^3\longrightarrow S^4$. The Levi--Civita
connection on $S^4$ splits $T\CP^3$ into horizontal and
vertical parts, of real ranks four and two. If $J_+$ denotes the usual
integrable complex structure on $\CP^3$, the nearly K\"ahler almost
complex structure is described by
\[
 J_0|_{\mathrm{horizontal}}=J_+|_{\mathrm{horizontal}},\qquad
 J_0|_{\mathrm{vertical}}=-J_+|_{\mathrm{vertical}}.
\]
Together with the normal homogeneous metric introduced below, this gives the 
nearly K\"ahler structure. More explicitly, the construction
starts with an inner product at one point and extends it to
the whole manifold by the transitive $\Sp(2)$-action.

Write
\[
 G=\Sp(2),\qquad K_0=\Sp(1)\times\mathrm U(1),
 \qquad M=G/K_0,
\]
and let $o=eK_0$ be the base point. The subgroup $K_0$ consists
of the elements fixing $o$. If $\mathfrak g$ and $\mathfrak k_0$
denote their Lie algebras, the map
\[
 X\longmapsto
 \left.\frac{d}{dt}\right|_{t=0}\exp(tX)K_0
\]
identifies $T_oM$ with $\mathfrak g/\mathfrak k_0$.

Let
\[
 B(X,Y)=\operatorname{tr}
       (\operatorname{ad}_X\circ\operatorname{ad}_Y),
 \qquad
 \operatorname{ad}_X(Z)=[X,Z],
\]
be the Killing form of $\mathfrak g$. Since $G$ is compact
and semisimple, $B$ is negative definite. Its orthogonal
decomposition
\[
 \mathfrak g=\mathfrak k_0\oplus\mathfrak m,
 \qquad
 \mathfrak m=\mathfrak k_0^{\perp_B},
\]
therefore identifies $\mathfrak m$ with $T_oM$. Define an
inner product at $o$ by
\[
 (g_0)_o(X,Y)=-\frac1{12}B(X,Y),
 \qquad X,Y\in\mathfrak m.
\]

For $a\in G$, let $L_a:M\to M$ be the action
$L_a(bK_0)=abK_0$. Extend the inner product by requiring
\[
 (g_0)_{aK_0}
 \bigl((dL_a)_oX,(dL_a)_oY\bigr)
 =
 (g_0)_o(X,Y).
\]
This is independent of the representative $a$ because the
isotropy action of $K_0$ preserves $\mathfrak m$ and $B$.
It defines a $G$-invariant Riemannian metric on $M$.
The term \emph{normal homogeneous} refers here to the fact
that this metric is induced by an
$\operatorname{Ad}(G)$-invariant inner product on
$\mathfrak g$.

Together with the almost complex structure $J_0$ described
above, $g_0$ is the classical homogeneous nearly
K\"ahler metric on $\CP^3$. See
\cite[Lemma~5.4 and Section~5.5]{MS}.

\begin{definition}\label{def:background}
The \emph{background structure} in this paper always refers to this homogeneous
nearly K\"ahler triple
$(\omega_0,\rho_0,\widehat\rho_0)$ on $M=\CP^3$. Its metric and
almost complex structure are denoted by $g_0,J_0$. Thus
\[
 g_0(u,v)=\omega_0(u,J_0v),\qquad
 d\omega_0=3\rho_0,\qquad
 d\widehat\rho_0=-2\omega_0^2.
\]
We write $\vol_0=\vol_{g_0}$ for its volume form.
All background Hodge stars, inner products, adjoints, and Sobolev
norms refer to this fixed $g_0$ and the induced bundle metrics.
\end{definition}

The Hopf connection introduced in
Section~\ref{sec:transport} comes from the standard sphere metric
and is separate from this choice of metric on $M$.

For the group actions needed below, we use the realization of
$\Sp(2)$ as the subgroup of $\mathrm U(4)$ preserving
\begin{equation}\label{eq:cross-symplectic}
 dz_1\wedge dz_4-dz_2\wedge dz_3
 \quad\text{on }\C^4.
\end{equation}
Consider the maximal torus
\[
 K=\{\operatorname{diag}(e^{is},e^{it},e^{-it},e^{-is}):s,t\in\R\}.
\]
It preserves \eqref{eq:cross-symplectic}, and its projective action is
\begin{equation}\label{eq:residual-circle}
 [z_1:z_2:z_3:z_4]\longmapsto
 [e^{is}z_1:e^{it}z_2:e^{-it}z_3:e^{-is}z_4].
\end{equation}
Let $T_1,T_2$ be the generators of these two circles on $M$.
Throughout the analytic
proofs, $K$ denotes this fixed torus. 

The cohomological property of $\CP^3$ used below is
\begin{equation}\label{eq:odd-cohomology}
 H^3(M;\R)=0.
\end{equation}

\subsection{Invariance and basic forms}

\begin{definition}\label{def:invariance}
For $j=1,2$, a tensor on $M$ is \emph{$T_j$-invariant} if it is preserved by the
flow generated by $T_j$, equivalently if its Lie derivative along $T_j$
vanishes. It is \emph{$\cK$-invariant} if it is preserved by every
element of $\cK$. For differential forms and vector fields, these
conditions read respectively
\[
 \Lie_{T_j}\beta=0,\qquad [T_j,V]=0;
 \qquad
 g^*\beta=\beta,\qquad g_*V=V\quad(g\in\cK).
\]
We use a superscript $T_j$ or $\cK$ to denote the corresponding
invariant spaces of forms.
\end{definition}

Thus $\cK$-invariance means invariance under both $T_1$ and $T_2$.
The background structure, its metric, and the operators constructed
from them are $\cK$-invariant or $\cK$-equivariant, as appropriate.
For an operator $Q$, equivariance means
$Q(g^*u)=g^*Q(u)$ with the analogous action on vector fields.

\begin{definition}\label{def:basic}
Let $X$ be a nowhere vanishing smooth vector field on a manifold
$P$. A differential form $\eta$ is \emph{basic for $X$} or \emph{$X$-basic} if
\begin{equation}\label{eq:basic-definition}
 \iota_X\eta=0,\qquad \Lie_X\eta=0.
\end{equation}
The first condition is called \emph{horizontality}; the second is
invariance under the flow of $X$.
\end{definition}

Basicness is the
condition that lets a form represent transverse data and, when the
flow comes from a locally free circle action, a form on the quotient
orbifold. Basic forms are preserved by exterior differentiation:
Cartan's formula gives
\[
 \iota_Xd\eta=\Lie_X\eta-d\iota_X\eta=0,\qquad
 \Lie_Xd\eta=d\Lie_X\eta=0.
\]
Section~\ref{sec:transport} will give the local transverse description
and the map $P_v$ in \eqref{eq:P} used in our construction.

\section{Basic forms and transverse structures}\label{sec:transport}
\subsection{The two parameters}
Let $\pi:S^7\to M=\CP^3$ be the standard Hopf projection, with generator
$H$ and connection
\[
 \alpha=\operatorname{Im}\sum_{j=1}^4\overline z_j\,dz_j,
 \qquad \alpha(H)=1.
\]
The form $d\alpha$ is $H$-invariant and horizontal, since
\[
 \iota_Hd\alpha=\Lie_H\alpha-d(\alpha(H))=0.
\]
There is therefore a unique two-form $F$ on $M$ such that
$\pi^*F=d\alpha$. In particular, $dF=0$.
 Let $\widetilde T_1,\widetilde T_2$ be the generators
defined in Section~\ref{sec:introduction}, and let $T_1,T_2$ be
their projections to $M$. Set
\[
 h_1=|z_1|^2-|z_4|^2,\quad h_2=|z_2|^2-|z_3|^2,
 \qquad \iota_{T_j}F=-dh_j.
\]
Indeed, Cartan's formula gives
\[
 \pi^*(\iota_{T_j}F)
 =\iota_{\widetilde T_j}d\alpha
 =\Lie_{\widetilde T_j}\alpha-d\bigl(\alpha(\widetilde T_j)\bigr)
 =-\pi^*dh_j.
\] For $v=(x,y)\in\R^2$, define
\[
 T_v=xT_1+yT_2,\quad h_v=xh_1+yh_2,\quad k_v=1+h_v,
 \qquad H_v=H+x\widetilde T_1+y\widetilde T_2.
\]
The four rotation weights of $H_v$ are
\[
 (1+x,1+y,1-y,1-x).
\]
Since $|h_1|+|h_2|\le1$, we have
\[
 |h_v|\le\|v\|_\infty,
 \qquad k_v\ge1-\|v\|_\infty>0
 \quad\text{if }\|v\|_\infty<1.
\]
We shrink all parameter neighborhoods inside this set.

\subsection{The algebra of basic forms and its differential}
Let $\mathcal B_v$ be the space of $H_v$-basic forms on $S^7$
that are invariant under the Hopf circle and $K$. $\Omega^\bullet(M)^K$ denotes the $K$-invariant forms.

\begin{lemma}\label{lem:transport}
For $\|v\|_\infty<1$, the map
\begin{equation}\label{eq:P}
 P_v\beta=\pi^*\beta-k_v^{-1}\alpha\wedge\pi^*(\iota_{T_v}\beta)
\end{equation}
is an isomorphism of graded exterior algebras
\[
 P_v:\Omega^\bullet(M)^K\longrightarrow\mathcal B_v.
\]
Its inverse is
\[
 P_v^{-1}\eta
 =(\pi^*)^{-1}\bigl(\eta-\alpha\wedge\iota_H\eta\bigr).
\]
Here $(\pi^*)^{-1}$ denotes descent of an ordinary Hopf-basic form.
Under this isomorphism, exterior differentiation becomes
\begin{equation}\label{eq:de}
 d_v\beta=d\beta-k_v^{-1}F\wedge\iota_{T_v}\beta,
 \qquad dP_v\beta=P_vd_v\beta.
\end{equation}
In particular,
\[
 d_v^2\beta=0\qquad\text{for }\beta\in\Omega^\bullet(M)^K.
\]
On arbitrary forms on $M$,
\begin{equation}\label{eq:d-square}
 d_v^2=-k_v^{-1}F\wedge\Lie_{T_v}.
\end{equation}
The map $P_v$ and its inverse are smooth.
\end{lemma}
\begin{proof}
At each $p\in S^7$ with $x=\pi(p)$, define the linear map
\[
 \begin{aligned}
 \widetilde\ell_{v,p}:T_pS^7\longrightarrow T_xM,\qquad
 \widetilde\ell_{v,p}(Y)
  &=d\pi_p\bigl(Y-k_v(p)^{-1}\alpha_p(Y)H_v(p)\bigr)\\
  &=d\pi_p(Y)-k_v(p)^{-1}\alpha_p(Y)(T_v)_x.
 \end{aligned}
\]
Since $\alpha_p(H_v(p))=k_v(p)>0$, we have the direct sum
$T_pS^7=\ker\alpha_p\oplus\R H_v(p)$, with
$\ker\widetilde\ell_{v,p}=\R H_v(p)$ and
$\widetilde\ell_{v,p}|_{\ker\alpha_p}=d\pi_p|_{\ker\alpha_p}$.

On any one-form $\theta$ on $M$,
$\widetilde\ell_{v,p}^*\theta_x=\pi^*\theta_p-k_v(p)^{-1}\alpha_p\pi^*(\iota_{T_v}\theta)_p$;
taking exterior products kills all terms with two or more factors of
$\alpha$, giving
\begin{equation}\label{eq:P-pullback}
 (P_v\beta)_p=\widetilde\ell_{v,p}^*\beta_{\pi(p)}
\end{equation}
in every degree. Thus $P_v$ is multiplicative and satisfies
$\iota_{H_v}P_v\beta=0$. Since every ingredient is invariant under the
Hopf circle and $K$, we also have $\Lie_{H_v}P_v\beta=0$, so
$P_v\beta\in\mathcal B_v$.

For an $H$-invariant form $\eta$ on $S^7$, put
$\mathcal H\eta=\eta-\alpha\wedge\iota_H\eta$, which is $H$-basic.
Directly from \eqref{eq:P}, $\mathcal H P_v\beta=\pi^*\beta$, so $P_v$
is injective. Conversely, given $\eta\in\mathcal B_v$, write
$\pi^*\beta=\mathcal H\eta$ with $\beta\in\Omega^\bullet(M)^K$. Then
$\eta$ and $P_v\beta$ both vanish on $H_v$ and agree on $\ker\alpha$,
hence $\eta=P_v\beta$ on $T_pS^7=\ker\alpha_p\oplus\R H_v(p)$. The
inverse of $P_v$ is therefore $(\pi^*)^{-1}\mathcal H$.

Differentiating \eqref{eq:P} gives
\[
 \begin{aligned}
 dP_v\beta
 &=\pi^*(d\beta)-d(k_v^{-1})\wedge\alpha\wedge\pi^*(\iota_{T_v}\beta)\\
 &\quad{}-k_v^{-1}\pi^*F\wedge\pi^*(\iota_{T_v}\beta)
          +k_v^{-1}\alpha\wedge\pi^*(d\iota_{T_v}\beta),
 \end{aligned}
\]
so $\mathcal H dP_v\beta=\pi^*(d\beta-k_v^{-1}F\wedge\iota_{T_v}\beta)$.
Because exterior differentiation preserves $\mathcal B_v$, applying
$P_v$ proves \eqref{eq:de}, and $P_vd_v^2\beta=d^2P_v\beta=0$ gives
$d_v^2=0$ on $\Omega^\bullet(M)^K$.

On an arbitrary form $\beta$,
using $dF=0$, $d(k_v^{-1})=-k_v^{-2}dh_v$, and $\iota_{T_v}F=-dh_v$,
we compute
\[
 \begin{aligned}
 d_v^2\beta
 &=-d(k_v^{-1})\wedge F\wedge\iota_{T_v}\beta
   -k_v^{-1}F\wedge(d\iota_{T_v}+\iota_{T_v}d)\beta\\
 &\quad{}+k_v^{-2}F\wedge\iota_{T_v}(F\wedge\iota_{T_v}\beta)\\
 &=-k_v^{-1}F\wedge\Lie_{T_v}\beta,
 \end{aligned}
\]
proving \eqref{eq:d-square}. Since both $d$ and $\iota_{T_v}$ are
graded derivations of odd degree and $F$ has degree two, $d_v$ is a
local real graded derivation of degree $+1$ on all forms.

Finally, for each fixed integer $r\ge0$, $C^r(M)$ is a Banach algebra
under an equivalent submultiplicative norm, and $v\mapsto h_v$ is
linear. Thus the  series
\[
 k_v^{-1}=\frac{1}{1+h_v}=\sum_{m=0}^{\infty}(-h_v)^m
\]
converges in $C^r(M)$ on a neighborhood of $v=0$ as a series of
homogeneous polynomials in $(x,y)$, giving analytic dependence on $v$,
and $d_v-d=-k_v^{-1}F\wedge\iota_{T_v}$ is a zeroth-order operator of
size $O(\|v\|)$.
\end{proof}

\begin{lemma}\label{lem:stokes}
For a $K$-invariant five-form $\gamma$ on $M$,
\begin{equation}\label{eq:weighted-stokes}
 \int_M k_v^{-1}d_v\gamma=0.
\end{equation}
If $K$-invariant forms $\eta,\zeta$ on $M$ have degrees
$p,5-p$, respectively,
\begin{equation}\label{eq:weighted-parts}
 \int_M k_v^{-1}d_v\eta\wedge\zeta
 =(-1)^{p+1}\int_M k_v^{-1}\eta\wedge d_v\zeta.
\end{equation}
\end{lemma}
\begin{proof}
Because $F\wedge\gamma$ has degree seven on the six-manifold $M$, it
vanishes identically. Contracting with $T_v$ and using
$\iota_{T_v}F=-dh_v$ gives $dh_v\wedge\gamma=F\wedge\iota_{T_v}\gamma$,
and hence the pointwise identity
\[
 d(k_v^{-1}\gamma)
 =-k_v^{-2}dh_v\wedge\gamma+k_v^{-1}d\gamma
 =k_v^{-1}\bigl(d\gamma-k_v^{-1}F\wedge\iota_{T_v}\gamma\bigr)
 =k_v^{-1}d_v\gamma.
\]
Integrating over compact $M$ yields \eqref{eq:weighted-stokes} by
Stokes' theorem, and applying it to $\eta\wedge\zeta$ via the graded
Leibniz rule for $d_v$ gives \eqref{eq:weighted-parts}.
\end{proof}

\subsection{Transverse structures and local six-manifolds}

We define transverse $\SU(3)$-structures and nearly K\"ahler
structures for foliations of codimension six, and then interpret
the operator $d_v$ in this framework.

Let $N$ be a smooth manifold with a regular foliation $\mathcal F$
of codimension six and oriented normal bundle
\[
 Q=TN/T\mathcal F.
\]
The space of basic $r$-forms is
\[
 \Omega_{\mathrm{bas}}^r(N,\mathcal F)
 =
 \left\{
 \eta\in\Omega^r(N):
 \iota_X\eta=0,\quad \Lie_X\eta=0
 \text{ for every }X\in\Gamma(T\mathcal F)
 \right\}.
\]
The first condition makes $\eta_p$ a differential form on $Q_p$.
The second expresses invariance under the maps between transverse 
spaces induced by following the leaves.
Exterior differentiation preserves basic forms, and we write
\[
 d_{\mathrm{bas}}
 =d|_{\Omega_{\mathrm{bas}}^\bullet(N,\mathcal F)}.
\]

\begin{definition}\label{def:transverse-su3}
A \emph{transverse positive $\SU(3)$-structure} on
$(N,\mathcal F)$ is a pair of real basic forms
\[
 \omega\in\Omega_{\mathrm{bas}}^2(N,\mathcal F),
 \qquad
 \rho\in\Omega_{\mathrm{bas}}^3(N,\mathcal F)
\]
whose induced forms on every oriented fiber $Q_p$ define a
positive $\SU(3)$-structure.
We denote by $\widehat\rho$ the three-form obtained by taking
the Hitchin dual on each fiber of $Q$.
\end{definition}

The Hitchin dual is defined fiberwise on $Q$, so $\widehat\rho$ is horizontal. Since the construction commutes with pullback by leafwise flows and $\rho$ is invariant along the leaves, $\widehat\rho$ is also basic. Therefore we obtain
\[
 \omega\wedge\rho=0,\qquad
 \frac16\omega^3=\frac14\rho\wedge\widehat\rho,
\]
and the induced metric
\[
 g_Q(u,v)=\omega(u,J_\rho v)
\]
is positive definite on $Q$ and invariant along the leaves.

\begin{definition}\label{def:transverse-nk}
A transverse positive $\SU(3)$-structure $(\omega,\rho)$
is called a \emph{transverse nearly
K\"ahler structure} if
\begin{equation}\label{eq:transverse-nk}
 d_{\mathrm{bas}}\omega=3\rho,
 \qquad
 d_{\mathrm{bas}}\widehat\rho=-2\omega^2.
\end{equation}
\end{definition}

These definitions have a local six-dimensional interpretation.
A foliated chart is a submersion
\[
 q_i:U_i\longrightarrow B_i,
 \qquad \dim B_i=6,
\]
whose fibers are connected pieces of leaves.
In coordinates $(y,x)$, where $y$ parametrizes the leaves,
basic forms contain only the differentials $dx^j$ and have
coefficients depending only on $x$.
Thus there are unique forms $\omega_i,\rho_i$ on $B_i$ such that
\[
 \omega|_{U_i}=q_i^*\omega_i,\qquad
 \rho|_{U_i}=q_i^*\rho_i.
\]
They define positive $\SU(3)$-structures on the spaces $B_i$,
and the changes between these local spaces preserve the $\SU(3)$-structure. Since pullback by $q_i$ is injective and
commutes with exterior differentiation,
\eqref{eq:transverse-nk} is equivalent to
\[
 d\omega_i=3\rho_i,\qquad
 d\widehat\rho_i=-2\omega_i^2
\]
on every $B_i$. 

We now apply these definitions to $S^7$.
For each $v\in\R^2$ with $\|v\|_\infty<1$, the vector field
$H_v$ generates a one-dimensional foliation
$\mathcal F_v$, with normal bundle
\[
 Q_v=TS^7/\R H_v.
\]
Because $H_v$ spans the tangent bundle of the
foliation, its basic forms are precisely those satisfying
\[
 \iota_{H_v}\eta=0,\qquad
 \Lie_{H_v}\eta=0.
\]

Since $\ker\widetilde\ell_{v,p}=\R H_v(p)$, the map $\widetilde\ell_{v,p}$
from the proof of Lemma~\ref{lem:transport} descends to a smooth vector
bundle isomorphism $\ell_v:Q_v\to\pi^*TM$, given pointwise by
\begin{equation}\label{eq:transverse-identification}
 \ell_{v,p}:Q_{v,p}\longrightarrow T_{\pi(p)}M,\qquad
 [Y]\longmapsto d\pi_p\left(Y-\frac{\alpha_p(Y)}{k_v(p)}H_v(p)\right).
\end{equation}
We orient $Q_v$ using this isomorphism and the fixed orientation of $M$.
If $\operatorname{pr}_{v,p}:T_pS^7\to Q_{v,p}$ is the quotient map, then
\eqref{eq:P-pullback} reads
$(P_v\beta)_p=\operatorname{pr}_{v,p}^*\ell_{v,p}^*\beta_{\pi(p)}$
in every degree. Thus the form induced by $P_v\beta$ on $Q_{v,p}$ is
$\ell_{v,p}^*\beta_{\pi(p)}$, so $P_v$ identifies $K$-invariant positive
$\SU(3)$-structures on $M$ with $(H,K)$-invariant transverse positive
$\SU(3)$-structures on $(S^7,\mathcal F_v)$. The following lemma gives
the corresponding local description.

\subsection{Local transverse geometry and gauge transformations}
\begin{lemma}\label{lem:local-transverse}
Fix $v\in\R^2$ with $\|v\|_\infty<1$.
Around every point of $S^7$ there are coordinates
\[
 U\simeq(-c,c)\times B,\qquad \dim B=6,
\]
in which $H_v=\partial_s$.
Let $q:U\to B$ be the projection, and orient $B$ using
$Q_v$ and the isomorphisms induced by $dq$.

For each $\beta\in\Omega^r(M)^K$, there is a unique smooth
form $\beta_B$ on $B$ satisfying
\begin{equation}\label{eq:transverse-differential}
 (P_v\beta)|_U=q^*\beta_B,\qquad
 (P_vd_v\beta)|_U=q^*(d_B\beta_B),
\end{equation}
where $d_B$ is the ordinary exterior derivative on $B$.

If $R\in\Omega^3(M)^K$ is stable of complex type, then $R_B$
is stable of complex type and
\begin{equation}\label{eq:transverse-dual}
 (P_v\widehat R)|_U=q^*\widehat{R_B}.
\end{equation}
Similarly, for every stable four-form $S\in\Omega^4(M)^K$,
we have
\[
(P_v\omega_S)|_U=q^*\omega_{S_B}.
\] In particular,
\[
 d_vR=0\quad\Longrightarrow\quad
 d_v\widehat R\text{ has type }(2,2)\text{ for }J_R.
\]
\end{lemma}
\begin{proof}
The flow-box theorem gives the stated coordinates. A basic form has
no $ds$ component and its coefficients are independent of $s$, so it
has a unique expression $q^*\beta_B$. The compositions
$\ker\alpha_p\to Q_{v,p}\to T_{q(p)}B$ are orientation-preserving
isomorphisms, identifying the pointwise exterior algebras on $M$, $Q_v$,
and $B$. By Lemma~\ref{lem:transport},
$(P_vd_v\beta)|_U=d(P_v\beta)|_U=d(q^*\beta_B)=q^*(d_B\beta_B)$,
proving \eqref{eq:transverse-differential}. The identities for $\widehat R$ and $\omega_S$ follow from
the fact that $\mathcal H_3$ and $\mathcal H_4$ commute with
pullback by orientation-preserving linear isomorphisms. The last assertion follows directly from
Lemma~\ref{lem:closed-stable-derivation} applied to the local real
graded derivation $\delta=d_v$.
\end{proof}

It follows that a $K$-invariant positive $\SU(3)$-structure
$(\omega,\rho,\widehat\rho)$ on $M$ satisfies
\[
 d_v\omega=3\rho,\qquad d_v\widehat\rho=-2\omega^2
\]
if and only if
\[
 (P_v\omega,P_v\rho,P_v\widehat\rho)
\]
defines a transverse nearly K\"ahler structure on
$(S^7,\mathcal F_v)$. 

This interpretation applies to every real parameter. At rational parameters the
leaves are the orbits of a weighted circle, and the forms descend
as in Section~\ref{sec:descent}. At the other parameters the same
basic forms still define a transverse nearly K\"ahler structure.

\begin{lemma}\label{lem:transverse-flow}
Let $V$ be a $K$-invariant smooth vector field on $M$, and let
$\varphi_s$ be the flow of its ordinary Hopf horizontal lift. Put
\[
 \Psi_{v,s}=P_v^{-1}\varphi_s^*P_v.
\]
These maps are algebra automorphisms of $\Omega^\bullet(M)^K$ and satisfy
\[
 \Psi_{v,s+t}=\Psi_{v,s}\Psi_{v,t},\qquad
 d_v\Psi_{v,s}=\Psi_{v,s}d_v.
\]
They preserve positive $\SU(3)$-structures. Their infinitesimal action is
\begin{equation}\label{eq:transverse-Lie}
 \Lie_V^v=d_v\iota_V+\iota_Vd_v
 =\Lie_V-k_v^{-1}(\iota_VF)\wedge\iota_{T_v}.
\end{equation}
\end{lemma}
\begin{proof}
Let $V^{\mathrm{hor}}$ be the ordinary Hopf horizontal lift of $V$, so that
\[
 d\pi_p(V^{\mathrm{hor}}_p)=V_{\pi(p)},
 \qquad \alpha(V^{\mathrm{hor}})=0.
\]

The connection is invariant under the Hopf circle and the torus $K$. Uniqueness of horizontal lifting, together
with the invariance of $V$, shows that, for $j=1,2$,
\[
 [V^{\mathrm{hor}},H]=[V^{\mathrm{hor}},\widetilde T_j]=0,
 \qquad [V^{\mathrm{hor}},H_v]=0.
\]

Let $\varphi_s$ and $\psi_s$ be the flows of
$V^{\mathrm{hor}}$ on $S^7$ and $V$ on $M$, respectively.
Both exist for all $s\in\R$ by compactness.
Uniqueness of integral curves gives
$\pi\circ\varphi_s=\psi_s\circ\pi$.
Moreover, 
$(\varphi_s)_*H_v=H_v$, and hence
\[
 \iota_{H_v}\varphi_s^*
   =\varphi_s^*\iota_{H_v},
 \qquad
 \Lie_{H_v}\varphi_s^*
   =\varphi_s^*\Lie_{H_v}.
\]
Thus $\varphi_s^*$ preserves $H_v$-basic forms and
invariance under the Hopf circle and $K$.

By Lemma~\ref{lem:transport},
$\Psi_{v,s}=P_v^{-1}\varphi_s^*P_v$
is therefore well defined on $\Omega^\bullet(M)^{K}$.
The flow identity and multiplicativity of $P_v$ give
$\Psi_{v,s+t}=\Psi_{v,s}\Psi_{v,t}$, $\Psi_{v,0}=\mathrm{Id}$,
and each $\Psi_{v,s}$ preserves exterior products.
The identity $dP_v=P_v d_v$ also gives
$d_v\Psi_{v,s}=\Psi_{v,s}d_v$.

Since $(\varphi_s)_*H_v=H_v$ and $\varphi_0=\Id$, the differential
$d\varphi_s$ induces a continuous family of orientation-preserving
bundle automorphisms of $Q_v=TS^7/\R H_v$ covering $\varphi_s$. Thus
$\varphi_s^*$ preserves $(H,K)$-invariant transverse positive
$\SU(3)$-structures on $(S^7,\mathcal F_v)$. Because $P_v$ identifies
these with $K$-invariant positive $\SU(3)$-structures on $M$, each
$\Psi_{v,s}=P_v^{-1}\varphi_s^*P_v$ preserves positive
$\SU(3)$-structures.

For any $\beta\in\Omega^\bullet(M)^K$, the conditions
$\alpha(V^{\mathrm{hor}})=0$ and $d\pi(V^{\mathrm{hor}})=V$ imply
$\widetilde\ell_{v,p}(V^{\mathrm{hor}}_p)=V_{\pi(p)}$. Hence
\eqref{eq:P-pullback} yields
\[
 \iota_{V^{\mathrm{hor}}}P_v\beta
 =\iota_{V^{\mathrm{hor}}}(\widetilde\ell_v^*\beta)
 =\widetilde\ell_v^*(\iota_V\beta)=P_v\iota_V\beta.
\]
Differentiating at $s=0$ and applying Cartan's formula gives
\[
 \left.\frac{d}{ds}\right|_{s=0}\Psi_{v,s}\beta
 =P_v^{-1}(d\iota_{V^{\mathrm{hor}}}+\iota_{V^{\mathrm{hor}}}d)P_v\beta
 =(d_v\iota_V+\iota_Vd_v)\beta.
\]
Since $\iota_{T_v}\iota_V+\iota_V\iota_{T_v}=0$, expanding $d_v$ gives
$(d_v\iota_V+\iota_Vd_v)\beta=\Lie_V\beta-k_v^{-1}(\iota_VF)\wedge\iota_{T_v}\beta$,
proving \eqref{eq:transverse-Lie}.
\end{proof}

For a fixed direction $u=(u_1,u_2)$, we shall use the scalar parameter
$t$ and abbreviate
\[
 T=T_u,\quad h=h_u,\quad k=k_{tu}=1+th,
 \qquad d_t:=d_{tu}=d-\frac{t}{1+th}F\wedge\iota_T.
\]
We also write $P_t=P_{tu}$, $\Psi_{t,s}=\Psi_{tu,s}$, and $\Lie_V^t=\Lie_V^{tu}$. These abbreviations are confined to the formal construction in
Section~\ref{sec:formal}. It requires only $k>0$, for example
$|t|\|u\|_\infty<1$.

\section{Linear equations at the homogeneous structure}\label{sec:linear}

There are two linear problems in the construction. To find the
coefficients of a formal solution, we will solve a linearized equation
on exact forms. To prove convergence, we will use a second-order
operator on compatible variations of the  $\SU(3)$-structure.
Both problems are posed on the fixed compact nearly K\"ahler manifold $M=(\CP^3,\omega_0,\rho_0,\widehat\rho_0,g_0)$.
We first recall the solvability result for the former and then establish
the ellipticity and invertibility needed for the latter.

\subsection{The range on exact forms}
Write $\Omega^q_{\mathrm{exact}}=d\Omega^{q-1}(M)$ for the space of
smooth exact $q$-forms. Let $\Omega^2_8$ denote the primitive real
$(1,1)$-forms:
\[
 \Omega^2_8
 =\{\xi\in\Omega^2(M):
     \xi(J_0\,\cdot,J_0\,\cdot)=\xi,\ 
     \xi\wedge\omega_0^2=0\},
 \qquad
 \Omega^4_8=*_0\Omega^2_8.
\]
Here and below $*_0$ is the Hodge star of $g_0$, $d^*$ is the
corresponding codifferential, and
$\Delta=dd^*+d^*d$ is the nonnegative Hodge Laplacian. We define the
finite-dimensional space
\begin{equation}\label{eq:obstruction-space}
 \mathcal O_{12}
 =\{\xi\in\Omega^2_8:d^*\xi=0,\ \Delta\xi=12\xi\}.
\end{equation}

Using the stable-form derivatives from \eqref{eq:stable-linear},
consider
\begin{equation}\label{eq:aug-linear}
 \begin{aligned}
 \mathcal A(r,s,Z)=\bigl(&d\bigl(D\mathcal H_4(S_0)[s]\bigr)-3r,d\bigl(D\mathcal H_3(\rho_0)[r]\bigr)
                         +4s+d*_0d(\iota_Z\rho_0)\bigr).
 \end{aligned}
\end{equation}
The variables $r$ and $s$ are independent exact forms of degrees
three and four; $Z$ is a smooth vector field on $M$.
In particular, \eqref{eq:aug-linear} can be defined as an equation on a larger
space than the tangent space to $\SU(3)$-structures.

The following theorem is the linear solvability result. We state
\cite[Proposition~4.12]{Foscolo} on $M$;
the cited result applies more generally to compact nearly
K\"ahler six-manifolds that are not
isometric to the round six-sphere.

\begin{theorem}[{\cite[Proposition~4.12]{Foscolo}}]\label{thm:foscolo-range}
On $(M,\omega_0,\rho_0,\widehat\rho_0)$, restrict the operator
$\mathcal A$ in \eqref{eq:aug-linear} to smooth triples $(r,s,Z)$
with $Z\in\Gamma(TM)$ and
\begin{equation}\label{eq:range-slice}
 r\in\Omega^3_{\mathrm{exact}},\qquad
 s=d(g\widehat\rho_0)+s_8,\qquad
 g\in C^\infty(M),\quad
 s_8\in\Omega^4_8\cap\Omega^4_{\mathrm{exact}}.
\end{equation}
For a smooth exact pair
$(u,v)\in\Omega^3_{\mathrm{exact}}\oplus\Omega^4_{\mathrm{exact}}$,
the equation $\mathcal A(r,s,Z)=(u,v)$ has a smooth solution in
the form of \eqref{eq:range-slice} if and only if
\begin{equation}\label{eq:range-obstruction}
 \langle d^*u+3*_0v,\xi\rangle_{L^2}=0
 \quad\text{for every }\xi\in\mathcal O_{12}.
\end{equation}
\end{theorem}

For completeness, the role of writing $s$ as this form can be seen directly from
the exact-form decomposition in \cite[Proposition~3.22]{Foscolo}.
An arbitrary exact four-form can be written
\[
 s=d(\iota_Y S_0)+d(g\widehat\rho_0)+s_8,
 \qquad S_0=\tfrac12\omega_0^2.
\]
Since $dS_0=0$, the first term is $\Lie_Y S_0$. Simultaneously
subtracting $\Lie_Y\rho_0$ from $r$ and $\Lie_Y S_0$ from $s$
does not change \eqref{eq:aug-linear}: this pair is an infinitesimal
diffeomorphism of the background equations. Thus we can remove these terms.

On the homogeneous nearly K\"ahler $\CP^3$, one has
\begin{equation}\label{eq:obstruction-vanishing}
 \mathcal O_{12}=0.
\end{equation}
Indeed, \cite[Theorem~4.2]{MNS} identifies the space
$\mathcal O_{12}$ defined in \eqref{eq:obstruction-space}
with the space of infinitesimal nearly K\"ahler deformations,
which is trivial by \cite[Theorem~5.10]{MS}.

\begin{corollary}\label{cor:range}
For every smooth exact pair $(u,v)$ of degrees three and four,
there exist smooth exact forms $r,s$ and a smooth vector field
$Z$ such that
\[
 \mathcal A(r,s,Z)=(u,v).
\]
If $u$ and $v$ are $\cK$-invariant, the solution and potentials
$r=da$, $s=db$ can all be chosen $\cK$-invariant.
\end{corollary}
\begin{proof}
Theorem~\ref{thm:foscolo-range} applies to the homogeneous
nearly K\"ahler $\CP^3$. Equation
\eqref{eq:obstruction-vanishing} makes
\eqref{eq:range-obstruction} vacuous and gives a smooth solution
$(r,s,Z)$ in \eqref{eq:range-slice}. Since $r$ and $s$ are exact,
choose smooth potentials $a,b$ such that $r=da$ and $s=db$.

Now suppose that $u$ and $v$ are $\cK$-invariant.
Since $\cK$ is compact, it admits a Haar measure
$\mu_K$, with $\mu_K(\cK)=1$. Define
\[
 \bar a=\int_{\cK}g^*a\,d\mu_K(g),\qquad
 \bar b=\int_{\cK}g^*b\,d\mu_K(g),\qquad
 \bar Z=\int_{\cK}g^*Z\,d\mu_K(g),
\]
where $g^*Z=(dg)^{-1}\circ Z\circ g$.
These averages are smooth and $\cK$-invariant.
Exterior differentiation commutes with pullback and integration,
so
\[
 \bar r:=d\bar a=\int_{\cK}g^*r\,d\mu_K(g),
 \qquad
 \bar s:=d\bar b=\int_{\cK}g^*s\,d\mu_K(g).
\]
In particular, $\bar r$ and $\bar s$ are exact and have
$\cK$-invariant potentials. By linearity and
$\cK$-equivariance of $\mathcal A$,
\begin{align*}
 \mathcal A(\bar r,\bar s,\bar Z)
 &=\int_{\cK}\mathcal A(g^*r,g^*s,g^*Z)\,d\mu_K(g)\\
 &=\int_{\cK}g^*\mathcal A(r,s,Z)\,d\mu_K(g)=(u,v).
\end{align*}
Thus $(\bar r,\bar s,\bar Z)$ is the required invariant solution.
\end{proof}

\subsection{Compatible variations and their symbols}
\begin{definition}\label{def:compatible-variations}
Let $\cE\to M$ be the vector bundle whose fiber $\cE_x$ is the
tangent space to the space of positive algebraic $\SU(3)$-structures
on $T_xM$, at $(\omega_0,\rho_0,\widehat\rho_0)_x$.
Its fibers have dimension $28$ and are naturally subspaces of
$\Lambda^2T^*M\oplus\Lambda^3T^*M\oplus\Lambda^3T^*M$.
\end{definition}
Thus $\cE$ is a rank-$28$ vector bundle over the six-dimensional
manifold $M$. For a section $\gamma=(\dot\omega,\dot\rho,\dot{\widehat\rho})$ and a vector field $V$,
define
\begin{align}
 \cD\gamma
  &=\bigl(d\dot\omega-3\dot\rho,\ d\dot\rho,\
       d\dot{\widehat\rho}+4\omega_0\wedge\dot\omega\bigr),
       \label{eq:D}\\
 \cL V
  &=\bigl(\Lie_V\omega_0,\Lie_V\rho_0,
                       \Lie_V\widehat\rho_0\bigr).
       \label{eq:L}
\end{align}
The target of $\cD$ is the bundle
\[
 \mathcal B
 =\Lambda^3T^*M\oplus\Lambda^4T^*M\oplus\Lambda^4T^*M.
\]
We give $\cE$ and $\mathcal B$ the sums of the 
inner products induced by $g_0$, and take all formal adjoints with respect to
these metrics and $\vol_{g_0}$. Diffeomorphism invariance of
the background nearly K\"ahler structure implies $\cD\cL=0$.

The ellipticity of the operator below will be checked directly
for the system \eqref{eq:D}. The deformation results of
\cite{MNS,MS} will be used  in identifying its kernel.

\begin{lemma}\label{lem:symbol}
For every nonzero real covector $\xi\in T_x^*M$,
\[
 \ker\sigma_\xi(\cD)=\im\sigma_\xi(\cL),
 \qquad \sigma_\xi(\cL)\text{ is injective}.
\]
In particular, both $\cL^*\cL$ and the second-order operator
\begin{equation}\label{eq:normal}
 \cN=\cD^*\cD+\cL\cL^*
\end{equation}
are strongly elliptic.
\end{lemma}
\begin{proof}
All calculations are pointwise; we omit the conventional factor $i$
in first-order principal symbols. The zeroth-order terms in \eqref{eq:D}
do not contribute to  the symbol, and Cartan's formula gives
\begin{align*}
 \sigma_\xi(\cD)\gamma
 &=(\xi\wedge\dot\omega,\ \xi\wedge\dot\rho,\ \xi\wedge\dot{\widehat\rho}),\\
 \sigma_\xi(\cL)V
 &=(\xi\wedge\iota_V\omega_0,\ \xi\wedge\iota_V\rho_0,\ \xi\wedge\iota_V\widehat\rho_0).
\end{align*}
Since $\sigma_\xi(\cL)V$ is the derivative at $t=0$ of the background
triple pulled back by $\Id+tV\otimes\xi$, it lies in $\cE_x$, and
$\im\sigma_\xi(\cL)\subseteq\ker\sigma_\xi(\cD)$.

Work in $\Lambda^\bullet T_x^*M\otimes\C$ with bidegrees for $J_0$,
writing $\Omega_0=\rho_0+i\widehat\rho_0=\theta^1\wedge\theta^2\wedge\theta^3\in\Lambda^{3,0}$
and $\xi=\zeta+\bar\zeta$ with $\zeta=\xi^{1,0}\ne0$. Every
$\gamma=(\dot\omega,\dot\rho,\dot{\widehat\rho})\in\cE_x$ is tangent
to a curve $A_t^*(\omega_0,\rho_0,\widehat\rho_0)$ with $A_0=\Id$, so
differentiating $A_t^*\Omega_0$ replaces at most one $(1,0)$-factor and
gives
\[
 \dot\Omega:=\dot\rho+i\dot{\widehat\rho}\in\Lambda^{3,0}\oplus\Lambda^{2,1}.
\]
Moreover, the real-linear map $T_xM\to\Lambda^{2,0}$,
$V\mapsto\iota_V\Omega_0=\iota_{V^{1,0}}\Omega_0$, is an isomorphism
(both spaces have real dimension six, and
$\iota_{V^{1,0}}\Omega_0=0$ forces $V^{1,0}=0$, hence $V=0$).

If $\sigma_\xi(\cL)V=0$, then $\xi\wedge\iota_V\Omega_0=0$; its
$(2,1)$-component is $\bar\zeta\wedge\iota_V\Omega_0=0$, which forces
$\iota_V\Omega_0=0$ since $\bar\zeta\ne0$, and hence $V=0$. Thus
$\sigma_\xi(\cL)$ is injective.

Conversely, take $\gamma\in\ker\sigma_\xi(\cD)$, so $\xi\wedge\dot\omega=0$
and $\xi\wedge\dot\Omega=0$. Writing $\dot\Omega=\dot\Omega^{3,0}+\dot\Omega^{2,1}$
and using $\Lambda^{4,0}=0$, the $(2,2)$- and $(3,1)$-components of
$(\zeta+\bar\zeta)\wedge\dot\Omega=0$ read
\[
 \bar\zeta\wedge\dot\Omega^{2,1}=0,\qquad
 \bar\zeta\wedge\dot\Omega^{3,0}+\zeta\wedge\dot\Omega^{2,1}=0.
\]
The first equation gives $\dot\Omega^{2,1}=\bar\zeta\wedge\eta$ for a
unique $\eta\in\Lambda^{2,0}$; substituting into the second gives
$\bar\zeta\wedge(\dot\Omega^{3,0}-\zeta\wedge\eta)=0$, so
$\dot\Omega^{3,0}=\zeta\wedge\eta$ and therefore
\[
 \dot\Omega=\xi\wedge\eta=\xi\wedge\iota_V\Omega_0
\]
for a unique $V\in T_xM$.

Taking real and imaginary parts, we obtain
\[
 \widetilde\gamma
 :=\gamma-\sigma_\xi(\cL)V
 =(\dot\omega-\xi\wedge\iota_V\omega_0,0,0)
 =:(\widetilde\omega,0,0).
\]
Since both $\gamma$ and $\sigma_\xi(\cL)V$ belong to
$\ker\sigma_\xi(\cD)\subset\cE_x$, we have
$\widetilde\gamma\in\cE_x$ and
$\xi\wedge\widetilde\omega=0$. Differentiating \eqref{eq:compatibility}
gives $\widetilde\omega\wedge\rho_0=0$ and $\widetilde\omega\wedge\omega_0^2=0$.
The $(2,3)$-component of $\widetilde\omega\wedge\rho_0=0$ is
$\tfrac12\widetilde\omega^{2,0}\wedge\overline{\Omega_0}=0$, so
$\widetilde\omega\in\Lambda^{1,1}$. Then the $(2,1)$- and
$(1,2)$-components of $\xi\wedge\widetilde\omega=0$ give
$\zeta\wedge\widetilde\omega=\bar\zeta\wedge\widetilde\omega=0$, forcing
$\widetilde\omega=c\,i\zeta\wedge\bar\zeta$ for some $c\in\R$.

In an adapted orthonormal coframe \eqref{eq:standard-forms} with
$\xi=|\xi|e^6$, we have $\zeta=-\tfrac{i|\xi|}{2}(e^5+ie^6)$ and
$i\zeta\wedge\bar\zeta=\tfrac12|\xi|^2 e^{56}$, so
\[
 (i\zeta\wedge\bar\zeta)\wedge\omega_0^2=|\xi|^2 e^{123456}\ne0.
\]
Hence $c=0$ and $\gamma=\sigma_\xi(\cL)V$, proving
$\ker\sigma_\xi(\cD)=\im\sigma_\xi(\cL)$.

For strong ellipticity, observe that
$\langle\sigma_\xi(\cL^*\cL)V,V\rangle=|\sigma_\xi(\cL)V|^2>0$ whenever
$\xi\ne0$ and $V\ne0$, while
\[
 \langle\sigma_\xi(\cN)\gamma,\gamma\rangle
 =|\sigma_\xi(\cD)\gamma|^2+|\sigma_\xi(\cL)^*\gamma|^2
\]
vanishes for $\xi\ne0$ only when
$\gamma\in\ker\sigma_\xi(\cD)\cap(\im\sigma_\xi(\cL))^\perp=\{0\}$.
Compactness of the unit sphere bundles over $M$ therefore yields
uniform positive lower bounds for both principal quadratic forms.
\end{proof}

\begin{remark}
Applying $d$ to $d\dot\omega=3\dot\rho$ gives $d\dot\rho=0$.
With $d\dot\rho$ as the second component of $\cD\gamma$ in
\eqref{eq:D}, the last two equations of $\sigma_\xi(\cD)\gamma=0$
combine to give
\[
 \xi\wedge\dot\Omega
 =\xi\wedge\dot\rho+i\,\xi\wedge\dot{\widehat\rho}=0.
\]
For $\xi\ne0$, the proof of Lemma~\ref{lem:symbol} uses this identity
to write $\dot\Omega=\xi\wedge\iota_V\Omega_0$ for a unique
$V\in T_xM$.
\end{remark}

\subsection{Invertibility and an algebraic chart}
The infinitesimal deformation theorem
\cite[Theorem~4.2]{MNS} identifies the quotient of all compatible
solutions of the linearized nearly K\"ahler equations
by infinitesimal diffeomorphisms with $\mathcal O_{12}$.
Since $g$ and $J$ are determined algebraically by the positive
triple, its  tangent space is the bundle $\cE$ above.
Consequently \eqref{eq:obstruction-vanishing} gives
\begin{equation}\label{eq:infinitesimal-rigidity}
 \ker\cD=\im\cL
 \quad\text{on smooth sections}.
\end{equation}

We specify the notation used in the estimates. Write $\nabla^0$ for
the Levi--Civita connection of $(M,g_0)$. It induces a metric connection
$\nabla^{\mathcal W}$ on
\[
 \mathcal W=\Lambda^2T^*M\oplus\Lambda^3T^*M\oplus\Lambda^3T^*M.
\]
If $P_{\cE}:\mathcal W\to\cE$ is the fiberwise
$g_0$-orthogonal projection, we use the induced metric connection
\begin{equation}\label{eq:projected-connection}
 \nabla^{\cE}\gamma
   =(\Id_{T^*M}\otimes P_{\cE})\nabla^{\mathcal W}\gamma.
\end{equation}

\begin{definition}\label{def:sobolev-sections}
For a nonnegative integer $s$, the space $H^s(M;\cE)$ is the
completion of $\Gamma(\cE)$ in the norm
\begin{equation}\label{eq:sobolev-norm}
 \|\gamma\|_{H^s(M;\cE)}^2
 =\sum_{j=0}^s\int_M
       |(\nabla^{\cE})^j\gamma|_{g_0}^2\,\vol_{g_0}.
\end{equation}
In the iterated derivative, $\nabla^0$ acts on the cotangent
factors. We abbreviate this space by $H^s(\cE)$. Sobolev spaces
of vector fields and differential forms are defined in the same
way using $g_0$ and its induced connections.
\end{definition}

Every element of $\cK$ preserves the background triple, hence
$g_0$, $\nabla^0$, and $P_{\cE}$. Consequently the connection
\eqref{eq:projected-connection} is $\cK$-equivariant and
\begin{equation}\label{eq:invariant-sobolev-norm}
 \|g^*\gamma\|_{H^s(M;\cE)}=\|\gamma\|_{H^s(M;\cE)}
 \qquad(g\in\cK).
\end{equation}
In particular, balls centered at zero in these spaces are
preserved by $\cK$.

\begin{proposition}\label{prop:normal-inverse}
For every integer $j\ge0$, the operator
\[
 \cN:H^{j+2}(\cE)\longrightarrow H^j(\cE)
\]
is a bounded isomorphism. The operator $\cL^*\cL$ is strongly
elliptic on vector fields. If
\[
 \mathfrak{aut}_0=\{V:\cL V=0\},
\]
then $\mathfrak{aut}_0$ is the finite-dimensional space of
Killing fields preserving $(\omega_0,\rho_0,\widehat\rho_0)$, and
\[
 \cL^*\cL:
 H^{j+2}(TM)\cap\mathfrak{aut}_0^\perp
 \longrightarrow H^j(TM)\cap\mathfrak{aut}_0^\perp
\]
is a bounded isomorphism. The orthogonal complements are taken
in $L^2$.
\end{proposition}
\begin{proof}
If $\cN\gamma=0$ weakly, elliptic regularity first makes
$\gamma$ smooth. Integration by parts gives
\[
 0=\langle\cN\gamma,\gamma\rangle_{L^2}
   =\|\cD\gamma\|_{L^2}^2+\|\cL^*\gamma\|_{L^2}^2.
\]
By \eqref{eq:infinitesimal-rigidity}, $\gamma=\cL V$ for a
smooth vector field $V$. Hence
\[
 \|\gamma\|_{L^2}^2
   =\langle\cL V,\gamma\rangle_{L^2}
   =\langle V,\cL^*\gamma\rangle_{L^2}=0.
\]
Thus the kernel of $\cN$ is zero.

The compact elliptic estimate is
\begin{equation}\label{eq:elliptic-estimate}
 \|\gamma\|_{H^{j+2}}
 \le C_j\bigl(\|\cN\gamma\|_{H^j}+\|\gamma\|_{L^2}\bigr).
\end{equation}
At $j=0$, the last term can be removed. Otherwise there would
be a sequence with $\|\gamma_\ell\|_{H^2}=1$ and
$\|\cN\gamma_\ell\|_{L^2}\to0$. Rellich compactness gives an
$L^2$-convergent subsequence. Applying \eqref{eq:elliptic-estimate}
to $\gamma_\ell-\gamma_m$ along this subsequence shows that it is
Cauchy in $H^2$. Its limit would be a nonzero element of $\ker\cN$,
a contradiction.

The self-adjoint elliptic operator on compact $M$
is Fredholm, and its cokernel is its smooth kernel. It is
therefore surjective onto $L^2$. Higher elliptic regularity,
followed by \eqref{eq:elliptic-estimate}, proves the asserted
isomorphism for each $j$.

By Lemma~\ref{lem:symbol}, $\cL^*\cL$ is strongly elliptic. Its kernel is $\ker\cL$, since
$\langle\cL^*\cL V,V\rangle=\|\cL V\|^2$.
A vector field preserving the three forms preserves their
algebraically determined metric, so these are exactly the
Killing fields that preserve the background triple.
Self-adjoint Fredholm theory and elliptic regularity now give
the inverse on $\mathfrak{aut}_0^\perp$. In particular, a smooth
right-hand side orthogonal to $\mathfrak{aut}_0$ has a unique smooth
 solution in $\mathfrak{aut}_0^\perp$.
\end{proof}

All these operators commute with $\cK$. The subspace
$\mathfrak{aut}_0$ and its orthogonal complement are consequently
preserved by $\cK$, and the inverse on that complement maps
$\cK$-invariant right-hand sides to $\cK$-invariant solutions.

We finish by choosing local coordinates on the space of algebraic
$\SU(3)$-structures. We use the matrix-exponential construction
in \cite[Section~4.1, equation~(4.2)]{Foscolo}, choosing the
orthogonal complement of the stabilizer to make equivariance explicit.
These coordinates will be used both for the formal gauge and
for the analytic equation.

\begin{lemma}\label{lem:chart}
There is a smooth fiberwise real-analytic chart $\chi$, defined
on a uniform neighborhood of the zero section in $\cE$, with
values in positive $\SU(3)$-structures, such that
\[
 \chi(0)=(\omega_0,\rho_0,\widehat\rho_0),
 \qquad D\chi_0=\Id.
\]
The chart and its local inverse are equivariant under every
automorphism of the background $(M,\omega_0,\rho_0,\widehat \rho_0)$.
\end{lemma}
\begin{proof}
Use the Hilbert--Schmidt inner product induced by $g_0$ on
$\End(TM)$, and let $\mathfrak m$ be the orthogonal complement
of the stabilizer bundle $\mathfrak{su}(3)$.
The differential of pullback defines a bundle map
\[
 b:\End(TM)\longrightarrow\cE,\qquad
 b(A)=\left.\frac{d}{dt}\right|_{t=0}
       (\exp tA)^*(\omega_0,\rho_0,\widehat\rho_0).
\]
Its kernel is $\mathfrak{su}(3)$, so
$b|_{\mathfrak m}$ is a bundle isomorphism. If
$A_\gamma=(b|_{\mathfrak m})^{-1}\gamma$, set
\[
 \chi(\gamma)
   =(\exp A_\gamma)^*(\omega_0,\rho_0,\widehat\rho_0).
\]
Matrix exponentiation and pullback of forms are analytic
operations in each fiber, and the derivative at zero is
$b(A_\gamma)=\gamma$. The finite-dimensional analytic inverse
function theorem gives a local chart. Its coefficients depend
smoothly on the base point; compactness gives a common
neighborhood of the zero section.

Pullback by an invertible
linear map preserves the positive algebraic structure, so the
chart has values in positive $\SU(3)$-structures. The stabilizer, its orthogonal
complement, the map $b$, and exponentiation are all preserved
by automorphisms of the background. This proves equivariance, also
for the inverse.
\end{proof}

\section{Formal construction and gauge fixing}\label{sec:formal}

Fix an arbitrary direction $u\in\R^2$ and use the ray notation from Section~\ref{sec:transport}. We first solve the nearly K\"ahler equations to every order in
$t$ formally. Theorem~\ref{thm:foscolo-range} for the linearized equation applies to ordinary exact
forms at $t=0$, whereas the nonlinear equations involve
$d_t$. Our first task is therefore to prove that the leading
error at each order is exact. We will then remove
the auxiliary term and place the resulting formal structure
in a fixed linear gauge.

\subsection{Formal series and exactness of the leading coefficients}
Throughout this section, $\Omega^p(M)^{\cK}$ denotes smooth real
$\cK$-invariant $p$-forms. In particular, these forms are $T$-invariant.

\begin{definition}\label{def:formal-series}
Let $W$ be a real vector space. For a formal series
\[
 U=\sum_{j\ge0}t^jU_j\in W[[t]],
\]
write $[t^j]U=U_j$. We write $U=O(t^n)$ if
$U_0=\cdots=U_{n-1}=0$. A formal tensor is $\cK$-invariant if
each coefficient is $\cK$-invariant. A \emph{formal solution} of an
equation is a formal series satisfying the equation coefficient
by coefficient.
\end{definition}

In this section $W$ is a space of smooth forms, vector fields, or
bundle sections.

All operations are defined coefficient by coefficient. The coefficient of $t^n$ in a product is a sum over
$i+j=n$, and integration of a top-degree form means integration of
each coefficient. Equation~\eqref{eq:de} gives
\[
 d_t=d+\sum_{j\geq1}t^jD_j,
 \qquad
 D_j=(-1)^j h^{j-1}F\wedge\iota_T.
\]
Consequently the coefficient of any fixed degree in
$d_t U$ is a finite sum. The coefficient of the $t^n$ term is
\[
 [t^n](d_t U)
   =dU_n+\sum_{j=1}^nD_jU_{n-j}.
\]

\begin{definition}\label{def:formal-stable}
Let $R=R_0+O(t)$ be a formal three-form whose smooth
constant term $R_0$ is stable of complex type. Its formal Hitchin dual is the Taylor expansion of the analytic
map $\mathcal H_3$ from Definition~\ref{def:duality-maps} at $R_0$:
\begin{equation}\label{eq:formal-dual-definition}
 \widehat R
 =\sum_{m\ge0}\frac1{m!}
   D^m\mathcal H_3(R_0)[R-R_0,\ldots,R-R_0].
\end{equation}
Likewise, for $S=S_0+O(t)$ with
$S_0=\tfrac12\omega_0^2$, the formal form $\omega_S$ is defined by
the Taylor expansion of $\mathcal H_4$, the inverse branch in \eqref{eq:stable-four}
that takes $S_0$ to $\omega_0$.
A \emph{formal positive $\SU(3)$-structure at the background} is a
formal triple $(\omega,R,\widehat R)$ with constant term
$(\omega_0,\rho_0,\widehat\rho_0)$ satisfying
\[
 \omega\wedge R=0,\qquad
 \frac16\omega^3=\frac14R\wedge\widehat R
\]
coefficient by coefficient.
\end{definition}

For the four-form dual,
write $\omega_S=\omega_0+\sum_{n\ge1}t^n\omega_n$.
The equation $S=\tfrac12\omega_S^2$ is equivalent to
\begin{equation}\label{eq:formal-square-root}
 \omega_0\wedge\omega_n
   =S_n-\frac12\sum_{i=1}^{n-1}\omega_i\wedge\omega_{n-i}
 \qquad(n\ge1).
\end{equation}
Since $\omega_0\wedge:\Lambda^2\to\Lambda^4$ is an isomorphism,
this determines every $\omega_n$ uniquely. Thus the square identity
holds as a formal identity by construction.

The identities $d_t^2=0$ and the graded Leibniz rule hold
on $\cK$-invariant formal forms. We will also use $\cK$-invariant 
potentials. If $\beta=d\alpha$ is a $\cK$-invariant smooth form, let
\[
 \overline\alpha=\int_{\cK}g^*\alpha\,d\mu_K(g),
\]
where $\mu_K$ is Haar measure. Compactness of $\cK$ makes
$\overline\alpha$ smooth, and $d\overline\alpha=\beta$. Thus
averaging a potential preserves the prescribed exact form.
The $K$-invariance needed here is imposed at each stage of the construction, before
using $d_t^2=0$. 
\begin{lemma}\label{lem:leading-exactness}
Let $n\geq0$.
\begin{enumerate}[label=\textup{(\roman*)}]
\item If $\zeta\in\Omega^3(M)^{\cK}[[t]]$ satisfies
      $d_t\zeta=0$ and $\zeta=O(t^n)$, then
      $\zeta_n$ is ordinary $d$-exact.
\item Suppose
      $\theta=d_t U\in
      \Omega^4(M)^{\cK}[[t]]$, where
      $U\in\Omega^3(M)^{\cK}[[t]]$.
      If $\theta=O(t^n)$, then $\theta_n$ is ordinary
      $d$-exact.
\end{enumerate}
In both assertions the ordinary potential can be chosen smooth,
real, and $\cK$-invariant.
\end{lemma}

\begin{proof}
For \textup{(i)}, the coefficient of $t^n$ in
$d_t\zeta$ is $d\zeta_n$, since every contribution from
$d_t-d$ involves a lower coefficient of $\zeta$. Thus
$d\zeta_n=0$. The vanishing of $H^3(M;\R)$ gives a smooth real
two-form potential, which can be averaged over $\cK$.

For \textup{(ii)}, the potential $U$ may have nonzero coefficients
below degree $n$. We remove these coefficients without changing
$d_t U$. Set $U^{[0]}=U$. Suppose that, for some $j<n$,
we have constructed $U^{[j]}$ such that
\[
 U^{[j]}=O(t^j),
 \qquad d_t U^{[j]}=\theta.
\]
The coefficient of degree $j$ in the latter equation is
$dU^{[j]}_j=0$, because $\theta_j=0$. The vanishing of $H^3(M;\R)$
therefore gives a $\cK$-invariant two-form $\eta_j$ with
$d\eta_j=U^{[j]}_j$. Define
\[
 U^{[j+1]}=U^{[j]}-t^j d_t \eta_j.
\]
The subtracted term has leading coefficient $d\eta_j$ in degree $j$,
so $U^{[j+1]}=O(t^{j+1})$. Moreover,
\[
 d_t U^{[j+1]}
 =d_t U^{[j]}-t^j d_t^2\eta_j
 =\theta.
\]
After the finitely many steps $j=0,\ldots,n-1$, we obtain
$U^{[n]}=O(t^n)$ with the same image. Taking the
coefficient of degree $n$ gives
$\theta_n=dU^{[n]}_n$. For $n=0$, this last identity holds with
$U^{[0]}=U$. All the operations preserve
smoothness, reality, and $\cK$-invariance.
\end{proof}

\subsection{The augmented equations}
Let $A\in\Omega^2(M)^{\cK}[[t]]$ and
$B\in\Omega^3(M)^{\cK}[[t]]$, with
\begin{equation}\label{eq:formal-potentials}
 A_0=\frac13\omega_0,
 \qquad B_0=-\frac14\widehat\rho_0.
\end{equation}
Set
\[
 R=d_t A,\qquad S=d_t B.
\]
Then $R_0=\rho_0$ and $S_0=\tfrac12\omega_0^2$ by
\eqref{eq:nk}. Their algebraic duals $\widehat R$ and $\omega_S$
are consequently defined by Definition~\ref{def:formal-stable}.
At this stage only their constant terms are known to be compatible.
The formal relation $S=\tfrac12\omega_S^2$ holds by
\eqref{eq:formal-square-root}, whereas compatibility between
$R$ and $\omega_S$ remains to be proved.

Introduce $Z\in\Gamma(TM)^{\cK}[[t]]$ with $Z_0=0$, and define
\begin{equation}\label{eq:augmented}
 \Phi_t(A,B,Z):=
 \begin{pmatrix}
 d_t\omega_S-3R\\
 d_t\widehat R+4S+
       d_t *_0d_t(\iota_ZR)
 \end{pmatrix}=
 \begin{pmatrix}
 d_t(\omega_S-3A)\\
 d_t\bigl(\widehat R+4B+
                         *_0d_t(\iota_ZR)\bigr)
 \end{pmatrix}.
\end{equation}
Here $*_0$ is the Hodge star of $g_0$, and $d_t *_0d_t(\iota_ZR)$ is the auxiliary term. Both components of $\Phi_t(A,B,Z)$ are $d_t$-exact. 

\begin{proposition}\label{prop:formal-aug}
There exist
\[
 A\in\Omega^2(M)^{\cK}[[t]],\qquad
 B\in\Omega^3(M)^{\cK}[[t]],\qquad
 Z\in\Gamma(TM)^{\cK}[[t]]
\]
with the initial values \eqref{eq:formal-potentials} and $Z_0=0$
such that $\Phi_t(A,B,Z)=0$ to every order.
\end{proposition}

\begin{proof}
We construct the coefficients inductively. With only the constant
terms in \eqref{eq:formal-potentials} and $Z=0$, the constant
coefficient of \eqref{eq:augmented} vanishes by the nearly K\"ahler equations
for $(\omega_0,\rho_0,\widehat\rho_0)$.

Suppose that coefficients through degree $n-1$ have been chosen,
where $n\geq1$, and that
\[
 \Phi_t(A,B,Z)
 =t^n(u_n,v_n)+O(t^{n+1}).
\]
Here the current $A,B,Z$ may be taken to be polynomials of degree
$n-1$ when evaluating $\Phi_t(A,B,Z)$. Equation
\eqref{eq:augmented} and
Lemma~\ref{lem:leading-exactness} show that $u_n$ and $v_n$ are
ordinary exact forms. They are smooth, real, and $\cK$-invariant because
the previously chosen coefficients and every operator used to
define $\Phi_t$ have these properties.

We seek a correction
\[
 (A,B,Z)\longmapsto
 (A+t^n a,\ B+t^n b,\ Z+t^n z),
\]
where $a,b,z$ are independent of $t$. Put $r=da$ and
$s=db$. Since $d_t=d+O(t)$, the corresponding
changes in $R$ and $S$ are
$\delta R=t^n r+O(t^{n+1})$,
$\delta S=t^n s+O(t^{n+1})$.
The derivatives in \eqref{eq:stable-linear} give
\[
 \begin{aligned}
 \delta\widehat R
   &=t^n D\mathcal H_3(\rho_0)[r]+O(t^{n+1}),\\
 \delta\omega_S
   &=t^n D\mathcal H_4(S_0)[s]+O(t^{n+1}).
 \end{aligned}
\]

The condition $Z_0=0$ is used in the auxiliary term: it implies
$\delta(\iota_ZR)=t^n\iota_z\rho_0+O(t^{n+1})$.
Indeed, the term $\iota_Z\delta R$ has order at least $n+1$,
and the product of the two corrections has order $2n\geq n+1$.

It follows that the change in the coefficient of degree $n$ of
$\Phi_t(A,B,Z)$ is exactly
\begin{equation}\label{eq:formal-order-n-linearization}
 \bigl(d\bigl(D\mathcal H_4(S_0)[s]\bigr)-3r,\;
       d\bigl(D\mathcal H_3(\rho_0)[r]\bigr)+4s+d*_0d(\iota_z\rho_0)\bigr).
\end{equation}

Apply Corollary~\ref{cor:range} with $(-u_n,-v_n)$. It supplies
smooth real $\cK$-invariant exact forms $r,s$ and a $\cK$-invariant vector
field $z$ for which \eqref{eq:formal-order-n-linearization}
equals $(-u_n,-v_n)$. Choose $\cK$-invariant potentials $a,b$ with
$da=r$ and $db=s$, using compact averaging if necessary. The
correction cancels the coefficient of degree $n$ and leaves all
lower coefficients unchanged.

Induction defines every coefficient of $A,B,Z$. At each fixed
degree the construction solves one linear equation for smooth forms
and a vector field, and uses only finitely many algebraic operations
and derivatives on previous coefficients. Thus $\Phi_t(A,B,Z)=0$
at every order. 
\end{proof}

\subsection{Eliminating the auxiliary term}
We prove that $d_t *_0d_t(\iota_ZR)$ vanishes for the formal solution
in Proposition~\ref{prop:formal-aug}. This gives a formal nearly K\"ahler solution.

We first apply Lemma~\ref{lem:closed-stable-derivation} to $d$
and $d_t$, and then pass to formal series by truncation.

\begin{lemma}\label{lem:closed-stable}
Let $R$ be a smooth stable three-form of complex type on an oriented
six-manifold, with Hitchin dual defined using this orientation.
If $dR=0$, then for every smooth vector field $V$,
\begin{equation}\label{eq:closed-stable-identity}
 (\iota_VR)\wedge d\widehat R=0.
\end{equation}
\end{lemma}
\begin{proof}
Apply Lemma~\ref{lem:closed-stable-derivation} with $\delta=d$.
\end{proof}

\begin{corollary}\label{cor:transported-closed-stable}
Fix a real $t$ such that $k=1+th$ is positive everywhere on $M$. Let
$R\in\Omega^3(M)^{\cK}$ be smooth and stable of complex type, and let
$V\in\Gamma(TM)^{K}$ be smooth. If $d_t R=0$, then
\begin{equation}\label{eq:transported-closed-stable}
 (\iota_VR)\wedge d_t\widehat R=0.
\end{equation}
\end{corollary}
\begin{proof}
Since $d_t$ is a local real graded derivation of degree $+1$ by
Lemma~\ref{lem:transport}, Lemma~\ref{lem:closed-stable-derivation}
with $\delta=d_t$ gives \eqref{eq:transported-closed-stable}.
\end{proof}

\begin{lemma}\label{lem:formal-closed-stable}
Let $A\in\Omega^2(M)^{K}[[t]]$ and
$V\in\Gamma(TM)^{K}[[t]]$ be formal series with smooth real
coefficients. Suppose $R=d_t A$ has constant term
$R_0=\rho_0$. Define $\widehat R$ by
\eqref{eq:formal-dual-definition}. Then
\begin{equation}\label{eq:formal-closed-stable-identity}
 (\iota_VR)\wedge d_t\widehat R=0
       \quad\text{in }\Omega^6(M)^{K}[[t]].
\end{equation}
\end{lemma}
\begin{proof}
Fix $N\geq0$ and put
\[
 A^{[N]}=\sum_{j=0}^N t^j A_j,\qquad
 V^{[N]}=\sum_{j=0}^N t^j V_j,\qquad
 R^{[N]}=d_t A^{[N]}.
\]
Since $A^{[N]}$ is $\cK$-invariant, $d_t R^{[N]}=0$ by
Lemma~\ref{lem:transport}. Moreover, $R^{[N]}(0)=\rho_0$, so
by compactness of $M$, $R^{[N]}$ is stable of complex type
for all sufficiently small real $t$. Corollary~\ref{cor:transported-closed-stable}
therefore gives
\[
 (\iota_{V^{[N]}}R^{[N]})\wedge d_t\widehat{R^{[N]}}=0.
\]
The Taylor coefficients of $R^{[N]}$ through degree $N$ agree
with those of $R$. By \eqref{eq:formal-dual-definition}, the same
holds for their Hitchin duals. Taking Taylor coefficients through degree $N$ in the displayed
identity proves \eqref{eq:formal-closed-stable-identity} modulo
$t^{N+1}$. Since $N$ was arbitrary, the result follows.
\end{proof}

\begin{proposition}\label{prop:formal-NK}
For the formal solution in Proposition~\ref{prop:formal-aug}, write
$\omega=\omega_S$ and
\[
 Q=d_t(\iota_ZR).
\]
Then $Q=0$, and
\begin{equation}\label{eq:formal-NK-equations}
 d_t\omega=3R,\qquad
 d_t R=0,\qquad
 d_t\widehat R=-2\omega^2
\end{equation}
as formal series. Moreover,
\begin{equation}\label{eq:formal-compatibility}
 \omega\wedge R=0,\qquad
 \frac16\omega^3=\frac14R\wedge\widehat R.
\end{equation}
The triple has constant term
$(\omega_0,\rho_0,\widehat\rho_0)$ and defines a formal positive
$\SU(3)$-structure at this background.
\end{proposition}

\begin{proof}
First, $d_t R=d_t S=0$ because $R$ and
$S$ were defined by potentials. The equation $d_t\omega-3R=0$
and $S=\tfrac12\omega^2$ imply
\[
 3\omega\wedge R
 =\omega\wedge d_t\omega
 =d_t\bigl(\tfrac12\omega^2\bigr)=0.
\]
For a stable complex-type three-form $R$, the real two-forms
annihilating $R$ by wedge product are exactly the $(1,1)$-forms
for $J_R$. Indeed, writing $\Psi=R+i\widehat R$, the $(2,0)$
part wedges injectively with $\overline\Psi$ into type $(2,3)$,
and its conjugate wedges injectively with $\Psi$ into type
$(3,2)$; these components cannot cancel. Thus $\omega$ is of
type $(1,1)$, and
$\iota_ZR$ has type $(2,0)+(0,2)$. In particular,
\begin{equation}\label{eq:formal-test-vanishing}
 (\iota_ZR)\wedge S=0,
 \qquad
 (\iota_ZR)\wedge d_t\widehat R=0,
\end{equation}
where the second identity is Lemma~\ref{lem:formal-closed-stable}.
These algebraic type statements are identities of the stable-form
maps and hence also hold for their formal expansions.

Put $\beta=\iota_ZR$, a formal two-form. Wedge the equation $d_t\widehat R+4S+
       d_t *_0d_t(\iota_ZR)=0$ with $\beta$ and use
\eqref{eq:formal-test-vanishing}. We obtain
$\beta\wedge d_t *_0Q=0$.
Moreover we have
\[
 d_t(\beta\wedge *_0Q)
   =Q\wedge *_0Q+\beta\wedge d_t *_0Q.
\]
The form $\beta\wedge *_0Q$ has degree five and is $\cK$-invariant.
Applying Lemma~\ref{lem:stokes} coefficient by coefficient therefore
gives
\begin{equation}\label{eq:formal-positive-integral}
 0=\int_M k^{-1}Q\wedge *_0Q
   =\int_M k^{-1}|Q|_0^2\,\vol_0.
\end{equation}
If $Q_m$ is the first nonzero coefficient of $Q$, then
$k^{-1}=1+O(t)$ and \eqref{eq:formal-positive-integral} give
\[
 0=[t^{2m}]\int_M k^{-1}|Q|_0^2\,\vol_0
   =\int_M |Q_m|_0^2\,\vol_0>0,
\]
a contradiction. Hence $Q=0$.

The auxiliary term now vanishes, so the second equation
becomes $d_t\widehat R=-4S=-2\omega^2$.
This proves \eqref{eq:formal-NK-equations}.

It remains to check
the volume normalization. Since $\omega$ has type $(1,1)$,
we also have $\omega\wedge\widehat R=0$. Differentiating and
using the equations already proved yields
\[
 0=d_t(\omega\wedge\widehat R)
   =3R\wedge\widehat R-2\omega^3.
\]
This is precisely the second relation in
\eqref{eq:formal-compatibility}.

Here a formal positive structure means a formal triple satisfying
the algebraic $\SU(3)$ identities and based at a positive
structure. Actual positivity will be obtained after
convergence has been proved.
\end{proof}

\subsection{A fixed linear gauge}
We next express the formal solution in the pointwise chart
$\chi$ of Lemma~\ref{lem:chart}. By Proposition~\ref{prop:formal-NK},
the formal triple satisfies the algebraic $\SU(3)$ identities and
has constant term $(\omega_0,\rho_0,\widehat\rho_0)$. The Taylor
expansion of $\chi^{-1}$ therefore gives a unique coordinate
\[
 \gamma\in\Gamma(\cE)^{\cK}[[t]],
 \qquad \gamma_0=0,
 \qquad \chi(\gamma)=(\omega,R,\widehat R).
\]
The chart $\chi$ has identity differential at zero. Its equivariance
preserves $\cK$-invariance of all coefficients.

\begin{lemma}\label{lem:formal-gauge}
The formal nearly K\"ahler structure may be chosen so that its
chart coordinate satisfies
\begin{equation}\label{eq:gauge}
 \gamma_0=0,\qquad \cL^*\gamma=0
\end{equation}
to every order. Its coefficients remain real, smooth, and
$\cK$-invariant.
\end{lemma}

\begin{proof}
Suppose that the coefficients of $\cL^*\gamma$ below degree $n$
vanish, where $n\geq1$. We use the transverse flow of
Lemma~\ref{lem:transverse-flow} to change $\gamma_n$ without
affecting the lower coefficients.

Let $V_n$ be a smooth $\cK$-invariant vector field to be chosen below.
We expand $\Psi_{t,s}$ formally at $s=0$ and set $s=t^n$.
For each component $\beta$ of $(\omega,R,\widehat R)$ this gives
\[
 \beta'(t)=\sum_{m\geq0}\frac{t^{nm}}{m!}(\Lie_{V_n}^t)^m\beta(t)
 =\beta(t)+t^n\Lie_{V_n}\beta_0+O(t^{n+1}),
\]
since $\Lie_{V_n}^t=\Lie_{V_n}+O(t)$. By
Lemma~\ref{lem:transverse-flow}, the transformed triple still
satisfies the formal nearly K\"ahler equations.
As $\gamma_0=0$ and $D\chi_0=\Id$, its chart coordinate satisfies
\[
 \gamma'=\gamma+t^n\cL V_n+O(t^{n+1}).
\]
Thus to impose the gauge at degree $n$ we need to solve
\begin{equation}\label{eq:formal-gauge-solve}
 \cL^*\cL V_n=-\cL^*\gamma_n.
\end{equation}

The right-hand side is orthogonal to $\mathfrak{aut}_0=\ker\cL$.
By Proposition~\ref{prop:normal-inverse}, there is a unique smooth
solution in $\mathfrak{aut}_0^\perp$. It is $\cK$-invariant by
equivariance and uniqueness. Repeating this construction for
$n=1,2,\ldots$ gives \eqref{eq:gauge} to every order.
\end{proof}

\section{Convergence through an analytic normal equation}\label{sec:analytic}

We now pass from the formal construction to a smooth solution.
Here $v=(x,y)$ is the parameter from Section~\ref{sec:transport}.
The formal construction applies along every fixed direction
$v=tu$. We first solve the normal equation on one neighborhood of
zero in $\R^2$, and then compare its restriction to each such line
with the formal solution.
The chart $\chi$ of Lemma~\ref{lem:chart} allows us to impose the
algebraic $\SU(3)$-relations throughout this argument by the definition of $\chi$. Write
\[
 \chi(\gamma)
   =\bigl(\omega(\gamma),\rho(\gamma),
                         \widehat\rho(\gamma)\bigr),
\]
and define 
\begin{equation}\label{eq:F}
 \cF(v,\gamma)
 =\begin{pmatrix}
    d_v\omega(\gamma)-3\rho(\gamma)\\
    d_v\rho(\gamma)\\
    d_v\widehat\rho(\gamma)+2\omega(\gamma)^2
   \end{pmatrix}.
\end{equation}
This expression is defined for all sufficiently small sections
of $\cE$.

At the origin,
\[
 \cF(0,0)=0,\qquad D_\gamma\cF(0,0)=\cD.
\]
Consider the equation
\begin{equation}\label{eq:G}
 \cG(v,\gamma)
   :=\cD^*\cF(v,\gamma)+\cL\cL^*\gamma=0.
\end{equation}
Both adjoints are the fixed background adjoints from
Section~\ref{sec:linear}. In particular,
\begin{equation}\label{eq:normal-linearization}
 D_\gamma\cG(0,0)=\cN.
\end{equation}
The equation $\cG(v,\gamma)=0$ is second order in $\gamma$. Its invertible
linearization will give an analytic solution, while the formal
construction will show that this solution has vanishing $\cF$.

\subsection{The analytic equation on Sobolev spaces}
Use the Sobolev spaces of sections from
Definition~\ref{def:sobolev-sections}, with the fixed homogeneous
nearly K\"ahler metric $g_0$ and the connection
\eqref{eq:projected-connection}. Set
\[
 X=H^8(M;\cE),\qquad Y=H^6(M;\cE).
\]
Since the base manifold $M$ has real dimension six, the scalar
space $H^s(M)$ is a multiplication algebra for $s>3$. More
generally, a smooth fiberwise bilinear map
$E_1\otimes E_2\to E_3$ between fixed vector bundles induces a
bounded map
\[
 H^s(M;E_1)\times H^s(M;E_2)\longrightarrow H^s(M;E_3)
 \quad(s>3).
\]
In
addition,
\begin{equation}\label{eq:sobolev-embedding}
 H^8(M;\cE)\hookrightarrow C^{4,\alpha}(M;\cE)
 \quad\text{for every }0<\alpha<1.
\end{equation}
Thus these indices leave enough
regularity for the algebraic chart and the elliptic bootstrap.
The same argument works with $H^s\to H^{s-2}$ for any fixed
integer $s\ge8$.

We use the following standard theorem in its real-analytic form.
Here real analyticity means local representation by a norm-convergent
power series of continuous homogeneous polynomials on the Banach
space. 

\begin{theorem}
\label{thm:analytic-ift}
Let $X,Y$ be real Banach spaces, let $r\ge1$ be an integer, and let
$U\subset\R^r\times X$ be an
open neighborhood of $(0,0)$, and let $Q:U\to Y$ be real analytic.
Suppose
\[
 Q(0,0)=0,\qquad D_xQ(0,0):X\longrightarrow Y
 \text{ is a bounded isomorphism}.
\]
Then there are $\delta>0$, a neighborhood $V\subset X$ of zero
with $B_\delta(0)\times V\subset U$, and a real-analytic map
$x_*:B_\delta(0)\to V$, where $B_\delta(0)\subset\R^r$, with
$x_*(0)=0$ such that
\[
 Q(p,x)=0\quad\Longleftrightarrow\quad x=x_*(p)
 \qquad(p\in B_\delta(0),\ x\in V).
\]
\end{theorem}

This is the analytic case of the implicit function theorem in
\cite[pp.~1081--1082]{Whittlesey}.

\begin{proposition}\label{prop:analytic-normal}
There are $\delta>0$ and an $H^8$-neighborhood of zero such
that, for every $\|v\|_\infty<\delta$, equation \eqref{eq:G}
has a unique solution in that neighborhood. This solution,
denoted $\gamma_*(v)$, satisfies $\gamma_*(0)=0$,
depends real analytically on $v$ with values in
$H^8(\cE)$, and is $\cK$-invariant.
\end{proposition}
\begin{proof}
We first verify joint analyticity of the map in \eqref{eq:G}.
The Sobolev algebra property implies that matrix exponentiation
is analytic on $H^8$. Since $\gamma\mapsto A_\gamma$ is bounded
and linear, and pullback by a matrix is polynomial in its
entries, the algebraic chart $\chi$ in Lemma~\ref{lem:chart} induces an analytic map
\[
 \gamma\longmapsto
 \bigl(\omega(\gamma),\rho(\gamma),\widehat\rho(\gamma)\bigr)
\]
on a neighborhood of zero in $H^8(\cE)$.
By the embedding $H^8\hookrightarrow C^0$, we may shrink this
neighborhood so that every section takes values in the domain
of the pointwise chart.

By the  series in Lemma~\ref{lem:transport}, $v\mapsto k_v^{-1}$
is real analytic near $0\in\R^2$ with values in $C^\ell(M)$ for every
fixed $\ell\ge0$. Multiplying by the linear family $-F\wedge\iota_{T_v}$
shows that $d_v=d-k_v^{-1}F\wedge\iota_{T_v}$ has jointly real-analytic
coefficients near zero, and hence defines a jointly real-analytic map
\[
 \cF:U\subset\R^2\times H^8(\cE)\longrightarrow H^7(\mathcal B)
\]
on a neighborhood $U$ of $(0,0)$. Composing with the bounded linear
operators in \eqref{eq:G} gives joint analyticity of
$\cG:U\to H^6(\cE)$.

The hypotheses of Theorem~\ref{thm:analytic-ift} are now verified:
\[
 \cG(0,0)=0,\qquad
 D_\gamma\cG(0,0)=\cN:H^8(M;\cE)\longrightarrow H^6(M;\cE),
\]
and the last map is a bounded isomorphism by
Proposition~\ref{prop:normal-inverse} with $j=6$. Applying the
theorem with $r=2$ gives the analytic solution $\gamma_*(v)$ and local
uniqueness. Shrinking the parameter neighborhood, choose a ball
$B_r\subset X$ centered at zero containing $\gamma_*(v)$ such that the solution is unique in this ball.

By \eqref{eq:invariant-sobolev-norm}, $\cK$ preserves this ball.
The field $T_v=xT_1+yT_2$ commutes with the fixed torus $\cK$.
All coefficients and operators in \eqref{eq:G}, including
$\chi$, are $\cK$-equivariant, so for every $g\in\cK$,
\[
 \cG(v,g^*\gamma_*(v))
    =g^*\cG(v,\gamma_*(v))=0,
 \qquad g^*\gamma_*(v)\in B_r.
\]
Uniqueness therefore gives
$g^*\gamma_*(v)=\gamma_*(v)$, as claimed.
\end{proof}

\subsection{Comparison with the formal solution}
To prove that $\cF(v,\gamma_*(v))=0$, we restrict the normal
equation \eqref{eq:G} to each line $v=tu$ through the origin.
The formal nearly K\"ahler solution constructed in
Section~\ref{sec:formal} satisfies the gauge condition
\eqref{eq:gauge}, so it solves \eqref{eq:G} to every order.
The Taylor series of $\gamma_*(tu)$ satisfies the same coefficient
equations and has the same zero constant term. Since $\cN$ is
invertible, these equations determine the coefficients uniquely.

\begin{lemma}\label{lem:formal-comparison}
Let $X,Y$ be real Banach spaces and let
$G(t,x)$ be analytic near $(0,0)\in\R\times X$, with
$G(0,0)=0$ and
\[
 A=D_xG(0,0):X\longrightarrow Y
\]
a bounded isomorphism. Let $x_*(t)$ be its analytic implicit
solution with $x_*(0)=0$. If
\[
 x^{\mathrm{for}}(t)=\sum_{n\ge1}x_nt^n\in tX[[t]],
\]
satisfies $G(t,x^{\mathrm{for}}(t))=0$ coefficient by coefficient,
then its coefficients are
the Taylor coefficients of $x_*$.
If, in addition, $F(t,x)$ is analytic with values in a Banach
space $Z$ and
$F(t,x^{\mathrm{for}}(t))=0$ formally, then
$F(t,x_*(t))=0$ for all sufficiently small $t$.
\end{lemma}
\begin{proof}
Expand $G$ at the origin:
\[
 G(t,x)=\sum_{p,q\ge0}t^p G_{p,q}(x,\ldots,x),
 \qquad G_{0,1}=A.
\]
Substitute $x=x^{\mathrm{for}}(t)$ and collect the terms of degree
$n\ge1$. Since $x^{\mathrm{for}}(0)=0$, the only such term involving
$x_n$ is $G_{0,1}x_n$. Thus we obtain
\begin{equation}\label{eq:formal-unique-recursion}
 A x_n+R_n(x_1,\ldots,x_{n-1})=0,
\end{equation}
where $R_n$ is determined by the Taylor coefficients of $G$
and by the preceding coefficients of the formal solution.
Since $A$ is invertible, \eqref{eq:formal-unique-recursion}
determines $x_n$ uniquely.

The Taylor coefficients of $x_*$ satisfy the same equations,
so they agree with the $x_n$ by induction. The Taylor series of
$t\mapsto F(t,x_*(t))$ is therefore $F(t,x^{\mathrm{for}}(t))$,
which vanishes by hypothesis. Analyticity gives $F(t,x_*(t))=0$
near $t=0$.
\end{proof}

\begin{proposition}\label{prop:exact-NK}
After reducing $\delta$ if necessary, the solution in
Proposition~\ref{prop:analytic-normal} satisfies
\begin{equation}\label{eq:exact-NK-and-gauge}
 \cF(v,\gamma_*(v))=0,\qquad
 \cL^*\gamma_*(v)=0
 \quad\text{for }\|v\|_\infty<\delta.
\end{equation}
For every such $v$, the section
$\gamma_*(v)$ is smooth. Its image under $\chi$ is
a smooth positive $\cK$-invariant $\SU(3)$-structure satisfying
the nearly K\"ahler equations with $d$ replaced by
$d_v$.
\end{proposition}
\begin{proof}
Fix $u\in\R^2$. Along $v=tu$, choose the formal solution
$(\omega,R,\widehat R)$ of Proposition~\ref{prop:formal-NK}
in the gauge of Lemma~\ref{lem:formal-gauge}. Its chart coordinate
$\gamma_u^{\mathrm{for}}(t)=\chi^{-1}(\omega,R,\widehat R)
=\sum_{n\ge1}\gamma_{u,n}t^n$ has smooth coefficients and satisfies
$\cF(tu,\gamma_u^{\mathrm{for}})=0$ and
$\cL^*\gamma_u^{\mathrm{for}}=0$ to every order. The use of
the inverse chart $\chi^{-1}$ is legitimate coefficient by coefficient
by Lemma~\ref{lem:chart}. Each $\gamma_{u,n}$ belongs to $H^8$.
Applying $\cD^*$ and $\cL$ to the two identities, respectively,
and adding gives $\cG(tu,\gamma_u^{\mathrm{for}})=0$ by \eqref{eq:G}.

Lemma~\ref{lem:formal-comparison}, with $A=\cN$, identifies
this formal series with the Taylor series of
$\gamma_*(tu)$ in $H^8$. The derivative is the same operator
$\cN$ for every direction $u$. The two maps
\[
 (v,\gamma)\longmapsto\cF(v,\gamma)
       \in H^7(\mathcal B),\qquad
 (v,\gamma)\longmapsto\cL^*\gamma
       \in H^7(TM)
\]
are analytic on the same small neighborhood in
$\R^2\times H^8(\cE)$. For every $u$, both maps vanish formally
at $(v,\gamma)=(tu,\gamma_u^{\mathrm{for}}(t))$.
Lemma~\ref{lem:formal-comparison} therefore implies that all
directional derivatives of $v\mapsto\cF(v,\gamma_*(v))$ and
$v\mapsto\cL^*\gamma_*(v)$ at $v=0$ vanish. By real analyticity on a
connected ball $\|v\|_\infty<\delta$, both maps vanish identically
there, proving \eqref{eq:exact-NK-and-gauge}.

We next prove smoothness. In local coordinates and a smooth
frame of $\cE$, the equation $\cG=0$ has the form
\begin{equation}\label{eq:quasilinear-normal}
 -A^{ij}(p,\gamma)\,\partial_i\partial_j\gamma
    =B(p,v,\gamma,\partial\gamma).
\end{equation}
Here $A^{ij}$ are matrix-valued, and all coefficients on the
right are smooth functions of the indicated variables.
Indeed, differentiating the algebraic chart $\chi(\gamma)$ twice gives a
term linear in $\partial_i\partial_j\gamma$, with coefficient
depending only on $p,\gamma$, and terms involving at most
first derivatives of $\gamma$. The term $\cL\cL^*\gamma$
is linear of second order. Finally, $d_v-d$ is
zeroth order, so applying $\cD^*$ to its contribution creates
at most one derivative of $\gamma$. Thus it has no effect
on the second-order principal matrix.

At $\gamma=0$ this principal matrix is that of $\cN$.
Lemma~\ref{lem:symbol} gives a positive lower bound for
its quadratic form. The dependence of $A^{ij}$ on $\gamma$
is continuous, uniformly in $p$ on compact $M$. After
shrinking the $H^8$-neighborhood, its symmetric part therefore
satisfies
\[
 \bigl\langle A^{ij}(p,\gamma)\xi_i\xi_j\zeta,\zeta\bigr\rangle
    \ge c\,|\xi|^2|\zeta|^2
\]
for a fixed $c>0$. For a nonsymmetric matrix this
quadratic form equals that of its symmetric part. Equation
\eqref{eq:quasilinear-normal} is consequently a uniformly
strongly elliptic system.

Fix $0<\alpha<1$. Initially
$\gamma_*(v)\in C^{4,\alpha}$ by
\eqref{eq:sobolev-embedding}. Thus
the leading coefficients of \eqref{eq:quasilinear-normal}
are $C^{4,\alpha}$ and its right-hand side is $C^{3,\alpha}$.
Interior Schauder estimates for elliptic systems,
applied on coordinate neighborhoods, give
$\gamma_*(v)\in C^{5,\alpha}$.

More generally, $C^{m,\alpha}$ regularity with $m\ge4$
makes the right-hand side $C^{m-1,\alpha}$ and the leading
coefficients $C^{m,\alpha}$, yielding
$C^{m+1,\alpha}$ regularity. Induction and a finite atlas
prove smoothness on $M$ for each fixed $v$.

The chart $\chi$ imposes the algebraic compatibility relations
throughout by its definition. Since $\gamma_*(0)=0$ and the embedding
$H^8\hookrightarrow C^0$ is continuous, decreasing $\delta$
also keeps its image under $\chi$ in a uniform positive $\SU(3)$ neighborhood of
the background. For example, its induced metric can be
arranged to satisfy
$\tfrac12 g_0\le g_{\gamma_*(v)}\le2g_0$.
Equivariance of $\chi$ and the $\cK$-invariance
proved in Proposition~\ref{prop:analytic-normal} give
$\cK$-invariance of the resulting solution.
\end{proof}

\section{A direct implicit-function proof}\label{sec:direct}

In this section $v=(x,y)$ is the two-dimensional parameter of
Section~\ref{sec:transport}, $|v|$ denotes any fixed norm on $\R^2$,
and $k=k_v$. Every small parameter domain below is a neighborhood of
$0\in\R^2$, and all Hodge stars, adjoints, and Sobolev norms are taken
with respect to the fixed metric $g_0$.

We now give a second proof applying the implicit function theorem
directly, without formal power series. It uses the geometric setup and
linear theory from Sections~\ref{sec:preliminaries}--\ref{sec:linear},
together with Lemma~\ref{lem:closed-stable} and
Corollary~\ref{cor:transported-closed-stable}.

\subsection{The unknowns and the fixed projection}

We solve for three unknowns: an ordinary exact four-form $s$, a vector
field $Z$, and a real function $\psi$. The four-form $s$ determines
$S,\omega,R,\widehat R$ by \eqref{direct:eq:unknowns} below, while $Z$
and $\psi$ are used as the auxiliary term in \eqref{direct:eq:residuals} and
will subsequently be shown to vanish.

Define the Laplacian on four-forms by
\[
 \Delta_4=dd^*+d^*d:
 \Omega^4(M)\longrightarrow\Omega^4(M),
\]
and let $G_4$ be its Green operator, vanishing on $\ker\Delta_4$ and
equal to $\Delta_4^{-1}$ on the $L^2(g_0)$-orthogonal complement
$(\ker\Delta_4)^\perp$. By the Hodge decomposition, the order-zero
operator
\begin{equation}\label{direct:eq:projection}
 P_{\ex}=dd^*G_4
\end{equation}
is the $L^2$-orthogonal projection onto ordinary exact four-forms, and
$d(d^*G_4s)=s$ whenever $s$ is exact. We write
$H^j_{\ex}(\Lambda^4T^*M)$ for the exact four-forms of Sobolev class
$H^j$.

\subsection{The new nonlinear system}\label{direct:sec:system}

Given an exact four-form $s$, we define
\begin{align}\label{direct:eq:unknowns}
 S&=d_v\bigl(-\tfrac14\widehat\rho_0+d^*G_4s\bigr),
 &\omega&=\Hh_4(S),\notag\\
 R&=\tfrac13d_v\omega,
 &\widehat R&=\Hh_3(R).
\end{align}
At $(v,s)=(0,0)$, we have $S=S_0$ and
$(S,\omega,R,\widehat R)=(S_0,\omega_0,\rho_0,\widehat\rho_0)$, so
$\Hh_4$ and $\Hh_3$ remain defined on a small neighborhood of $(0,0)$ in
$\R^2\times H^8_{\ex}(\Lambda^4T^*M)$.

Following Foscolo's use of an auxiliary vector field, we include the
two-form $\iota_Z\rho_0+\psi\omega_0$ in the first equation of the
nonlinear system
\begin{equation}\label{direct:eq:residuals}
 d_v\widehat R+4S+d_v *_0d_v(\iota_Z\rho_0+\psi\omega_0)=0,\qquad
 \frac{\omega^3}{6}=\frac{R\wedge\widehat R}{4}.
\end{equation}
To place both equations in the same Sobolev regularity, for
$(s,Z,\psi)\in H^8_{\ex}(\Lambda^4T^*M)\times H^8(TM)\times H^8(M)$
define
\begin{equation}\label{direct:eq:Q}
 \mathcal Q_v(s,Z,\psi)=
 \begin{pmatrix}
 P_{\ex}\bigl(d_v\widehat R+4S+d_v *_0d_v(\iota_Z\rho_0+\psi\omega_0)\bigr)\\[3pt]
 (1+\Delta_0)^{1/2}
 \displaystyle\frac{\omega^3/6-R\wedge\widehat R/4}{\vol_0}
 \end{pmatrix}.
\end{equation}
Here $\Delta_0=d^*d$ is the nonnegative Laplacian on functions on $M$,
so $(1+\Delta_0)^{1/2}$ is invertible of order one. Since stability is
an open condition, $\mathcal Q_v$ is well defined on a small
neighborhood of zero.

If $(s,Z,\psi)\in H^8$, then $S,\omega\in H^8$ and $R,\widehat R\in H^7$.
Hence $\mathcal Q$ defines a jointly real-analytic map near zero,
\begin{equation}\label{direct:eq:Banach-map}
 \mathcal Q:
 \R^2\times H^8_{\ex}(\Lambda^4T^*M)\times H^8(TM)\times H^8(M)
 \longrightarrow H^6_{\ex}(\Lambda^4T^*M)\times H^6(M).
\end{equation}

\subsection{A fixed target for perturbed exact forms}\label{direct:sec:target}

For $\cK$-invariant $(s,Z,\psi)$, the left-hand side of the first
equation in \eqref{direct:eq:residuals} is $d_v\alpha$ for a
$\cK$-invariant three-form $\alpha$ by \eqref{direct:eq:unknowns}.
We show that $P_{\ex}$ is injective on this space of four-forms
for sufficiently small $|v|$.

\begin{lemma}\label{direct:lem:target}
Fix an integer $m\ge2$. For sufficiently small $|v|$, suppose
$\tau\in H^m(\Lambda^4T^*M)$ is $\cK$-invariant and
$\tau=d_v\alpha_0$ for a $\cK$-invariant
$\alpha_0\in H^{m+1}(\Lambda^3T^*M)$. If $P_{\ex}\tau=0$, then $\tau=0$.
\end{lemma}
\begin{proof}
On $q$-forms, the operator $\Delta_{v,q}=d_vd_v^*+d_v^*d_v$ is
self-adjoint and elliptic. Since $H^3(\CP^3;\R)=0$, $\Delta_{0,3}$ is
invertible, and $\Delta_{v,3}-\Delta_{0,3}$ has order at most one with
norm $O(|v|)$ from $H^{m+1}$ to $H^{m-1}$. Thus $\Delta_{v,3}$ is
invertible for sufficiently small $|v|$, with uniform bound
\[
 \norm{\Delta_{v,3}^{-1}}_{H^{m-1}\to H^{m+1}}\le C_m.
\]
Put $\alpha=\Delta_{v,3}^{-1}d_v^*\tau$. Because $\cK$ preserves $g_0$,
$F$, $k_v$, and $T_v$, the operators $d_v$, $d_v^*$, and $\Delta_{v,3}$
commute with $\cK$; hence $\alpha\in H^{m+1}(\Lambda^3T^*M)$ is
$\cK$-invariant and satisfies
\begin{equation}\label{direct:eq:potential-bound}
 \norm{\alpha}_{H^{m+1}}\le C_m\norm{\tau}_{H^m}.
\end{equation}

Rewriting $\Delta_{v,3}\alpha=d_v^*\tau$ as
$d_v^*(\tau-d_v\alpha)=d_v(d_v^*\alpha)$, note that
$d_v^*\alpha\in H^m(\Lambda^2T^*M)$ is $\cK$-invariant with $m\ge2$, so
$d_v^2(d_v^*\alpha)=0$ in $L^2$ by Lemma~\ref{lem:transport}.
Integrating by parts gives
\[
 \begin{aligned}
 \norm{d_v^*(\tau-d_v\alpha)}_{L^2}^2
 &=\ip{d_v(d_v^*\alpha)}{d_v^*(\tau-d_v\alpha)}_{L^2}\\
 &=\ip{d_v^2(d_v^*\alpha)}{\tau-d_v\alpha}_{L^2}=0,
 \end{aligned}
\]
whence $d_v^*(\tau-d_v\alpha)=0$. Pairing this equation with
$\alpha_0-\alpha$ and using $d_v\alpha_0=\tau$ gives
\[
 0=\ip{\tau-d_v\alpha}{d_v(\alpha_0-\alpha)}_{L^2}
  =\norm{\tau-d_v\alpha}_{L^2}^2.
\]
Thus $\tau=d_v\alpha$.

Now $P_{\ex}d\alpha=d\alpha$ and $P_{\ex}\tau=0$ imply
\[
 \tau=(\Id-P_{\ex})d_v\alpha
      =(\Id-P_{\ex})(d_v-d)\alpha.
\]
The last difference of operators is zeroth order with coefficients
$O(|v|)$. Therefore from \eqref{direct:eq:potential-bound} we obtain
\[
\norm{\tau}_{H^m}=\norm{(\Id-P_{\ex})(d_v-d)\alpha}_{H^m}\le C'_m|v|\norm{\tau}_{H^m}.
\]
Choosing $C'_m|v|<1$ proves the claim.
\end{proof}

\subsection{The linearized equations and smooth surjectivity}\label{direct:sec:linear}

The linearization of $\mathcal Q_0$ with respect to $(s,Z,\psi)$ at the
zero triple is
\begin{equation}\label{direct:eq:A}
 L(s,Z,\psi)=
 \begin{pmatrix}
 \begin{aligned}
 &\fullform{s}+d*_0d(\iota_Z\rho_0+\psi\omega_0)
 \end{aligned}\\[5pt]
 (1+\Delta_0)^{1/2}
 \displaystyle\frac{\fullvolume{s}}{\vol_0}
 \end{pmatrix}.
\end{equation}
Every term in the first component is exact, so the projection
$P_{\ex}$ acts as the identity after linearization.

\begin{lemma}\label{direct:lem:linear-identities}
For every smooth exact four-form $s$ and smooth vector field $V$,
\begin{align}
 &(\iota_V\rho_0)\wedge\bigl[\fullform{s}\bigr]=0,
    \label{direct:eq:linear-vector}\\
 &\omega_0\wedge\bigl[\fullform{s}\bigr]\notag\\*
 &\qquad=12\bigl(\fullvolume{s}\bigr).
    \label{direct:eq:linear-volume}
\end{align}
\end{lemma}
\begin{proof}
For small $t\in\R$, the forms
\[
 S_t=S_0+ts,\qquad \omega_t=\Hh_4(S_t),\qquad R_t=d\omega_t/3
\]
remain stable. Since $S_t$ is closed, we have $\omega_t\wedge R_t=0$
and $dR_t=0$, so Lemma~\ref{lem:closed-stable} and the type identity
$(\iota_VR_t)\wedge\omega_t^2=0$ yield
\[
 (\iota_VR_t)\wedge(d\widehat R_t+4S_t)=0.
\]
Since $d\widehat R_0+4S_0=0$, differentiating in $t$ at $t=0$
gives \eqref{direct:eq:linear-vector}.

Applying $d$ to $\omega_t\wedge\widehat R_t=0$ and using
$d\omega_t=3R_t$ gives $\omega_t\wedge d\widehat R_t
=-3R_t\wedge\widehat R_t$. Since $4\omega_t\wedge S_t=2\omega_t^3$,
we obtain
\[
 \omega_t\wedge(d\widehat R_t+4S_t)
 =2\omega_t^3-3R_t\wedge\widehat R_t,
\]
and differentiating this identity in $t$ at $t=0$ gives
\eqref{direct:eq:linear-volume}.
\end{proof}

Recall from Proposition~\ref{prop:normal-inverse} that $\mathfrak{aut}_0$
denotes the space of smooth vector fields on $M$ preserving
$(\omega_0,\rho_0,\widehat\rho_0)$.

The following proposition reformulates equation~(3.17) and
Proposition~3.19 of \cite{Foscolo} in terms of differential forms.

\begin{proposition}[Foscolo]\label{direct:prop:foscolo-projected-kernel}
Let $(N,\omega,\rho,\widehat\rho)$ be a connected complete
nearly K\"ahler six-manifold with $d\omega=3\rho$ and
$d\widehat\rho=-2\omega^2$. Suppose that $N$ is not isometric
to the round six-sphere.

Let $\pi_{1\oplus1\oplus6}$ denote the pointwise orthogonal
projection of three-forms onto
\[
 \R\rho_p\oplus\R\widehat\rho_p
 \oplus\{\theta\wedge\omega_p:\theta\in T_p^*N\},
 \qquad p\in N.
\]
For a smooth vector field $X$ and smooth real functions $u,w$
on $N$, the equation
\[
 \pi_{1\oplus1\oplus6}
 \left[
   d(u\omega-\iota_X\rho)
   +\frac12 d^*(w\omega^2)
 \right]=0
\]
holds if and only if $u=w=0$ and
$\Lie_X\omega=\Lie_X\rho=\Lie_X\widehat\rho=0$.
\end{proposition}

\begin{lemma}\label{direct:lem:C-kernel}
The equation $d(\iota_Z\rho_0+\psi\omega_0)=0$ holds if and only if
$\psi=0$ and $Z\in\mathfrak{aut}_0$.
\end{lemma}

\begin{proof}
The homogeneous nearly K\"ahler $\CP^3$ satisfies the hypotheses
of Proposition~\ref{direct:prop:foscolo-projected-kernel}.
Suppose that $d(\iota_Z\rho_0+\psi\omega_0)=0$.
Applying the proposition with $X=-Z$, $u=\psi$ and $w=0$ gives
$\psi=0$ and $Z\in\mathfrak{aut}_0$.

Conversely, if $\psi=0$ and $Z\in\mathfrak{aut}_0$, Cartan's
formula and $d\rho_0=0$ give
$d(\iota_Z\rho_0)=\Lie_Z\rho_0=0$.
\end{proof}

\begin{lemma}\label{direct:lem:auxiliary-symbol}
The first-order map
\[
 \mathscr C:(Z,\psi)\longmapsto d(\iota_Z\rho_0+\psi\omega_0)
\]
has injective principal symbol at every nonzero covector. Denote the
$L^2$-adjoint of $\mathscr C$ by $\mathscr C^*$. Then
$\mathscr C^*\mathscr C$ is a strongly elliptic, self-adjoint
second-order operator, and its restriction to
$(\ker\mathscr C)^\perp$ is invertible.
\end{lemma}
\begin{proof}
We use the Fourier convention $\sigma(d)=i\xi\wedge$. By homogeneity we
may assume $|\xi|=1$; since $\SU(3)$ acts transitively on unit
covectors, we choose an adapted orthonormal coframe $(e^1,\ldots,e^6)$
with $\xi=e^6$ and dual frame $(e_1,\ldots,e_6)$. On the four-plane
spanned by $e_1,\ldots,e_4$, write
\[
 \omega_1=e^{12}+e^{34},\qquad
 \omega_2=e^{13}-e^{24},\qquad
 \omega_3=e^{14}+e^{23}.
\]
In this coframe,
\[
 \omega_0=\omega_1+e^5\wedge\xi,\qquad
 \rho_0=e^5\wedge\omega_2-\xi\wedge\omega_3.
\]

Decompose $Z=Z^\top+Z_5e_5+Z_6e_6$, where $Z^\top$ lies in the
four-plane. The principal symbol sends $(Z,\psi)$ to
$i\xi\wedge(\iota_Z\rho_0+\psi\omega_0)$. A direct contraction gives
\[
 \xi\wedge(\iota_Z\rho_0+\psi\omega_0)
 =-\xi\wedge e^5\wedge\iota_{Z^\top}\omega_2
   +\xi\wedge(\psi\omega_1+Z_5\omega_2-Z_6\omega_3).
\]
The two displayed summands are orthogonal. Moreover, the $\omega_j$
are mutually orthogonal, $|\omega_j|^2=2$, and
$|\iota_{Z^\top}\omega_2|^2=|Z^\top|^2$. Hence
\[
 |\xi\wedge(\iota_Z\rho_0+\psi\omega_0)|^2
 =|Z^\top|^2+2Z_5^2+2Z_6^2+2\psi^2,
\]
which vanishes only when $Z=0$ and $\psi=0$.

Thus $\mathscr C^*\mathscr C$
has positive definite principal symbol, so it is strongly elliptic with
kernel $\ker\mathscr C$. Self-adjoint elliptic theory on compact $M$
gives a smooth inverse on $(\ker\mathscr C)^\perp$.
\end{proof}

\begin{proposition}\label{direct:prop:onto}
For every smooth exact four-form $\beta$ and smooth function $u$, there
exist a smooth exact four-form $s$, a smooth vector field
$Z\in\mathfrak{aut}_0^\perp$, and a smooth function $\psi$ such that
\begin{align}
 \fullform{s}+d*_0d(\iota_Z\rho_0+\psi\omega_0)&=\beta,
 \label{direct:eq:onto-form}\\
 \fullvolume{s}&=u\vol_0.
 \label{direct:eq:onto-volume}
\end{align}
Consequently, $L$ maps smooth triples $(s,Z,\psi)$ with $s$ exact
surjectively onto pairs consisting of a smooth exact four-form and a
smooth function.
\end{proposition}
\begin{proof}
Moving the term involving $Z$ and $\psi$ to the right-hand side
of \eqref{direct:eq:onto-form}, we obtain the four-form
\begin{equation}\label{direct:eq:corrected-form}
 \beta'=\beta-d*_0d(\iota_Z\rho_0+\psi\omega_0).
\end{equation}
If $s$ solves the resulting equation and \eqref{direct:eq:onto-volume},
then Lemma~\ref{direct:lem:linear-identities} gives
\begin{align}
 (\iota_V\rho_0)\wedge\beta'&=0
 \quad\text{for every vector field }V,
 \label{direct:eq:forcing-vector}\\
 \omega_0\wedge\beta'&=12u\vol_0.
 \label{direct:eq:forcing-volume}
\end{align}
We first choose $Z$ and $\psi$ so that these two conditions hold.

Write $\mathscr I(V,f)=\iota_V\rho_0+f\omega_0$, so that
$\mathscr C=d\circ\mathscr I$. Multiplying
\eqref{direct:eq:forcing-volume} by $f$, adding
\eqref{direct:eq:forcing-vector} and integrating over $M$ gives
\[
 \int_M\mathscr I(V,f)\wedge\beta'
 =12\int_M fu\,\vol_0
\]
for every smooth pair $(V,f)$. Conversely, taking $f=0$ and
varying $V$ gives \eqref{direct:eq:forcing-vector} pointwise,
while taking $V=0$ and varying $f$ gives
\eqref{direct:eq:forcing-volume}.

Since $\mathscr I(V,f)$ is a two-form, Stokes' theorem gives
\[
 \int_M\mathscr I(V,f)\wedge d*_0\mathscr C(Z,\psi)
 =-\ip{\mathscr C(V,f)}{\mathscr C(Z,\psi)}_{L^2}.
\]
Substituting \eqref{direct:eq:corrected-form} into the integral
identity for $\beta'$, we thus obtain
\[
 \ip{\mathscr C(V,f)}{\mathscr C(Z,\psi)}_{L^2}
 =12\int_M fu\,\vol_0-\int_M\mathscr I(V,f)\wedge\beta.
\]

Let $\mathscr I^*$ denote the pointwise adjoint of $\mathscr I$.
The right-hand side is $\ip{(V,f)}{b}_{L^2}$ with
$b=(0,12u)-\mathscr I^*(*_0\beta)$.
Hence the two conditions on $\beta'$ are equivalent to the
elliptic equation
\[
 \mathscr C^*\mathscr C(Z,\psi)=b.
\]

By Lemma~\ref{direct:lem:auxiliary-symbol}, it suffices to show
that $b\perp\ker\mathscr C$. If $(V,f)\in\ker\mathscr C$, then
$f=0$ and $d(\iota_V\rho_0)=0$ by
Lemma~\ref{direct:lem:C-kernel}. Writing $\beta=d\gamma$ and
integrating by parts, we find
\[
 \ip{(V,f)}{b}_{L^2}
 =-\int_M(\iota_V\rho_0)\wedge d\gamma
 =\int_M d(\iota_V\rho_0)\wedge\gamma=0.
\]
Thus there is a unique smooth solution
$(Z,\psi)\in(\ker\mathscr C)^\perp$. Since
$\ker\mathscr C=\mathfrak{aut}_0\times\{0\}$, we have
$Z\perp\mathfrak{aut}_0$.

Since $\beta'$ is exact, we may apply Corollary~\ref{cor:range}
to $(0,\beta')$. The first equation gives
$r=\tfrac13 d(D\Hh_4(S_0)[s])$, so the second becomes
\begin{equation}\label{direct:eq:range-solution}
 \fullform{s}+d*_0d(\iota_Y\rho_0)=\beta'
\end{equation}
for a smooth exact four-form $s$ and a smooth vector field $Y$.
Wedging \eqref{direct:eq:range-solution} with $\iota_Y\rho_0$ and
using \eqref{direct:eq:linear-vector} and \eqref{direct:eq:forcing-vector}
gives
\[
 0=\int_M(\iota_Y\rho_0)\wedge d*_0d(\iota_Y\rho_0)
   =-\norm{d(\iota_Y\rho_0)}_{L^2}^2.
\]
Thus $d(\iota_Y\rho_0)=0$. Wedging \eqref{direct:eq:range-solution}
with $\omega_0$ and using \eqref{direct:eq:linear-volume} and
\eqref{direct:eq:forcing-volume} gives \eqref{direct:eq:onto-volume}.
Substituting \eqref{direct:eq:corrected-form} into
\eqref{direct:eq:range-solution} gives \eqref{direct:eq:onto-form}.

For a prescribed scalar component of $L$, take $u$ to be
$(1+\Delta_0)^{-1/2}$ applied to that component.
\end{proof}

This proves smooth surjectivity. We next verify surjectivity of the
principal symbol of $L$ and construct the bounded inverse required
by the implicit function theorem.

\subsection{The principal symbol}\label{direct:sec:symbol}

We now examine the principal symbol of the linearized operator $L$. Lemma~\ref{direct:lem:auxiliary-symbol}
provides part of the calculation.

\begin{proposition}\label{direct:prop:full-symbol}
Let $L$ be the linearization in \eqref{direct:eq:A}.
Fix $p\in M$ and a nonzero real covector $\xi\in T_p^*M$.

The principal symbol $\sigma_2(L)(p,\xi)$ acts on triples
$(s,Z,\psi)$ satisfying
\[
 s\in\Lambda^4T_p^*M\otimes\C,\qquad
 Z\in T_pM\otimes\C,\qquad
 \psi\in\C,
 \qquad \xi\wedge s=0,
\]
and maps surjectively onto pairs $(\beta,u)$ satisfying
\[
 \beta\in\Lambda^4T_p^*M\otimes\C,\qquad
 u\in\C,\qquad
 \xi\wedge \beta=0.
\]
Since $\{s\in\Lambda^4T_p^*M\otimes\C:\xi\wedge s=0\}$ has complex
dimension $10$, the spaces of such triples $(s,Z,\psi)$ and pairs
$(\beta,u)$ have complex dimensions $17$ and $11$, respectively; hence
\[
 \left\{
 (s,Z,\psi):
 \xi\wedge s=0,\quad
 \sigma_2(L)(p,\xi)(s,Z,\psi)=0
 \right\}
\]
has complex dimension $6$.
\end{proposition}

\begin{proof}
By homogeneity and the transitivity of $\SU(3)$ on unit covectors,
we may take $\xi=e^6$ in the adapted orthonormal coframe of
Lemma~\ref{direct:lem:auxiliary-symbol}. Let
$W=\operatorname{span}\{e_1,\ldots,e_4\}$, oriented by $e^{1234}$,
and denote its Hodge star by $*_4$. We use complex coefficients
throughout. The forms $\omega_1,\omega_2,\omega_3$
form a basis of $\Lambda^2_+W^*$ and satisfy
$\omega_j\wedge\omega_k=2\delta_{jk}e^{1234}$. In this coframe,
\[
 \omega_0=\omega_1+e^5\wedge\xi,\qquad
 \rho_0=e^5\wedge\omega_2-\xi\wedge\omega_3,\qquad
 \widehat\rho_0=e^5\wedge\omega_3+\xi\wedge\omega_2.
\]

Put $\dot\omega=D\Hh_4(S_0)[s]$ and write
$(\beta,u)=\sigma_2(L)(p,\xi)(s,Z,\psi)$.
The symbol of $P_{\ex}=dd^*G_4$ at $\xi$ is
$\xi\wedge\iota_{\xi^\sharp}$, which acts as the identity on
$\ker(\xi\wedge)$. In \eqref{direct:eq:A}, the term $4s$ has
order zero, and only the term involving $d\dot\omega$ in the
volume variation contributes to the second-order symbol.
Since $\sigma_1(d)=i\xi\wedge$ and
$\sigma_1((1+\Delta_0)^{1/2})=|\xi|=1$, we obtain
\[
 \begin{aligned}
 \beta&=-\tfrac13\xi\wedge D\Hh_3(\rho_0)[\xi\wedge\dot\omega]
        -\xi\wedge *_0\bigl(\xi\wedge(\iota_Z\rho_0+\psi\omega_0)\bigr),\\
 u&=-\frac{i}{6}
       \frac{\xi\wedge\dot\omega\wedge\widehat\rho_0}{\vol_0}.
 \end{aligned}
\]

We first determine which $\dot\omega$ can occur. Differentiating
\eqref{eq:stable-four} gives $s=\omega_0\wedge\dot\omega$.
Write $\dot\omega=a+e^5\wedge b+\xi\wedge\gamma$, where
$a\in\Lambda^2W^*$, $b\in W^*$ and $\gamma\in\xi^\perp$.
The condition $\xi\wedge s=0$ becomes
\[
 0=\xi\wedge\omega_1\wedge a
   +\xi\wedge e^5\wedge\omega_1\wedge b.
\]
The two terms vanish separately. Since $b\mapsto\omega_1\wedge b$
is an isomorphism from $W^*$ to $\Lambda^3W^*$, we have $b=0$.
Since $*_4\omega_1=\omega_1$, the condition $\omega_1\wedge a=0$
eliminates the $\omega_1$ component of $a$.
Thus the allowed variations are precisely
\[
 \dot\omega=t_2\omega_2+t_3\omega_3+\alpha_-+\xi\wedge\gamma,
 \qquad \alpha_-\in\Lambda^2_-W^*,\quad \gamma\in\xi^\perp.
\]

To compute $D\Hh_3(\rho_0)$, replace $e^5$ by $e^5+t\xi$
in the expressions for $\rho_0$ and $\widehat\rho_0$, keeping
the other covectors fixed. The resulting variations are
$\xi\wedge\omega_2$ and $\xi\wedge\omega_3$, respectively.
Similarly, replacing $\xi$ by $(1-t)\xi$ gives the variations
$\xi\wedge\omega_3$ and $-\xi\wedge\omega_2$. By equivariance
of $\Hh_3$,
\[
 \begin{aligned}
 D\Hh_3(\rho_0)[\xi\wedge\omega_2]&=\xi\wedge\omega_3,\\
 D\Hh_3(\rho_0)[\xi\wedge\omega_3]&=-\xi\wedge\omega_2.
 \end{aligned}
\]
Both terms vanish after wedging with $\xi$. On the other hand,
$\alpha_-\wedge\omega_j=0$ for $j=1,2,3$, so
$\xi\wedge\alpha_-$ wedges to zero with $\omega_0$, $\rho_0$
and $\widehat\rho_0$. Hence it lies in $\Lambda^3_{12}\otimes\C$
and \eqref{eq:dual-derivatives} gives
\[
 D\Hh_3(\rho_0)[\xi\wedge\alpha_-]
 =-*_0(\xi\wedge\alpha_-)=-e^5\wedge\alpha_-.
\]
Thus $s$ contributes $\tfrac13\xi\wedge e^5\wedge\alpha_-$
to $\beta$. In the scalar component only $t_3$ contributes, since
\[
 \xi\wedge\dot\omega\wedge\widehat\rho_0
 =t_3\,\xi\wedge e^5\wedge\omega_3^2=-2t_3\vol_0.
\]

Write $Z=Z^\top+Z_5e_5+Z_6e_6$ with $Z^\top\in W\otimes\C$.
For $\theta\in W^*$ and $\alpha\in\Lambda^2W^*$ we have
$*_0(\xi\wedge e^5\wedge\theta)=-*_4\theta$ and
$*_0(\xi\wedge\alpha)=-e^5\wedge *_4\alpha$.
Applying $-\xi\wedge *_0$ to the formula for
$\xi\wedge(\iota_Z\rho_0+\psi\omega_0)$ in the proof of
Lemma~\ref{direct:lem:auxiliary-symbol} and adding the contribution
of $s$, we obtain
\[
 \begin{aligned}
 \beta&=-\xi\wedge *_4(\iota_{Z^\top}\omega_2)
   +\xi\wedge e^5\wedge
    \bigl(\psi\omega_1+Z_5\omega_2-Z_6\omega_3+\tfrac13\alpha_-\bigr),\\
 u&=\tfrac{i}{3}t_3.
 \end{aligned}
\]

Given $\beta$ with $\xi\wedge\beta=0$, write it uniquely as
\[
 \beta=\xi\wedge\eta+\xi\wedge e^5\wedge
 (b_1\omega_1+b_2\omega_2+b_3\omega_3+\beta_-),
 \qquad \eta\in\Lambda^3W^*,\quad \beta_-\in\Lambda^2_-W^*.
\]
Since $\omega_2$ is nondegenerate on $W$, there is a unique
$Z^\top$ with $-*_4(\iota_{Z^\top}\omega_2)=\eta$.
Taking $(\psi,Z_5,Z_6)=(b_1,b_2,-b_3)$ and $\alpha_-=3\beta_-$
gives the prescribed four-form. We can then prescribe $u$ by
taking $t_3=-3iu$ without changing $\beta$.

Taking $s=\omega_0\wedge\dot\omega$ now gives a preimage of
$(\beta,u)$. For $(\beta,u)=(0,0)$, we must have $Z=0$, $\psi=0$,
$\alpha_-=0$ and $t_3=0$. The remaining parameters $t_2\in\C$
and $\gamma\in\xi^\perp$ are free, so the kernel has complex
dimension $1+5=6$.
\end{proof}

\begin{remark}
Taking the order-two symbol of \eqref{direct:eq:linear-volume} (whose
right-hand side is first order in $s$) shows that $\omega_0$ annihilates
the four-form symbol of $s$, and likewise of $Z$ from the formula above.
Without $\psi$, the four-form symbol therefore lands in the
nine-dimensional hyperplane $\{\beta\in\ker(\xi\wedge):\omega_0\wedge\beta=0\}$,
while $\psi$ supplies $\xi\wedge e^5\wedge\omega_1$.
\end{remark}

\subsection{The bounded inverse and the gauge}\label{direct:sec:gauge}

We will require $(s,Z,\psi)$ to be $L^2$-orthogonal to $\ker L$ as a gauge fixing condition.
We first specify the meaning of this condition and construct
the corresponding orthogonal projection.

Extend the operator in \eqref{direct:eq:A} to arbitrary four-forms by
\[
 L(s,Z,\psi):=L(P_{\ex}s,Z,\psi).
\]
We continue to denote this extension by $L$.
For every $j\ge0$, it is bounded from
\[
 H^{j+2}(\Lambda^4T^*M)
 \times H^{j+2}(TM)
 \times H^{j+2}(M)
\]
to
\[
 H^j_{\ex}(\Lambda^4T^*M)\times H^j(M).
\]

Here $\ker L$ means the space of triples
\[
 s\in L^2(\Lambda^4T^*M),\qquad
 Z\in L^2(TM),\qquad \psi\in L^2(M)
\]
such that $L(s,Z,\psi)=0$ in the sense of distributions.
This is a closed subspace of the product $L^2$ space,
because $L$ is bounded from $L^2$ to $H^{-2}$.

Set $P=\operatorname{diag}(P_{\ex},\Id)$ on pairs $(\beta,u)$. Since
$PL=L$, taking adjoints gives $L^*P=L^*$ (and the four-form component
of $L^*$ is exact). Consider the fourth-order operator
\begin{equation}\label{direct:eq:B}
 B:=LL^*+\operatorname{diag}\bigl((1+\Delta_4)^2(\Id-P_{\ex}),\,0\bigr).
\end{equation}

\begin{proposition}\label{direct:prop:B-elliptic}
The operator $B$ in \eqref{direct:eq:B} is a self-adjoint elliptic
pseudodifferential operator of order four.
\end{proposition}
\begin{proof}
Both summands have order at most four and are self-adjoint (since
$P_{\ex}$ is self-adjoint and commutes with $\Delta_4$). For any
nonzero $\xi\in T_x^*M$, the identity
$\xi\wedge\iota_{\xi^\sharp}+\iota_{\xi^\sharp}\xi\wedge=|\xi|^2\Id$
shows that
$\sigma_0(P_{\ex})=\sigma_1(d)\sigma_1(d^*)\sigma_{-2}(G_4)
=|\xi|^{-2}\xi\wedge\iota_{\xi^\sharp}$ is the orthogonal projection
onto $\ker(\xi\wedge:\Lambda^4\to\Lambda^5)$. Using
$\sigma_2(\Delta_4)=|\xi|^2\Id$, the principal quadratic form of $B$ is
\[
 \ip{\sigma_4(B)(\beta,u)}{(\beta,u)}
 =\bigl|\sigma_2(L)^*(\beta,u)\bigr|^2
  +|\xi|^4\bigl|(\Id-\sigma_0(P_{\ex}))\beta\bigr|^2.
\]
If this vanishes, then $\beta=\sigma_0(P_{\ex})\beta$, so
$\xi\wedge\beta=0$; by Proposition~\ref{direct:prop:full-symbol},
$(\beta,u)$ lies in $\im\sigma_2(L)=(\ker\sigma_2(L)^*)^\perp$, which
together with $\sigma_2(L)^*(\beta,u)=0$ forces $(\beta,u)=0$. Hence
$\sigma_4(B)(x,\xi)$ is positive definite for every $\xi\ne0$, proving
ellipticity.
\end{proof}

\begin{proposition}\label{direct:prop:inverse}
The operator $B$ in \eqref{direct:eq:B} is invertible, and $B^{-1}$ is
a pseudodifferential operator of order $-4$. Define
\begin{equation}\label{direct:eq:inverse}
 L^\dagger:=L^*B^{-1}P.
\end{equation}
Then $L^\dagger$ has order $-2$ and satisfies $LL^\dagger=P$, while
$\Pi:=L^\dagger L$ has order zero and is the $L^2$-orthogonal
projection onto $(\ker L)^\perp$.

For every $j\ge0$, $\beta\in H^j_{\ex}(\Lambda^4T^*M)$, and
$u\in H^j(M)$, there is a unique triple
$(s,Z,\psi)\in H^{j+2}(\Lambda^4T^*M)\times H^{j+2}(TM)\times H^{j+2}(M)$
satisfying
\[
 L(s,Z,\psi)=(\beta,u),\qquad \Pi(s,Z,\psi)=(s,Z,\psi).
\]
It is given by $(s,Z,\psi)=L^\dagger(\beta,u)$ and obeys
\[
 \norm{s}_{H^{j+2}}+\norm{Z}_{H^{j+2}}+\norm{\psi}_{H^{j+2}}
 \le C_j\bigl(\norm{\beta}_{H^j}+\norm{u}_{H^j}\bigr).
\]
\end{proposition}
\begin{proof}
If $B(\beta,u)=0$ in distributions, elliptic regularity makes
$(\beta,u)$ smooth, and
\[
 0=\ip{B(\beta,u)}{(\beta,u)}_{L^2}
  =\norm{L^*(\beta,u)}_{L^2}^2
   +\norm{(1+\Delta_4)(\Id-P_{\ex})\beta}_{L^2}^2
\]
gives $L^*(\beta,u)=0$ and $P_{\ex}\beta=\beta$. By
Proposition~\ref{direct:prop:onto}, $(\beta,u)=L(s,Z,\psi)$ for some
smooth triple, so
\[
 \norm{\beta}_{L^2}^2+\norm{u}_{L^2}^2
 =\ip{L(s,Z,\psi)}{(\beta,u)}_{L^2}
 =\ip{(s,Z,\psi)}{L^*(\beta,u)}_{L^2}=0.
\]
Thus $\ker B=0$. By self-adjoint elliptic theory on compact $M$
\cite[Sections~0.3--0.5]{Taylor}, $B$ is invertible with
pseudodifferential inverse $B^{-1}$ of order $-4$, mapping $H^j$
boundedly to $H^{j+4}$ for every $j\ge0$.

Since $PL=L$ and $L^*P=L^*$, we have $PB=PLL^*=LL^*=LL^*P=BP$. Hence
$B^{-1}$ commutes with $P$, so $B^{-1}P$ is self-adjoint. It follows
immediately that $L^\dagger=L^*B^{-1}P$ has order $-2$ and satisfies
\[
 \begin{alignedat}{2}
 LL^\dagger &= LL^*B^{-1}P=BPB^{-1}P=P, &\qquad
 \Pi^2 &= L^\dagger PL=\Pi,\\
 L\Pi &= PL=L, &
 \Pi L^\dagger &= L^\dagger P=L^\dagger,
 \end{alignedat}
\]
and $\Pi=L^*(B^{-1}P)L$ is self-adjoint of order zero, hence bounded on
$L^2$. The identities $L\Pi=L$ and $\Pi=L^\dagger L$ (valid on $L^2$
since $L:L^2\to H^{-2}$ and $L^\dagger:H^{-2}\to L^2$ are bounded) give
$\ker\Pi=\ker L$, so $\Pi$ is the $L^2$-orthogonal projection onto
$(\ker L)^\perp$.

Finally, if $\beta\in H^j_{\ex}(\Lambda^4T^*M)$, then
$(s,Z,\psi)=L^\dagger(\beta,u)$ satisfies $L(s,Z,\psi)=P(\beta,u)=(\beta,u)$
and $\Pi(s,Z,\psi)=(s,Z,\psi)$, with the stated $H^{j+2}$ bound. Any
two solutions differ by an element of $\ker L\cap\im\Pi=\{0\}$.
\end{proof}

We impose the gauge condition
\begin{equation}\label{direct:eq:gauge-condition}
 (s,Z,\psi)=\Pi(s,Z,\psi).
\end{equation}
This is precisely $L^2$-orthogonality to $\ker L$.

For $Y\in\mathfrak{aut}_0$, we have $d(\iota_Y\rho_0)=0$ and hence
$(0,Y,0)\in\ker L$; consequently, \eqref{direct:eq:gauge-condition}
implies
\begin{equation}\label{direct:eq:aux-gauge}
 \int_M g_0(Z,Y)\vol_0=0\qquad(Y\in\mathfrak{aut}_0).
\end{equation}
The four-form component of every triple in the image of $L^\dagger$ is
exact, so \eqref{direct:eq:gauge-condition} also forces $s=P_{\ex}s$.

\subsection{Direct existence and smoothness}\label{direct:sec:existence}

On $\mathcal X:=H^8(\Lambda^4T^*M)\times H^8(TM)\times H^8(M)$,
consider the gauge-fixed equation
\begin{equation}\label{direct:eq:ambient}
 \mathcal Q^{\mathrm{gauge}}_v(s,Z,\psi)
 :=L^\dagger\mathcal Q_v(P_{\ex}s,Z,\psi)+(\Id-\Pi)(s,Z,\psi)=0.
\end{equation}
By \eqref{direct:eq:Banach-map} and Proposition~\ref{direct:prop:inverse},
$\mathcal Q^{\mathrm{gauge}}_v$ defines a jointly real-analytic map from
a neighborhood of zero in $\R^2\times\mathcal X$ to $\mathcal X$,
vanishing at $(0,0)$ with derivative
\begin{equation}\label{direct:eq:identity-linearization}
 D_{(s,Z,\psi)}\mathcal Q^{\mathrm{gauge}}_0(0,0,0)
 =L^\dagger L+(\Id-\Pi)=\Id.
\end{equation}
We establish existence, $\cK$-invariance, and joint smoothness at once
by extending $v$ to the Lie algebra $\mathfrak{sp}(2)$.

\begin{lemma}\label{direct:lem:smoothness}
There exist a small $\Sp(2)$-invariant ball $B_0\subset\mathcal X$
about zero and a neighborhood of $v=0$ in $\R^2$ on which
\eqref{direct:eq:ambient} has a unique solution
$(s_v,Z_v,\psi_v)\in B_0$. This branch vanishes at $v=0$, is real
analytic in $v$ with values in $\mathcal X$, is $\cK$-invariant, and is
jointly smooth in space and $v$.
\end{lemma}
\begin{proof}
For $X\in\mathfrak{sp}(2)\subset\mathfrak u(4)$, let $\widetilde X(z)=Xz$
be the fundamental vector field on $S^7$, put $h_X=\alpha(\widetilde X)$
(which descends to $M$ since $\Sp(2)$ commutes with the Hopf circle),
and let $T_X=\pi_*\widetilde X$ on $M$. On a small
$\operatorname{Ad}(\Sp(2))$-invariant neighborhood
$W\subset\mathfrak{sp}(2)$ of $0$, we have $1+h_X>0$ on $M$, and we set

\[
 d_X=d-(1+h_X)^{-1}F\wedge\iota_{T_X}.
\]
Writing
$\mathfrak k=\operatorname{Lie}(\cK)\subset\mathfrak{sp}(2)$, taking
$A_v=i\,\operatorname{diag}(x,y,-y,-x)\in\mathfrak k$ recovers
$h_{A_v}=h_v$, $T_{A_v}=T_v$, and $d_{A_v}=d_v$.

Write $U=(s,Z,\psi)$ and replace $d_v$ by $d_X$ in
\eqref{direct:eq:unknowns}, \eqref{direct:eq:Q}, and
\eqref{direct:eq:ambient}. Since $P_{\ex}$ is fixed and $d_X$
depends real analytically on $X$, the resulting map
$(X,U)\mapsto\mathcal Q^{\mathrm{gauge}}_X(U)$ is real analytic
near $(0,0)$ in $W\times\mathcal X$ with values in $\mathcal X$.
It vanishes at $(0,0)$, and its derivative there with respect to
$U$ is $\Id$ by \eqref{direct:eq:identity-linearization}.

Choosing an $\Sp(2)$-invariant ball $B_0\subset\mathcal X$ about zero
and shrinking the $\operatorname{Ad}(\Sp(2))$-invariant neighborhood
$W$, Theorem~\ref{thm:analytic-ift} yields a unique real-analytic
solution branch $X\mapsto U(X)\in B_0$ of
$\mathcal Q^{\mathrm{gauge}}_X(U(X))=0$ with $U(0)=0$. Setting
$(s_v,Z_v,\psi_v):=U(A_v)$ gives the unique solution of
\eqref{direct:eq:ambient} in $B_0$, real analytic in $v$.

Every $g\in\Sp(2)$ preserves $\alpha$, $F$, and the background
homogeneous structure $(\omega_0,\rho_0,\widehat\rho_0,g_0)$, so it
commutes with every background operator in \eqref{direct:eq:ambient}
and satisfies $g^*\circ d_X=d_{\operatorname{Ad}_{g^{-1}}X}\circ g^*$.
Since $g^*$ also preserves $B_0$, $g^*U(X)\in B_0$ solves
$\mathcal Q^{\mathrm{gauge}}_{\operatorname{Ad}_{g^{-1}}X}(g^*U(X))=0$,
and uniqueness in $B_0$ gives
\[
 g^*U(X)=U(\operatorname{Ad}_{g^{-1}}X)
 \qquad(g\in\Sp(2),\ X\in W).
\]
In particular, because $\cK\subset\Sp(2)$ is abelian and
$A_v\in\mathfrak k$, restricting to $g\in\cK$ and $X=A_v$ gives
$g^*U(A_v)=U(A_v)$, proving $\cK$-invariance.

Fix $p_0\in M$. Since $H^8\hookrightarrow C^0$, evaluation at $p_0$
is a bounded linear map on $\mathcal X$. Hence $X\mapsto U(X)_{p_0}$
is real analytic.

To recover $U(X)$ at other points, observe that
the transitive action of $\Sp(2)$ on $M$ makes the orbit map
$g\mapsto g\cdot p_0$ a submersion. Thus near any point of $M$
we can choose $g(p)\in\Sp(2)$ smoothly in $p$ so that
$g(p)\cdot p_0=p$. Evaluating the equivariance identity at $p_0$
gives
\[
 U(X)_p
 =g(p)_*\bigl(U(\operatorname{Ad}_{g(p)^{-1}}X)_{p_0}\bigr).
\]
The right-hand side depends smoothly on $(p,X)$. Taking $X=A_v$
proves the joint smoothness of $(s_v,Z_v,\psi_v)$ in $p$ and $v$.
\end{proof}

Applying $\Id-\Pi$ and $L$ to \eqref{direct:eq:ambient} and using
$\Pi L^\dagger=L^\dagger$ and $L(\Id-\Pi)=0$ recovers the gauge
condition \eqref{direct:eq:gauge-condition} (hence $P_{\ex}s_v=s_v$ and
\eqref{direct:eq:aux-gauge}) together with
$\mathcal Q_v(s_v,Z_v,\psi_v)=0$. Let $(S_v,\omega_v,R_v,\widehat R_v)$
be the forms associated to $s_v$ by \eqref{direct:eq:unknowns}. For
small $v$, the four-form
\[
 d_v\widehat R_v+4S_v+d_v *_0d_v(\iota_{Z_v}\rho_0+\psi_v\omega_0)
 =d_v\bigl(\widehat R_v-\widehat\rho_0+4d^*G_4s_v
           +*_0d_v(\iota_{Z_v}\rho_0+\psi_v\omega_0)\bigr)
\]
is $d_v$-exact, $\cK$-invariant, and of class $H^6$ (with invariant
$H^7$ potential), and its $P_{\ex}$-projection vanishes by
$\mathcal Q_v(s_v,Z_v,\psi_v)=0$. Lemma~\ref{direct:lem:target} ($m=6$)
and invertibility of $(1+\Delta_0)^{1/2}$ therefore show that
$(s_v,Z_v,\psi_v)$ satisfies both equations in
\eqref{direct:eq:residuals}.

\begin{proposition}\label{direct:prop:auxiliary-vanishing}
For sufficiently small $|v|$, the solution $(s_v,Z_v,\psi_v)$ of
\eqref{direct:eq:ambient} satisfies $Z_v=0$ and $\psi_v=0$. Thus
$(\omega_v,R_v,\widehat R_v)$ defines a positive $\SU(3)$-structure
and satisfies
\[
 d_v\omega_v=3R_v,\qquad
 d_v\widehat R_v=-2\omega_v^2.
\]
\end{proposition}

\begin{proof}
Fix a small $v$ and temporarily drop the subscript $v$ from the forms
and fields. By Lemma~\ref{direct:lem:smoothness} and
\eqref{direct:eq:residuals}, we have smooth $\cK$-invariant forms
satisfying
\[
 d_v\omega=3R,\qquad
 d_v\widehat R+4S+d_v *_0d_v(\iota_Z\rho_0+\psi\omega_0)=0,
 \qquad
 \frac{\omega^3}{6}=\frac{R\wedge\widehat R}{4}.
\]
The vector field $Z$ also satisfies \eqref{direct:eq:aux-gauge}.

The definitions of $S$ and $R$, together with $d_v^2=0$
on invariant forms, give $d_v S=0$ and $d_v R=0$.
Since $S=\omega^2/2$,
\[
 0=d_v S=\omega\wedge d_v\omega=3\omega\wedge R.
\]
Thus $\omega$ has type $(1,1)$ for the almost complex structure
determined by $R$, and $\omega\wedge\widehat R=0$
(see the proof of Proposition~\ref{prop:formal-NK}).
Positivity follows from closeness to $(\omega_0,\rho_0,\widehat\rho_0)$, so
$(\omega,R,\widehat R)$ is a positive $\SU(3)$-structure.

Since $d_v R=0$, Corollary~\ref{cor:transported-closed-stable} gives
$(\iota_ZR)\wedge d_v\widehat R=0$.
Moreover, $\iota_ZR$ has type $(2,0)+(0,2)$ and $\omega^2$
has type $(2,2)$, so $(\iota_ZR)\wedge\omega^2=0$.
Therefore
$(\iota_ZR)\wedge(d_v\widehat R+4S)=0$.
Differentiating $\omega\wedge\widehat R=0$ and using
$d_v\omega=3R$ gives
\begin{equation}\label{direct:eq:volume-identity}
 \omega\wedge(d_v\widehat R+4S)
 =2\omega^3-3R\wedge\widehat R=0.
\end{equation}
Consequently,
\[
 (\iota_ZR+\psi\omega)\wedge(d_v\widehat R+4S)=0.
\]

Wedge
$d_v\widehat R+4S+d_v *_0d_v(\iota_Z\rho_0+\psi\omega_0)$
with $\iota_ZR+\psi\omega$ and integrate with weight $k^{-1}$.
Lemma~\ref{lem:stokes} gives
\[
 \begin{aligned}
 0
 &=\int_M k^{-1}(\iota_ZR+\psi\omega)
       \wedge d_v *_0d_v(\iota_Z\rho_0+\psi\omega_0)\\
 &=-\int_M k^{-1}d_v(\iota_ZR+\psi\omega)
       \wedge *_0d_v(\iota_Z\rho_0+\psi\omega_0).
 \end{aligned}
\]

Put $\beta=\iota_Z\rho_0+\psi\omega_0$. To use the integral
identity, we first show that for all sufficiently small $v$,
\[
 \norm{(Z,\psi)}_{H^1}\le C\norm{d_v\beta}_{L^2},
\]
with $C$ independent of $v$.

By \eqref{direct:eq:aux-gauge} and Lemma~\ref{direct:lem:C-kernel},
$(Z,\psi)$ is orthogonal to $\ker\mathscr C$. The first positive
eigenvalue of $\mathscr C^*\mathscr C$ therefore gives
$\norm{(Z,\psi)}_{L^2}^2\le C\norm{\mathscr C(Z,\psi)}_{L^2}^2$.
By Lemma~\ref{direct:lem:auxiliary-symbol}, $\mathscr C^*\mathscr C$
is strongly elliptic. Thus G\aa rding's inequality and the fact that
$d_v-d$ is a zeroth-order operator of size $O(|v|)$ give
\[
 \norm{(Z,\psi)}_{H^1}
 \le C\norm{d\beta}_{L^2}
 \le C\norm{d_v\beta}_{L^2}+C|v|\norm{(Z,\psi)}_{L^2}.
\]
For small $|v|$ we absorb the last term into the left-hand side.

Now write
\[
 \iota_ZR+\psi\omega
 =\beta+\iota_Z(R-\rho_0)+\psi(\omega-\omega_0).
\]
Since $\tfrac12\le k^{-1}\le2$ for small $|v|$, the integral
identity and the Cauchy--Schwarz inequality give
\[
 \begin{aligned}
 \tfrac12\norm{d_v\beta}_{L^2}^2
 &\le \int_M k^{-1}|d_v\beta|_0^2\,\vol_0\\
 &=-\int_M k^{-1}d_v\bigl(\iota_Z(R-\rho_0)+\psi(\omega-\omega_0)\bigr)
          \wedge *_0d_v\beta\\
 &\le C\bigl(\norm{R-\rho_0}_{C^1}+\norm{\omega-\omega_0}_{C^1}\bigr)
       \norm{(Z,\psi)}_{H^1}\norm{d_v\beta}_{L^2}.
 \end{aligned}
\]
As $v\to0$, $R\to\rho_0$ and $\omega\to\omega_0$ in $C^1$ by
Lemma~\ref{direct:lem:smoothness}. The estimate above for
$\norm{(Z,\psi)}_{H^1}$ therefore forces $d_v\beta=0$ for small
$|v|$, and hence $Z=\psi=0$. The four-form equation reduces to
$d_v\widehat R=-4S=-2\omega^2$.
\end{proof}

The maps $v\mapsto\omega_v$ and
$v\mapsto R_v$ are real analytic with
values in $H^8$ and $H^7$, respectively, and each form is smooth.
By Lemma~\ref{lem:local-transverse}, applying $P_v$ to these forms
gives transverse nearly K\"ahler structures on $(S^7,\mathcal F_v)$.
The descent argument in Section~\ref{sec:descent} applies to this
construction as well.

\section{Transverse structures and orbifold descent}\label{sec:descent}

\begin{proof}[Proof of Theorem~\ref{thm:main}]
Choose $\delta\in(0,1/2)$ so that both constructions apply for
$\|v\|_\infty<\delta$. By Proposition~\ref{prop:exact-NK} in the
first construction, or by Lemma~\ref{direct:lem:smoothness} and
Proposition~\ref{direct:prop:auxiliary-vanishing} in the second,
we obtain a smooth $K$-invariant positive $\SU(3)$-structure
$(\omega_v,\rho_v,\widehat\rho_v)$ on $M$ satisfying
\begin{equation}\label{eq:descent-equations}
 d_v\omega_v=3\rho_v,\qquad d_v\widehat\rho_v=-2\omega_v^2.
\end{equation}
Following Lemma~\ref{lem:local-transverse},
the triple $(P_v\omega_v,P_v\rho_v,P_v\widehat\rho_v)$ defines a
transverse nearly K\"ahler structure on $(S^7,\mathcal F_v)$.
By Lemma~\ref{lem:transport}, the transverse forms are invariant
under the Hopf circle and $K$, which together generate the three-torus
\begin{equation}\label{eq:balanced-torus}
 \widetilde T=\{\operatorname{diag}(u_1,u_2,u_3,u_4):
 u_j\in S^1,\ u_1u_4=u_2u_3\}.
\end{equation}
At $v=0$, both constructions give the homogeneous structure on
$\CP^3$, and $P_0=\pi^*$.
\end{proof}

\begin{proof}[Proof of Theorem~\ref{thm:near}]
Suppose $a+d=b+c$ and take $\mu$ and $v$ as in
\eqref{intro:eq:parameters}. Then $\|v\|_\infty=(d-a)/(d+a)<\delta$
and $\mu H_v$ generates $S^1_w$. Thus the leaves of $\mathcal F_v$
are precisely the orbits of the locally free circle action on $S^7$.

On a slice $D_p$ through $p$, the natural map
$TD_p\to Q_v|_{D_p}$ is an isomorphism. The transverse forms
therefore restrict to a nearly K\"ahler structure on $D_p$
invariant under the finite stabilizer $\Gamma_p$. Since the forms
are horizontal and circle-invariant, their restrictions agree
under changes of slices and define a smooth nearly K\"ahler
structure on $X_w$.

Since $a+d=b+c$, we have $S^1_w\subset\widetilde T$.
The homomorphism $\widetilde T\to S^1$ given by
$\operatorname{diag}(u_1,u_2,u_3,u_4)\mapsto u_1u_4$ has kernel
$K$ and restricts to $e^{it}\mapsto e^{i(a+d)t}$ on $S^1_w$.
Hence $\widetilde T=K S^1_w$, and the descended structure is
preserved by the two-torus
\[
 \widetilde T/S^1_w\cong K/(K\cap S^1_w).
\]
The action is effective, since any element of $\widetilde T$
fixing $[z]\in X_w$ with all $z_j\ne0$ belongs to $S^1_w$.

Conversely, a nearly K\"ahler structure on $X_w$ induces a smooth
$\SU(3)$-structure. By Theorem~\ref{spin:thm:classification},
proved in Section~\ref{sec:global}, either $a+d=b+c$ or $d=a+b+c$.
The latter implies $d\ge3a$, hence $(d-a)/(d+a)\ge1/2$,
contrary to the hypothesis.
\end{proof}

\begin{proof}[Proof of Corollary~\ref{cor:paired-near}]
Choose $0<\delta_0\le\delta$ so that
Lemma~\ref{sup:sp2-equivariance} applies for $\|v\|_\infty<\delta_0$.
Put $t=(a-b)/(a+b)$ and $v=(t,t)$. Since
$|t|\le |a/b-1|<\delta_0$ and $\tfrac{a+b}{2}H_v$ generates
$S^1_{(a,a,b,b)}$, the preceding descent gives a nearly K\"ahler
structure on $\PP(a,a,b,b)$.

For $U\in\SU(2)$, the matrix $h=\operatorname{diag}(U,U)$
preserves $dz_1\wedge dz_4-dz_2\wedge dz_3$, so $h\in\Sp(2)$.
It commutes with $A_v=it\operatorname{diag}(1,1,-1,-1)$.
Thus Lemma~\ref{sup:sp2-equivariance} with $v'=v$ gives
$h^*(\omega_v,\rho_v,\widehat\rho_v)=(\omega_v,\rho_v,\widehat\rho_v)$.
Since $h$ preserves the Hopf connection and commutes with $H_v$,
\eqref{eq:P} shows that $h$ preserves the transverse forms and
hence the descended structure. Invariance under rotation of the
first summand follows from
$\operatorname{diag}(e^{is},e^{is},1,1)\in\widetilde T$.
\end{proof}
\section{Global classification of orbifold
  \texorpdfstring{$\SU(3)$}{SU(3)} structures}\label{sec:global}

We now prove Theorem~\ref{thm:global-summary}.

\begin{theorem}\label{spin:thm:classification}
Let $0<a\le b\le c\le d$ be integers with $\gcd(a,b,c,d)=1$.
The orbifold $X=\PP(a,b,c,d)$ admits a smooth $\SU(3)$-structure,
with no prescribed orientation, if and only if
\begin{equation}\label{spin:eq:dichotomy}
 a+d=b+c\qquad\text{or}\qquad d=a+b+c.
\end{equation}
In particular, any nearly K\"ahler structure on $X$ satisfying
\eqref{eq:nk} requires one of these two relations.
\end{theorem}

\begin{proof}
Since $\SU(3)$ is the stabilizer of a unit spinor in $\Spin(6)$,
an $\SU(3)$-structure on $X$ determines a unit spinor field.
The restriction on the weights comes from the requirement that
$\mu_d$ fix its value at $[0:0:0:1]$.

To compute the action on spinors in terms of all four weights,
we add the radial and orbit directions to $TX$.
Put $W=\operatorname{diag}(a,b,c,d)$ and $g_t=e^{itW}$.
On $S^7\subset\C^4$ these directions give the equivariant
orthonormal frame $n(z)=z$, $u(z)=iWz/|Wz|$.
Its orthogonal complement $F$ is the horizontal space of
$S^7\to X$. Thus
\begin{equation}\label{spin:eq:stable}
 E=(S^7\times\R^8)/S^1\cong TX\oplus\underline{\R}^{\,2},
 \qquad e^{it}\cdot(z,v)=(g_tz,g_tv).
\end{equation}
We  use the quotient metric on $TX$ and  use the
orientation induced by $(n,u)$.

The real half-spin spaces $\Sigma^\pm$ in dimension eight are the
two eight-dimensional eigenspaces of the volume element acting on
spinors. Under the subgroup $\Spin(F)$ fixing $(n,u)$, each is a
copy of the real spinor space of $F$.

Indeed, let $\gamma$ denote Clifford multiplication in $\R^8$.
For $x\in F$, the product $\gamma_F(x)=\gamma(n)\gamma(x)$
preserves each half, since both factors anticommute with the
volume element.
As $n$ is a unit vector orthogonal to $F$,
\[
 \gamma_F(x)\gamma_F(y)
 =\gamma(n)\gamma(x)\gamma(n)\gamma(y)
 =\gamma(x)\gamma(y),\qquad x,y\in F.
\]
Thus $\gamma_F$ defines Clifford multiplication on $F$ and induces
the restriction of the $\Spin(8)$-action to $\Spin(F)$.

The real spinor space of $F$ carries a complex structure for which
$\Spin(F)\cong\SU(4)$ acts on $\C^4$ in the standard way
\cite[Section~2]{ACFH}. Taking a unit spinor $\varphi$ as the first
vector of a unitary basis, we see that its stabilizer consists of
the matrices $\operatorname{diag}(1,A)$ with $A\in\SU(3)$.
The map $x\mapsto\gamma_F(x)\varphi$ identifies $F$ equivariantly
with $(\C\varphi)^\perp$ \cite[eq.~(2.1)]{ACFH}, so this stabilizer
acts on $F$ by the usual $\SU(3)$-action on $\C^3$.

An $\SU(3)$-structure on $TX$ now gives a spin structure on $E$
and a unit half-spinor field. Indeed, the inclusion
$\SU(3)\subset\mathrm{SO}(6)$ lifts to $\Spin(6)$ since $\SU(3)$
is simply connected. The lifted transition functions fix
the same unit spinor in the model space. Hence the constant spinor
in each adapted frame gives a global unit spinor field on $TX$.
Using $(n,u)$ to extend the spin structure to $E$, we obtain a
unit half-spinor field by the identification above.
Conversely, given a spin structure on $E$, fixing the last two
vectors of an orthonormal frame to be $(n,u)$ reduces the spin
frame bundle to $\Spin(6)$. A unit half-spinor field then reduces
it further to $\SU(3)$ on $TX$.

For $t\in\R$, let $\widetilde g_t$ be the lift of $g_t$ to
$\Spin(8)$ with $\widetilde g_0=1$. A rotation through $2\pi$ in a
single coordinate plane lifts from $1$ to $-1$, so
$\widetilde g_{2\pi}=(-1)^{a+b+c+d}$. On the complexifications
of $\Sigma^+$ and $\Sigma^-$, the eigenvalues of $\widetilde g_t$
are $e^{i\lambda t}$, with weights
\begin{equation}\label{spin:eq:weights}
 \lambda=\tfrac12(\varepsilon_1a+\varepsilon_2b+
                    \varepsilon_3c+\varepsilon_4d),
 \qquad \varepsilon_j\in\{1,-1\},
\end{equation}
where the number of minus signs is even for $\Sigma^+$ and odd for
$\Sigma^-$ \cite[(5.5)--(5.6)]{MW}.

Suppose $X$ admits an $\SU(3)$-structure. Pull the induced spin
structure on $E$ back to $S^7$. Since $H^1(S^7;\Z_2)=0$, the
trivial bundle $S^7\times\R^8$ has a unique spin structure up to
isomorphism. We may therefore identify its spin frame bundle
with $S^7\times\Spin(8)$. A frame $(z,A)$ moves along the path
$t\mapsto(g_tz,g_tA)$. By uniqueness of path lifting, the spin
frame $(z,p)$ over $(z,A)$ moves along
$t\mapsto(g_tz,\widetilde g_t p)$.
Hence the unit half-spinor field pulls back to a map
$\sigma:S^7\to\Sigma^\pm$ satisfying
\[
 \sigma(g_tz)=\widetilde g_t\sigma(z).
\]

At $z=(0,0,0,1)$ the stabilizer $\mu_d$ is generated by
$e^{2\pi i/d}$. Equivariance gives
$\widetilde g_{2\pi/d}\sigma(z)=\sigma(z)$. Since $\sigma(z)\ne0$,
some weight $\lambda$ in \eqref{spin:eq:weights} must satisfy
$e^{2\pi i\lambda/d}=1$, or equivalently $\lambda\in d\Z$.
Substituting for $\lambda$ and using $\varepsilon_4d\equiv d\pmod{2d}$
gives
\begin{equation}\label{spin:eq:fixed}
 \varepsilon_1a+\varepsilon_2b+\varepsilon_3c
 \equiv d\pmod{2d}.
\end{equation}

If $a=d$, all four weights coincide and $a+d=b+c$.
Otherwise $a+b+c<3d$, so the signed sum in
\eqref{spin:eq:fixed} is either $d$ or $-d$. Reversing all three
signs if necessary, write $d=\pm a\pm b\pm c$.
Since $a+b-c\le a<d$, the sign of $c$ is positive.
Thus $d-c=\pm a\pm b\ge0$. As $a\le b$, the only possibilities
are $d-c=b-a$ and $d-c=b+a$, giving \eqref{spin:eq:dichotomy}.

Conversely, either relation in \eqref{spin:eq:dichotomy} makes
$a+b+c+d$ even. Thus $\widetilde g_{2\pi}=1$, and the lifted
action on $S^7\times\Spin(8)$ defines a spin structure on $E$.
To construct a section, we look for a spinor fixed by the entire
circle. In each case we have a zero weight in
\eqref{spin:eq:weights}, since
\[
 a+d=b+c\ \Longrightarrow\ \tfrac12(a-b-c+d)=0,\qquad
 d=a+b+c\ \Longrightarrow\ \tfrac12(a+b+c-d)=0.
\]
The real and imaginary parts of a nonzero vector of weight zero
are both fixed, and at least one is nonzero. Normalizing it gives
a real unit spinor $\sigma_0$ fixed by the entire circle.

The constant map $\sigma(z)=\sigma_0$ satisfies
$\sigma(g_tz)=\widetilde g_t\sigma(z)$ and hence descends to a
smooth unit half-spinor field on $E$. Together with $(n,u)$ it
defines the required $\SU(3)$-structure on $X$.
\end{proof}

\section{Orbifold topology and parallel transport}\label{sup:topology}

Let
\[
 X_w=\PP(w_1,w_2,w_3,w_4),
\]
where the weights are positive integers with greatest common divisor one.
We denote its underlying topological space by $|X_w|$ and its regular
locus by $(X_w)_{\mathrm{reg}}$. All orbifolds below are effective and
have no boundary. For $w=(1,1,1,1)$ we have $X_w=\CP^3$.

Suppose that $X_w$ carries a nearly K\"ahler structure
$(\omega,\rho,\widehat\rho)$ satisfying \eqref{eq:nk}, with induced
metric $g$. On the punctured cone
$C(X_w)=(0,\infty)\times X_w$ with metric $g_C=dr^2+r^2g$, the
associated positive three-form and its Hodge dual are
\begin{equation}\label{sup:eq:cone-forms}
 \varphi=r^2dr\wedge\omega+r^3\rho,\qquad
 *_C\varphi=\tfrac12r^4\omega^2-r^3dr\wedge\widehat\rho.
\end{equation}
For an adapted orthonormal coframe $(e^1,\ldots,e^6)$ as in
\eqref{eq:standard-forms}, the coframe $(dr,re^1,\ldots,re^6)$
identifies $\varphi$ and $*_C\varphi$ with the standard $G_2$ forms.
Equations~\eqref{eq:nk} and algebraic compatibility give
\begin{align*}
 d\varphi&=r^2dr\wedge(3\rho-d\omega)+r^3d\rho=0,\\
 d(*_C\varphi)&=r^3dr\wedge(2\omega^2+d\widehat\rho)=0,
\end{align*}
so $\varphi$ is parallel and $g_C$ is Ricci-flat
\cite[Proposition~2.4]{sup:Joyce}. The local isotropy groups preserve
$\omega$ and $\rho$ and fix the radial coordinate, so they preserve
$\varphi$ by \eqref{sup:eq:cone-forms}. Thus the orbifold holonomy
group (Definition~\ref{sup:holonomy-definition}) satisfies
$\operatorname{Hol}_{\mathrm{orb}}(g_C)\subset G_2$.

\subsection{Fundamental groups and characteristic classes}
For a quotient orbifold $X=[N/G]$ (with a compact Lie group $G$ acting
smoothly and locally freely on $N$), its classifying space is the
Borel construction $BX:=EG\times_GN=(EG\times N)/{\sim}$, where
$(e,n)\sim(eg,g^{-1}\cdot n)$ for $g\in G$ and $EG$ is a contractible
space with a free right $G$-action; for $X_w=[S^7/S^1_w]$ we take
$ES^1=S^\infty=\bigcup_{r\ge0}S^{2r+1}$. We set
\[
 \pi_1^{\mathrm{orb}}(X):=\pi_1(BX),
 \qquad
 H^*_{\mathrm{orb}}(X;A):=H^*(BX;A)
\]
for any abelian coefficient group $A$, and distinguish
$\pi_1^{\mathrm{orb}}(X)$ from $\pi_1(|X|)$ and
$\pi_1(X_{\mathrm{reg}})$; see \cite[Sections~4--5]{sup:Moerdijk}.

\begin{citedproposition}[{Davis \cite[Remark~1.23]{sup:Davis}}]
Let $Q$ be a connected orbifold. Removing all strata of real
codimension greater than two leaves the orbifold fundamental group
unchanged. In particular, if every singular stratum has codimension
at least three, inclusion induces an isomorphism
$\pi_1(Q_{\mathrm{reg}})\cong\pi_1^{\mathrm{orb}}(Q)$.
\end{citedproposition}

\begin{lemma}\label{sup:fundamental-groups}
For every primitive positive integral four-tuple $w$,
\begin{equation}\label{sup:eq:fundamental-groups}
 \pi_1^{\mathrm{orb}}(X_w)=0,\qquad \pi_1(|X_w|)=0.
\end{equation}
If a point has nonzero coordinates precisely in the nonempty set
$I\subset\{1,2,3,4\}$, its local isotropy group is
\[
 \mu_{m_I},\qquad m_I=\gcd\{w_i:i\in I\}.
\]
At the $j$th coordinate point, $I=\{j\}$ and $\mu_{w_j}$ acts
faithfully in the affine chart by
\begin{equation}\label{sup:eq:local-isotropy}
 (u_i)_{i\ne j}\longmapsto(\zeta^{w_i}u_i)_{i\ne j},
 \qquad \zeta^{w_j}=1.
\end{equation}

If the ordered weights $a\le b\le c\le d$ satisfy $a+d=b+c$ or
$d=a+b+c$, then the greatest common divisor of any three weights is one.
The singular strata consequently have real codimension at least four,
and
\begin{equation}\label{sup:eq:regular-fundamental-group}
 \pi_1((X_w)_{\mathrm{reg}})=0.
\end{equation}
By Theorem~\ref{spin:thm:classification}, one of the two weight
relations holds whenever $X_w$ admits a smooth orbifold
$\SU(3)$-structure.
\end{lemma}
\begin{proof}
The homotopy exact sequence of
\begin{equation}\label{sup:eq:borel-fibration}
 S^7\longrightarrow ES^1\times_{S^1}S^7\longrightarrow BS^1=\CP^\infty
\end{equation}
gives $\pi_1^{\mathrm{orb}}(X_w)=0$, since $S^7$ and $BS^1$ are simply
connected.

The underlying space of every weighted projective space is simply
connected by \cite[Remark~2.2]{sup:BFNR}.

If $z\in S^7$ has nonzero coordinates precisely in $I$, its stabilizer
is
\[
 \operatorname{Stab}_{S^1_w}(z)
 =\{\lambda\in S^1:\lambda^{w_i}=1\text{ for every }i\in I\}
 =\mu_{m_I}.
\]
An element acting trivially in the $j$th affine chart satisfies
$\lambda^{w_j}=1$ and $\lambda^{w_i}=1$ for $i\ne j$, so primitivity
$\gcd(w_1,w_2,w_3,w_4)=1$ forces $\lambda=1$. Thus the chart action is
faithful, and the same calculation determines the local isotropy group
along every coordinate stratum.

Under either weight relation, any common divisor of three weights
also divides the fourth, hence is one. Thus a singular point has at
most two nonzero coordinates. In each affine chart the singular set
is a finite union of coordinate subspaces of real codimension at least
four. The preceding proposition now gives
$\pi_1((X_w)_{\mathrm{reg}})\cong\pi_1^{\mathrm{orb}}(X_w)=0$.
\end{proof}

\begin{citedproposition}[{Mann \cite[Proposition~3.12 and Lemma~3.21]{sup:Mann}}]
Let $Y=\PP(q_0,\ldots,q_n)$ have primitive positive integral weights
and its standard complex structure. The orbifold Euler sequence
\[
 0\longrightarrow\underline{\C}\longrightarrow
 \bigoplus_{i=0}^n\mathcal O(q_i)\longrightarrow TY\longrightarrow0
\]
is exact. For $u_Y=c_1^{\mathrm{orb}}(\mathcal O(1))$ one has
$\int_Y u_Y^n=(q_0\cdots q_n)^{-1}$ with the complex orientation.
\end{citedproposition}

\begin{lemma}\label{sup:characteristic-classes}
Let $I$ be the standard integrable complex structure and put
$u=c_1^{\mathrm{orb}}(\mathcal O(1))$. In degrees at most six,
\[
 H^*_{\mathrm{orb}}(X_w;\Z)=\Z[u],\qquad |u|=2.
\]
Thus the even degrees are generated by $1,u,u^2,u^3$, the odd
degrees vanish, and $u^3$ has infinite order.

Write
\[
 \sigma_1=\sum_iw_i,\qquad \sigma_2=\sum_{i<j}w_iw_j,\qquad
 \sigma_3=\sum_{i<j<k}w_iw_jw_k,\qquad \sigma_4=w_1w_2w_3w_4.
\]
Then, with $e_I(TX_w)$ denoting the orbifold Euler class for the
$I$-orientation,
\begin{align}
 c_1^{\mathrm{orb}}(TX_w,I)&=\sigma_1u,&
 c_2^{\mathrm{orb}}(TX_w,I)&=\sigma_2u^2,
 \label{sup:eq:chern}\\
 p_1(TX_w)&=\left(\sum_iw_i^2\right)u^2,&
 e_I(TX_w)&=\sigma_3u^3.\label{sup:eq:pontryagin-euler}
\end{align}
With the $I$-orientation,
\begin{equation}\label{sup:eq:integration}
 \int_{X_w}u^3=\frac1{\sigma_4},\qquad
 \chi_{\mathrm{ES}}(X_w)=\sum_{i=1}^4\frac1{w_i},\qquad
 H^2(|X_w|;\R)\cong\R.
\end{equation}
Here $\chi_{\mathrm{ES}}$ is the Euler--Satake characteristic, and the
ordinary Euler characteristic of $|X_w|$ is $4$.
\end{lemma}
\begin{proof}
The integral Serre spectral sequence of \eqref{sup:eq:borel-fibration}
has only fiber rows $0$ and $7$, so its first possible nonzero
differential is $d_8$ and pullback from $BS^1$ is a ring isomorphism
through degree six. The class $u$ is the pullback of the generator
corresponding to the weight-one character of $S^1$.

By Mann's Euler sequence,
$c^{\mathrm{orb}}(TX_w,I)=\prod_{i=1}^4(1+w_i u)$.
Expanding the product and using $p_1=c_1^2-2c_2$ and $e_I=c_3$
gives \eqref{sup:eq:chern}--\eqref{sup:eq:pontryagin-euler}.
Mann's integral formula gives $\int_{X_w}u^3=1/\sigma_4$.
Thus Satake's Gauss--Bonnet theorem \cite[Theorem~2]{sup:Satake} yields
\[
 \chi_{\mathrm{ES}}(X_w)
 =\int_{X_w}e_I(TX_w)
 =\frac{\sigma_3}{\sigma_4}
 =\sum_{i=1}^4\frac1{w_i}.
\]

We now compute the ordinary Euler characteristic of $|X_w|$.
By \cite[Section~4.4]{sup:Moerdijk}, the natural projection
$BX_w\to |X_w|$ induces an isomorphism on rational cohomology
and hence also on real cohomology. Thus
\[
 H^k(|X_w|;\R)\cong H^k_{\mathrm{orb}}(X_w;\R).
\]
By the computation at the beginning of the proof,
\[
 b_0=b_2=b_4=b_6=1,\qquad b_1=b_3=b_5=0.
\]
Since $|X_w|$ admits a triangulation of dimension six,
all higher Betti numbers vanish. In particular,
$H^2(|X_w|;\R)\cong\R$ and $\chi(|X_w|)=4$.
\end{proof}

\subsection{Orbifold holonomy}
Write the orbifold charts of a smooth orbifold $X$ as
$\pi_i:\widetilde U_i\to U_i=\widetilde U_i/\Gamma_i\subset|X|$, where
each $\Gamma_i$ is a finite group. An orbifold path consists of
smooth local curves $\widetilde\gamma_i:[0,1]\to\widetilde U_i$
($i=1,\ldots,r$) together with changes of charts $\theta_i$ near the
consecutive endpoints satisfying $\pi_{i+1}\circ\theta_i=\pi_i$ and
$\theta_i(\widetilde\gamma_i(1))=\widetilde\gamma_{i+1}(0)$. In
particular, a nonidentity element $\gamma$ of the local isotropy group
$\Gamma_{i,p}=\{\gamma\in\Gamma_i:\gamma p=p\}$ may join two constant
curves at $p\in\widetilde U_i$. The resulting orbifold loop projects
to a constant loop in $|X|$.

An orbifold vector bundle $E\to X$ with connection $D$ is given over
each $\widetilde U_i$ by a $\Gamma_i$-equivariant bundle
$\widetilde E_i\to\widetilde U_i$ and a $\Gamma_i$-invariant
connection $D_i$, with connection-preserving bundle isomorphisms
$\Theta_i:(\widetilde E_i)_{\widetilde\gamma_i(1)}\to
(\widetilde E_{i+1})_{\widetilde\gamma_{i+1}(0)}$ covering $\theta_i$.
If $T_i:(\widetilde E_i)_{\widetilde\gamma_i(0)}\to
(\widetilde E_i)_{\widetilde\gamma_i(1)}$ is ordinary parallel
transport along $\widetilde\gamma_i$ for $D_i$, then parallel
transport along the orbifold path is the composition
\[
 T_r\circ\Theta_{r-1}\circ T_{r-1}\circ\cdots\circ\Theta_1\circ T_1.
\]
Since the changes of charts preserve the connection, parallel
transport is independent of the choice of subdivision and
compatible local lifts.

For the orbifold loop described above, both local curves are
constant, so $T_1=T_2=\Id$. Thus parallel transport around
this loop is precisely the action of $\gamma$ on
$(\widetilde E_i)_p$, which may be nontrivial even though
the projected loop in $|X|$ is constant.

\begin{definition}\label{sup:holonomy-definition}
At a regular base point $x$, the orbifold holonomy group
$\operatorname{Hol}_{\mathrm{orb},x}(D)$ consists of parallel
transports around piecewise smooth orbifold loops based at $x$.
Restricted orbifold holonomy $\operatorname{Hol}_{\mathrm{orb},x}^0(D)$
uses loops null-homotopic in $BX$. Parallel transport along a path
from $x$ to another regular point $y$ conjugates both holonomy groups
at $x$ to the corresponding groups at $y$. Changing the basis of
$E_x$ conjugates their matrix representations.
\end{definition}

\begin{lemma}\label{sup:analyticity}
Every nearly K\"ahler orbifold satisfying \eqref{eq:nk} has compatible
real-analytic charts in which $g,J,\omega,\rho,\widehat\rho$ are real
analytic.
\end{lemma}
\begin{proof}
Each lifted metric is Einstein, hence real analytic in harmonic
coordinates by \cite[Theorem~5.2]{sup:DeTurckKazdan}. Local isotropy
elements and changes of coordinates are isometries; in small normal
balls any isometry $f$ takes the form
$\exp_{f(p)}\circ df_p\circ\exp_p^{-1}$ with real-analytic exponential
maps, so these charts form a real-analytic orbifold atlas.

Consequently the cone metric $g_C$ is real analytic for $r>0$, and its
three-form $\varphi=r^2dr\wedge\omega+r^3\rho$, being a smooth parallel
section for a real-analytic connection, is real analytic as well.
For the inclusion $j(x)=(1,x)$, we have
$\omega=j^*(\iota_{\partial_r}\varphi)$ and $\rho=j^*\varphi$.
Thus $\omega$ and $\rho$ are real analytic, as are $J$ and
$\widehat\rho$ by algebraic dependence on $\omega$, $\rho$, and $g$.
\end{proof}

\subsection{Cone holonomy}\label{sup:sec:cone-holonomy}

To prove that the cone has $G_2$ holonomy, we first rule out
nonzero parallel vector fields. The radial component of such a field
would give a nonconstant function $f$ on the link satisfying
$\nabla^2 f=-fg$. The next lemma shows why this is impossible on
$X_w$, where $H^2(|X_w|;\R)\cong\R$ by \eqref{sup:eq:integration}.

\begin{citedtheorem}[{Weak Morse inequalities \cite[Theorem~7.11]{sup:Hepworth}}]
Let $f$ be a Morse function on a compact orbifold $X$ without boundary.
For each $k$, the Betti number $b_k(|X|)$ is at most the number of
critical points of $f$ of index $k$.
\end{citedtheorem}

\begin{lemma}\label{sup:hessian-obstruction}
Let $(X,g)$ be a compact connected effective Riemannian orbifold of
dimension $n\ge3$, without boundary. If a nonconstant smooth function
$f:X\to\R$ satisfies $\nabla^2f=-fg$, then $H^2(|X|;\R)=0$.
\end{lemma}
\begin{proof}
In each orbifold chart we have
\[
 d(|df|^2+f^2)
 =2\nabla^2f(\nabla f,\cdot)+2f\,df=0.
\]
Since $X$ is connected and $f$ is nonconstant, $|df|^2+f^2$
is a positive constant. Rescaling $f$, we may assume that
$|df|^2+f^2=1$.

At any critical point $p$ we have $f(p)=\pm1$, so
$\nabla^2f(p)=-f(p)g_p$ is positive definite if $f(p)=-1$
and negative definite if $f(p)=1$. Thus $f$ is a Morse function
whose critical points have index $0$ or $n$.

Since $n\ge3$, there are no critical points of index two.
The weak Morse inequalities give $H^2(|X|;\R)=0$.
\end{proof}

\begin{lemma}\label{sup:no-parallel-vector}
For any Riemannian orbifold metric $g$ on $X_w$, every parallel
orbifold vector field on the punctured metric cone $C(X_w)$ vanishes.
\end{lemma}
\begin{proof}
For vector fields $X,Y$ on $X_w$ extended independently of $r$,
the cone connection is given by
\[
 \nabla^{g_C}_{\partial_r}\partial_r=0,\qquad
 \nabla^{g_C}_{\partial_r}X=\nabla^{g_C}_X\partial_r=r^{-1}X,\qquad
 \nabla^{g_C}_XY=\nabla^g_XY-rg(X,Y)\partial_r.
\]
Let $V$ be a parallel vector field on the cone. The equation
$\nabla^{g_C}_{\partial_r}V=0$ gives $V=f\partial_r+r^{-1}Y$ with
$f$ and $Y$ independent of $r$. The equations $\nabla^{g_C}_XV=0$ give
$X(f)=g(X,Y)$ and $\nabla_X^gY=-fX$, so $Y=\nabla f$ and
$\nabla^2f=-fg$. If $f$ is constant, this forces $f=Y=0$, whereas a
nonconstant $f$ contradicts Lemmas~\ref{sup:hessian-obstruction} and
\ref{sup:characteristic-classes}.
\end{proof}

\begin{citedtheorem}[{Di Scala--Manno \cite[Theorem~1]{sup:DiScalaManno}}]
Let $E$ be a vector bundle with a linear connection over a connected
manifold $N$. If $U\subset N$ is open and $N\setminus U$ is contained
in a smooth submanifold of codimension at least two, every parallel
section of $E$ over $U$ extends to a parallel section over $N$.
\end{citedtheorem}

\begin{lemma}\label{sup:parallel-removal}
Let $E$ be a smooth vector bundle with a smooth metric connection on
a coordinate ball $B$, and let $S\subset B$ be a finite union of closed
embedded smooth submanifolds of real codimension at least four.
Every bounded smooth parallel section $s$ on $B\setminus S$ extends
uniquely to a smooth parallel section on $B$. If a finite group acts
on $E$ by bundle automorphisms preserving $S$ in the base and $s$ is
equivariant, then its extension is equivariant.
\end{lemma}
\begin{proof}
Write $S=S_1\cup\cdots\cup S_m$ and put
$B_j=B\setminus\bigcup_{i>j}S_i$ for $0\le j\le m$.
Since $B_{j-1}=B_j\setminus(S_j\cap B_j)$, the theorem of
Di Scala--Manno extends $s$ successively from $B_0=B\setminus S$
to $B_m=B$, working on each connected component of $B_j$.
The extension is unique by density of $B\setminus S$, so it preserves
equivariance and agrees with the extensions in overlapping charts.
\end{proof}

\begin{citedtheorem}[{Bryant--Salamon \cite[Theorem~2]{sup:BryantSalamon}, as stated in
\cite[Remark~6.2(ii)]{sup:Karigiannis}}]
Let $(N,g)$ be a connected, simply connected Riemannian seven-manifold
with $\operatorname{Hol}(g)\subseteq G_2$. Then
$\operatorname{Hol}(g)=G_2$ if and only if $N$ admits no nonzero
parallel one-form.
\end{citedtheorem}

\begin{citedtheorem}[{Ozeki \cite[Theorems~5--6]{sup:Ozeki}}]
On a connected real-analytic Riemannian manifold, the restricted
holonomy algebra at $p$ is generated by the curvature endomorphisms
and all their iterated covariant derivatives at $p$.
\end{citedtheorem}

\begin{theorem}\label{sup:cone-holonomy}
Suppose that $(X_w,g)$ carries a nearly K\"ahler structure satisfying
\eqref{eq:nk}, and write
$C(X_w)_{\mathrm{reg}}=(0,\infty)\times(X_w)_{\mathrm{reg}}$ for the
regular locus of its punctured cone. Then
\[
 \operatorname{Hol}(g_C|_{C(X_w)_{\mathrm{reg}}})
 =\operatorname{Hol}_{\mathrm{orb}}(g_C)=G_2.
\]
Moreover, for every nonempty connected open subset
$U\subset C(X_w)_{\mathrm{reg}}$,
$\operatorname{Hol}^0(g_C|_U)=G_2$.
\end{theorem}
\begin{proof}
Set $N^\circ=C(X_w)_{\mathrm{reg}}=(0,\infty)\times(X_w)_{\mathrm{reg}}$.
Because $X_w$ carries an $\SU(3)$-structure,
Lemma~\ref{sup:fundamental-groups} implies that $N^\circ$ is simply
connected and that the singular strata of $C(X_w)$ have real
codimension at least four. In each chart the singular locus lifts to
a finite union of coordinate subspaces.

A parallel vector field on $N^\circ$ has constant length. Its lifts
therefore extend by Lemma~\ref{sup:parallel-removal} to a parallel
orbifold vector field on $C(X_w)$, which vanishes by
Lemma~\ref{sup:no-parallel-vector}. By metric duality, $N^\circ$ has
no nonzero parallel one-form.

The parallel three-form $\varphi$ reduces the holonomy to a subgroup
of $G_2$. The Bryant--Salamon criterion therefore gives
\[
 G_2=\operatorname{Hol}(g_C|_{N^\circ})
 \subseteq\operatorname{Hol}_{\mathrm{orb}}(g_C)\subseteq G_2.
\]

By Lemma~\ref{sup:analyticity}, $g_C$ is real analytic on $N^\circ$.
Restriction to $U$ leaves the curvature and all its covariant
derivatives at $p\in U$ unchanged. Ozeki's theorem therefore gives
the same restricted holonomy algebra on $U$ and $N^\circ$.
Since $N^\circ$ is simply connected, this algebra is
$\mathfrak g_2$, and hence $\operatorname{Hol}^0(g_C|_U)=G_2$.
\end{proof}

For coprime $p,q>1$ with $|p/q-1|<\delta_0$, consider the nearly
K\"ahler structure on $Y_{p,q}=\PP(p,p,q,q)$ given by
Corollary~\ref{cor:paired-near}. The two singular strata $C(L_p)$
and $C(L_q)$ of $C(Y_{p,q})$ described in
Section~\ref{intro:sec:motivation} are associative.
For $m\in\{p,q\}$, the tangent plane to $L_m$ in a local chart
is the fixed subspace of $\mu_m$ by \eqref{sup:eq:local-isotropy}.
Since $\mu_m$ preserves $J$, this plane is $J$-invariant.
With the orientation induced by $J$ on $L_m$, \eqref{sup:eq:cone-forms}
gives
\[
 \varphi|_{C(L_m)}
 =r^2dr\wedge\omega|_{L_m}
 =r^2dr\wedge\vol_{L_m}
 =\vol_{C(L_m)}.
\]

\begin{lemma}\label{sup:metric-uniqueness}
For a fixed metric and orientation on $X_w$, there is at most
one nearly K\"ahler $\SU(3)$-structure satisfying \eqref{eq:nk}.
If such a structure exists, every orientation-preserving orbifold
isometry preserves $\omega$, $\rho$, and $\widehat\rho$.
\end{lemma}
\begin{proof}
Two such structures determine parallel positive three-forms
$\varphi,\varphi'$ for the same cone metric $g_C$, whose holonomy is
$G_2$ by Theorem~\ref{sup:cone-holonomy}. Because the $G_2$-module
decomposition
\[
 \Lambda^3(\R^7)^*=\Lambda^3_1\oplus\Lambda^3_7\oplus\Lambda^3_{27},
 \qquad\Lambda^3_1=\R\varphi,
\]
has a unique trivial summand \cite[Section~2.6]{sup:Bryant}, we have
$\varphi'=c\varphi$ for a constant $c\in\R$ (on all orbifold charts by
continuity). The metric induced by $c\varphi$ is $|c|^{2/3}g_C$, so
$c=\pm1$; since the two signs induce opposite orientations, the fixed
orientation on the link forces $c=1$. Comparing radial and tangential
components in \eqref{sup:eq:cone-forms} gives $\omega'=\omega$ and
$\rho'=\rho$, hence $\widehat\rho'=\widehat\rho$ by Hitchin duality.

Pullback by an orientation-preserving isometry produces a nearly
K\"ahler structure satisfying \eqref{eq:nk} with the same metric and
orientation, so uniqueness gives the final assertion.
\end{proof}

\section{The twistor obstruction}\label{sec:twistor}
Let $w=(a,b,c,d)$ be a primitive quadruple of positive integers and
write $X_w=\PP(a,b,c,d)$. The twistor space of an oriented effective
Riemannian four-orbifold without boundary is the sphere bundle of
orthogonal complex structures inducing the given orientation on the
tangent spaces. We use integral cohomology of the orbifold classifying
space.

\begin{theorem}\label{tw:thm:main}\label{sup:no-twistor}
The orbifold $X_w$ is orbifold-diffeomorphic to a Riemannian twistor
space if and only if
\[
 a=b=c=d=1.
\]
In particular, no nontrivially weighted projective three-orbifold is the
twistor space of a positive self-dual Einstein four-orbifold.
\end{theorem}

\subsection{The tangent bundle of the twistor space}

\begin{definition}\label{sup:ordinary-twistor}
Let $(B,h)$ be an oriented Riemannian four-manifold. Its (positive) twistor
space is
\[
 Z^+(B)=\{(x,L):L^2=-\Id,\ L^*h=h,\
 L\text{ induces the chosen orientation of }T_xB\}.
\]
Each fiber is $\mathrm{SO}(4)/\mathrm{U}(2)\cong S^2\cong\CP^1$.
Equivalently, $L$ corresponds to the self-dual form $h(L\cdot,\cdot)$
of norm $\sqrt2$, so $Z^+(B)$ is the radius-$\sqrt2$ sphere bundle in
$\Lambda^+T^*B$.

The Levi--Civita connection splits $TZ^+(B)=\mathcal H\oplus\mathcal V$.
At a point $(x,L)\in Z^+(B)$, the canonical almost complex
structure $J_+$ acts on $\mathcal H_{(x,L)}\cong T_xB$ as $L$,
and on $\mathcal V_{(x,L)}$ as the standard complex structure
of the fiber $\CP^1$. Thus $\mathcal H$ has complex rank two
and $\mathcal V$ is a complex line.
With these orientations, the almost complex structure $J_+$
is integrable if and only if the metric $h$ is anti-self-dual,
that is, its self-dual Weyl curvature tensor satisfies $W^+(h)=0$; see
\cite[Section~1]{sup:LeBrun} and \cite{sup:AHS}.
Reversing the orientation of $B$ gives the negative twistor space.
\end{definition}

\begin{definition}\label{sup:twistor-orbifold}
Let $B$ be an oriented effective Riemannian four-orbifold.
For each oriented orbifold chart $(\widetilde U,\Gamma)$,
construct the positive twistor space $Z^+(\widetilde U)$
of the smooth manifold $\widetilde U$ as above.
Each $\gamma\in\Gamma$ acts by
\[
 \gamma\cdot(x,L)
 =
 \bigl(\gamma x,d\gamma_x\circ L\circ(d\gamma_x)^{-1}\bigr).
\]

Changes of orbifold charts induce maps between their twistor
spaces by the same formula. The quotient orbifolds
$Z^+(\widetilde U)/\Gamma$ therefore glue to define the
\emph{twistor orbifold} $Z^+(B)$.
The horizontal and vertical bundles and $J_+$ are preserved
by the group actions and changes of charts, so they are
well defined on $Z^+(B)$.

The local isotropy group at the point represented by $(x,L)$ is
\[
 \{\gamma\in\Gamma:
   \gamma x=x,\quad d\gamma_x\circ L=L\circ d\gamma_x\}.
\]
If $x$ is a regular point of $B$, its local isotropy group is trivial,
so the fiber over $x$ is an embedded $\CP^1\cong S^2$ lying entirely in
the regular locus of $Z^+(B)$.

We allow orbifold diffeomorphisms $X_w\to Z^+(B)$ of either orientation.
\end{definition}

\begin{citedproposition}[{Hitchin, see \cite[p.~9, proof of Theorem~4.2]{sup:LeBrun}}]
On the positive twistor space of an oriented Riemannian four-manifold,
the complex vertical line $\mathcal V_+=(\mathcal V,J_+)$ is
canonically isomorphic to $\Lambda^2_{\C}\mathcal H$.
This isomorphism is natural under orientation-preserving local isometries.
\end{citedproposition}

\begin{lemma}\label{tw:lem:fiber}
Let $\pi:Z=Z^+(B)\to B$ be the positive twistor orbifold of an oriented
effective Riemannian four-orbifold $(B,h)$. Equipped with the
Eells--Salamon almost complex structure $J_-$ \cite{ES} (acting as $L$
on $\mathcal H$ and as $-J_+$ on $\mathcal V$), the tangent bundle
splits as $(TZ,J_-)=\mathcal H\oplus\mathcal V_-$, where
$\mathcal V_-=(\mathcal V,-J_+|_{\mathcal V})$. There is an isomorphism
$\mathcal V_-\cong\det(\mathcal H)^*$, so $(TZ,J_-)$ admits a smooth
orbifold $\SU(3)$-structure and $c_1^{\mathrm{orb}}(TZ,J_-)=0$.
For each $x\in B_{\mathrm{reg}}$, the fiber $F=\pi^{-1}(x)$ is an
embedded sphere in $Z_{\mathrm{reg}}$. With the orientation induced
on $F$ by $J_+$, we have
\[
 \langle c_1^{\mathrm{orb}}(\mathcal V_-),[F]\rangle=-2.
\]
\end{lemma}
\begin{proof}
The isomorphism above commutes with the local group actions and
changes of orbifold charts. Since $J_-$ reverses the complex structure
on the vertical line, the Hermitian metric gives
\[
 \mathcal V_-=\overline{\mathcal V_+}
 \cong\overline{\det_{\C}\mathcal H}
 \cong(\det_{\C}\mathcal H)^*.
\]
Thus $\det_{\C}(TZ,J_-)=\det_{\C}\mathcal H\otimes\mathcal V_-$
is trivial. A unit section of its dual and the Hermitian metric
define an orbifold $\SU(3)$-structure, and
$c_1^{\mathrm{orb}}(TZ,J_-)=0$.

Let $F=\pi^{-1}(x)$ for $x\in B_{\mathrm{reg}}$, and orient $F$ by
$J_+$. Since $J_-$ reverses the complex structure of $F$, we have
$\mathcal V_-|_F\cong(TF)^*$. Hence
$\langle c_1^{\mathrm{orb}}(\mathcal V_-),[F]\rangle=-\chi(S^2)=-2$.
\end{proof}

\subsection{Integral characteristic classes}

If $X_w$ is a twistor space, write $L$ for the vertical complex
line bundle with the complex structure induced by $J_-$ and put
$c_1^{\mathrm{orb}}(L)=ku$, where $u=c_1^{\mathrm{orb}}(\mathcal O(1))$.
By Lemma~\ref{tw:lem:fiber}, $L$ has degree $-2$ on a regular fiber
oriented by $J_+$, so $k$ divides $2$. Computing the Euler class
from the splitting into vertical and horizontal bundles gives a
cubic equation for $k$. We show that the two conditions are
compatible only when all four weights are one.

\begin{lemma}\label{tw:lem:cubic}
Let $a\le b\le c\le d$ be positive integers, and put
\[
 P=\tfrac12(a^2+b^2+c^2+d^2),\qquad E_3=abc+abd+acd+bcd.
\]
\begin{enumerate}[label=\textup{(\roman*)}]
\item If $w=(a,b,c,d)$ is primitive, $u=c_1^{\mathrm{orb}}(\mathcal O(1))$
as in Lemma~\ref{sup:characteristic-classes}, and $TX_w$ carries an
orbifold almost complex structure with $c_1^{\mathrm{orb}}(TX_w)=0$ and
a splitting $TX_w=L\oplus H$ into complex orbifold bundles of ranks
one and two, respectively, with $c_1^{\mathrm{orb}}(L)=ku$ for
$k\in\Z$, then
\begin{equation}\label{tw:eq:splitting-cubic}
 k(k^2-P)=\pm E_3.
\end{equation}
\item If $a+d=b+c$ or $d=a+b+c$, and $k\in\{-2,-1,1,2\}$ satisfies
\eqref{tw:eq:splitting-cubic}, then $a=b=c=d=1$.
\end{enumerate}
\end{lemma}
\begin{proof}
For \textup{(i)}, Lemma~\ref{sup:characteristic-classes} gives
$p_1(TX_w)=2Pu^2$ and, allowing either orientation, Euler class
$e(TX_w)=\pm E_3u^3$. Since $c_1^{\mathrm{orb}}(TX_w)=0$ and
$p_1=c_1^2-2c_2$, we have $c_2^{\mathrm{orb}}(TX_w)=-Pu^2$. From the
complex splitting $TX_w=L\oplus H$ with $c_1^{\mathrm{orb}}(L)=ku$, we
obtain $c_1^{\mathrm{orb}}(H)=-ku$ and
\[
 -Pu^2=c_2^{\mathrm{orb}}(TX_w)
 =c_2^{\mathrm{orb}}(H)+c_1^{\mathrm{orb}}(L)c_1^{\mathrm{orb}}(H)
 =c_2^{\mathrm{orb}}(H)-k^2u^2,
\]
so $c_2^{\mathrm{orb}}(H)=(k^2-P)u^2$. Hence
$c_3^{\mathrm{orb}}(TX_w)=c_1^{\mathrm{orb}}(L)c_2^{\mathrm{orb}}(H)=k(k^2-P)u^3$.
Comparing with the Euler class $\pm E_3u^3$ and using that $u^3$ has
infinite order (Lemma~\ref{sup:characteristic-classes}) gives
\eqref{tw:eq:splitting-cubic}.

For \textup{(ii)}, either relation on the weights implies
$1\le a\le b\le c\le d\le s_1:=a+b+c$. Regard
\[
 f(d):=E_3-2P=-d^2+(ab+ac+bc)d+abc-(a^2+b^2+c^2)
\]
as a function of $d$ on $[c,s_1]$. Since $f''(d)=-2<0$, $f$ attains its
minimum at an endpoint. At $d=c$,
\[
 f(c)=(a+b-2)c^2+(abc-a^2)+(abc-b^2)\ge0
\]
because $a+b\ge2$, $bc\ge a$, and $ac\ge b$. At $d=s_1$, direct
expansion gives
\[
 f(s_1)+2=(s_1+2)\bigl((a-1)(b-1)+(b-1)(c-1)+(c-1)(a-1)\bigr)
          +(s_1-3)+(abc-1)\ge0.
\]
Hence $E_3\ge 2P-2$ in both cases.

Suppose now that $(a,b,c,d)\ne(1,1,1,1)$. Both weight relations make
the total weight $a+b+c+d$ even, so positivity and integrality force
$a+b+c+d\ge6$ and hence $P=\tfrac12(a^2+b^2+c^2+d^2)\ge5$. Therefore,
for $|k|=1$ or $2$,
\[
 |k(k^2-P)|\le\max\{P-1,\,2(P-4)\}<2P-2\le E_3,
\]
contradicting \eqref{tw:eq:splitting-cubic}. Thus $a=b=c=d=1$.
\end{proof}

\begin{proof}[Proof of Theorem~\ref{tw:thm:main}]
Let $\Phi:X_w\to Z^+(B)$ be an orbifold diffeomorphism and let
$\pi:Z^+(B)\to B$ be the twistor projection. Pulling back
the $\SU(3)$-structure of Lemma~\ref{tw:lem:fiber} gives
$c_1^{\mathrm{orb}}(TX_w,\Phi^*J_-)=0$ and the complex splitting
\[
 (TX_w,\Phi^*J_-)=L\oplus H,\qquad
 L=\Phi^*\mathcal V_-,\quad H=\Phi^*\mathcal H.
\]
By Lemma~\ref{sup:characteristic-classes}, $c_1^{\mathrm{orb}}(L)=ku$
for some $k\in\Z$. Let $F=\pi^{-1}(x)$ for $x\in B_{\mathrm{reg}}$,
orient $F$ by $J_+$, and put $i=\Phi^{-1}|_F:F\to X_w$. Since
$i^*L=\mathcal V_-|_F$, Lemma~\ref{tw:lem:fiber} gives
\[
 -2=\langle c_1^{\mathrm{orb}}(\mathcal V_-),[F]\rangle
    =k\langle i^*u,[F]\rangle.
\]
The class $i^*u$ is integral because $i$ maps the sphere $F$ into
$(X_w)_{\mathrm{reg}}$ and $u\in H^2(BX_w;\Z)$. Hence
\begin{equation}\label{tw:eq:smallk}
 k\in\{-2,-1,1,2\}.
\end{equation}

Reorder the weights so that $a\le b\le c\le d$, and put
$P=\tfrac12(a^2+b^2+c^2+d^2)$ and $E_3=abc+abd+acd+bcd$.
Lemma~\ref{tw:lem:cubic}\textup{(i)} gives
\begin{equation}\label{tw:eq:cubic}
 k(k^2-P)=\pm E_3.
\end{equation}
Since $X_w$ carries an $\SU(3)$-structure,
Theorem~\ref{spin:thm:classification} gives
$a+d=b+c$ or $d=a+b+c$.
Together with \eqref{tw:eq:smallk} and \eqref{tw:eq:cubic},
Lemma~\ref{tw:lem:cubic}\textup{(ii)} implies
$a=b=c=d=1$.

Conversely, when $a=b=c=d=1$, the standard twistor fibration
$\CP^3\longrightarrow\mathbb{HP}^1\cong S^4$
identifies $\CP^3$ with the twistor space of the round four-sphere.
\end{proof}

\section{Spectrum and rigidity near equal weights}\label{sup:spectrum-section}
In Theorem~\ref{thm:main} we deformed the transverse nearly
K\"ahler structure on $S^7$ together with the foliation $\mathcal F_v$.
As $v$ varies among parameters with closed leaves, the quotient
orbifold may change. We now fix the weights and ask whether the
nearly K\"ahler structure on $X_w$ admits nontrivial deformations.
After shrinking the neighborhood of equal weights if necessary, we
prove infinitesimal and local rigidity modulo diffeomorphisms.

\subsection{Operators and the homogeneous spectrum}
For a compact nearly K\"ahler orbifold $W$ satisfying \eqref{eq:nk},
with induced metric $g$, almost complex structure $J$, and two-form
$\omega$, put
\[
 \mathscr E(W)=\{\beta\in\Omega^2_{\mathrm{orb}}(W;\R):
 \beta(JX,JY)=\beta(X,Y),\quad\beta\wedge\omega^2=0,\quad d^*\beta=0\}.
\]

Let $\Delta=dd^*+d^*d$. For symmetric two-tensors, define the
divergence and its adjoint by
\[
 (\mathscr Dh)_j=-\nabla^ih_{ij},\qquad
 (\mathscr D^*\zeta)_{ij}=\tfrac12(\nabla_i\zeta_j+\nabla_j\zeta_i),
\]
so that $2\mathscr D^*(X^\flat)=\Lie_Xg$. Write
\[
 \mathscr T(W)=\{h\in C^\infty_{\mathrm{orb}}(\operatorname{Sym}^2T^*W):
 \operatorname{tr}_gh=0,\quad\mathscr Dh=0\}
\]
for the space of transverse-traceless, or TT, tensors.

In a local orthonormal frame $(e_i)$, our curvature conventions are
\begin{align*}
 R(X,Y)&=\nabla_X\nabla_Y-\nabla_Y\nabla_X-\nabla_{[X,Y]},\\
 (\mathring Rh)(X,Y)&=\sum_i h(R(e_i,X)Y,e_i),\\
 \Delta_Lh&=\nabla^*\nabla h+h(\operatorname{Ric}^\sharp\cdot,\cdot)
 +h(\cdot,\operatorname{Ric}^\sharp\cdot)-2\mathring Rh.
\end{align*}
Since $\operatorname{Ric}(g)=5g$, the Einstein operator is
\begin{equation}\label{sup:eq:Einstein-operator}
 \Delta_E=\nabla^*\nabla-2\mathring R=\Delta_L-10.
\end{equation}
We also recall the characteristic connection
$\nabla^c_XY=\nabla_XY-\tfrac12J(\nabla_XJ)Y$ from
Proposition~\ref{rem:nk-equivalences}, with curvature $R^c$, and the
standard Weitzenb\"ock curvature endomorphisms $q(R)$ and $q(R^c)$ of
\cite[Sections~2.2 and~3]{sup:MSEinstein}, which satisfy
$\Delta=\nabla^*\nabla+q(R)$ on forms and $\Delta_L=\nabla^*\nabla+q(R)$
on symmetric two-tensors; the \emph{Hermitian Laplacian} is then
$\overline\Delta=(\nabla^c)^*\nabla^c+q(R^c)$.

Orbifold elliptic theory yields smooth eigensections and discrete
spectrum of finite multiplicity. By the local identities in
\cite[Proposition~4.5]{sup:MSEinstein}, $\Delta$ preserves
$\mathscr E(W)$, and $\Delta_E$ preserves $\mathscr T(W)$ for any
Einstein metric.

\begin{lemma}\label{sup:homogeneous-spectrum}
For the homogeneous nearly K\"ahler $\CP^3$,
\[
 \operatorname{Spec}(\Delta|_{\mathscr E(\CP^3)})\cap(0,12]=\varnothing,
 \qquad \dim\ker(\Delta|_{\Omega^2(\CP^3)})=1.
\]
On TT tensors,
\[
 \operatorname{Spec}(\Delta_E|_{\mathscr T(\CP^3)})\cap(-\infty,0]
 =\{-4\},\qquad
 \dim\ker\bigl((\Delta_E+4)|_{\mathscr T(\CP^3)}\bigr)=1.
\]
\end{lemma}
\begin{proof}
The homogeneous calculation in
\cite[Section~4.2, Lemmas~4.5--4.6]{sup:Schwahn} gives only the
candidate eigenvalues $0,8$ below $12$ for the Hermitian Laplacian
on primitive $(1,1)$-forms; its $8$-eigenspace has no nonzero coclosed
form. On coclosed primitive forms the Hermitian and ordinary
Laplacians coincide. By \cite[Section~5.5, Theorem~5.10]{MS},
\[
 \ker\bigl((\Delta-12)|_{\mathscr E(\CP^3)}\bigr)=\{0\},
 \qquad
 \ker\bigl(\Delta_E|_{\mathscr T(\CP^3)}\bigr)=\{0\}.
\]
Hodge theory gives
\[
 \dim\ker\bigl(\Delta|_{\Omega^2(\CP^3)}\bigr)
 =b_2(\CP^3)=1.
\]
By \cite[Proposition~4.7]{sup:Schwahn}, the only eigenvalue
of $\Delta_L$ below $10$ on TT tensors is $6$, and its
eigenspace is one-dimensional. Since
$\Delta_E=\Delta_L-10$, it follows that
\[
 \operatorname{Spec}\bigl(\Delta_E|_{\mathscr T(\CP^3)}\bigr)
 \cap(-\infty,0]=\{-4\},
 \qquad
 \dim\ker\bigl((\Delta_E+4)|_{\mathscr T(\CP^3)}\bigr)=1. \qedhere
\]
\end{proof}

\subsection{A fixed compact space for the spectral estimates}
The parameter $v=(x,y)\in\R^2$ determines the weighted
foliation $\mathcal F_v$ on $S^7$.
Choose an open set $U\subset\R^2$ containing $v=0$,
with compact closure contained in the parameter domains
of both constructions in Sections~\ref{sec:analytic}
and \ref{direct:sec:existence}.
Fix either of the resulting families of transverse nearly
K\"ahler structures for $v\in U$.

\begin{lemma}\label{sup:joint-smoothness}
Let $\alpha$ be the Hopf connection on $S^7$ from
Section~\ref{sec:transport}, and set $D=\ker\alpha\subset TS^7$. For
either construction, the transverse forms and metric on $D$ depend
jointly smoothly on
\[
 (v,p)\in U\times S^7.
\]
For every compact subset $U'\subset U$, all derivatives of
their coefficients with respect to $v$ and $p$, including
mixed derivatives, are uniformly bounded on $U'\times S^7$.
\end{lemma}
\begin{proof}
For the direct construction in Section~\ref{direct:sec:existence},
joint smoothness is established in Lemma~\ref{direct:lem:smoothness}.
For the first construction in Section~\ref{sec:analytic},
Proposition~\ref{prop:analytic-normal} gives a real-analytic map
$v\mapsto\gamma_*(v)\in H^8(\cE)\hookrightarrow C^{4,\alpha}$ solving
the uniformly strongly elliptic quasilinear system
\eqref{eq:quasilinear-normal}; differentiating
\eqref{eq:quasilinear-normal} repeatedly in $v$ yields linear elliptic
systems for every parameter derivative $\partial_v^\beta\gamma_*(v)$
with the same principal matrix $A^{ij}(p,\gamma_*(v))$, so interior
Schauder estimates and induction give joint smoothness in $(v,p)$.
By \eqref{eq:P}, applying $P_v$ to the forms on $\CP^3$ preserves
smooth dependence on $(v,p)$. The induced metric on $D$ therefore
depends smoothly on $(v,p)$ as well. Compactness of $S^7$ gives the
uniform bounds on compact subsets of $U$.
\end{proof}

On $S^7$ put
\begin{equation}\label{sup:eq:common-sphere}
 \alpha_v=\frac{\alpha}{k_v},
\end{equation}
so that $D=\ker\alpha_v$. Let $g^T_v$ be the transverse metric on
$D\cong Q_v$ induced by the transverse nearly K\"ahler structure; it
converges smoothly to the Hopf lift of the homogeneous metric $g_0$.
Using $TS^7=\R H_v\oplus D$, define the Riemannian metric
\[
 G_v=\alpha_v^2+g^T_v,
\]
and let $\widehat\nabla$ be its Levi--Civita connection. The field
$H_v$ is unit and Killing because it preserves $\alpha_v$ and $g^T_v$
is basic; hence $H_v$ is geodesic, since
\[
 G_v(\widehat\nabla_{H_v}H_v,X)
 =-G_v(\widehat\nabla_XH_v,H_v)
 =-\tfrac12X|H_v|^2=0.
\]
For a primitive integral tuple $w=(a,b,c,d)$ satisfying $a+d=b+c$, set
\[
 \mu=\frac{a+d}{2},\qquad
 v=\left(\frac{a-d}{a+d},\frac{b-c}{b+c}\right).
\]
The integral weighted generator is $\mu H_v$, so the generic period of
$H_v$ is $2\pi\mu$. Let $q_w:S^7\to X_w$ denote the quotient map.
Orbifold tensors on $X_w$ correspond precisely to basic
transverse tensors on $S^7$. For an orbifold two-form
or symmetric two-tensor $s$, we write
$\widetilde s=(q_w^*s)|_{D\times D}$ for its lift.

Although the distribution $D$ is fixed, the space of basic sections
depends on $v$. To compare spectra, we extend the lifted operators
to all sections of $\Lambda^2D^*$ and $\operatorname{Sym}^2D^*$ on $S^7$.
Including derivatives along $H_v$ makes these operators elliptic
on $S^7$ without changing their action on basic sections. We can
then use uniform elliptic estimates on the sphere.

\begin{lemma}\label{sup:lifted-compactness}
Fix either construction in Sections~\ref{sec:analytic} and
\ref{direct:sec:existence}. Let $w_j=(a_j,b_j,c_j,d_j)$ be primitive
positive integral tuples satisfying $a_j+d_j=b_j+c_j$, whose
parameters $v_j$ tend to zero. Let $P$ denote either $\Delta$ on
two-forms or $\Delta_E$ on symmetric two-tensors. On
$(X_{w_j},g_{w_j})$, let $Pu_j=\lambda_j u_j$, where the eigenvalues
$\lambda_j$ lie in a fixed bounded interval. Normalize the lifts
$\widetilde u_j$ to have unit norm in $L^2(S^7,G_{v_j})$.

After passing to a subsequence,
\[
 \lambda_j\longrightarrow\lambda,\qquad
 \widetilde u_j\longrightarrow\pi^*u\quad\text{in }C^\infty(S^7),
\]
where $\pi:S^7\to\CP^3$ is the Hopf projection and $Pu=\lambda u$
on $\CP^3$ with $u\ne0$. Primitivity, type $(1,1)$, coclosedness,
the TT conditions, and mutual $L^2$-orthogonality pass to the limit.

For either $\Delta|_{\mathscr E}$ or $\Delta_E|_{\mathscr T}$ and
any compact interval $[\lambda_-,\lambda_+]$, the number of eigenvalues
in this interval on $X_{w_j}$, counted with multiplicity, is at most
that on $\CP^3$ for all sufficiently large $j$.
\end{lemma}
\begin{proof}
Let $\Pi_v$ project to $D$ along $H_v$. The
transverse Levi--Civita connection on $D$ is
\[
 \nabla^{T,v}_XY=\Pi_v\widehat\nabla_XY
 \quad(X\in D),\qquad
 \nabla^{T,v}_{H_v}Y
 =\Pi_v[H_v,Y],
\]
which restricts to the Levi--Civita connection on local transversals
and to the Bott derivative along the flow. It induces connections on
the fixed bundles $E_2=\Lambda^2D^*$ and $E_s=\operatorname{Sym}^2D^*$,
with horizontal curvature $R^{T,v}$ depending smoothly on $v$. Taking
adjoints on the closed seven-sphere, set
\begin{align*}
 \widehat P_{2,v}
 &=(\nabla^{T,v})^*\nabla^{T,v}
   +q(R^{T,v}),\\
 \widehat P_{E,v}
 &=(\nabla^{T,v})^*\nabla^{T,v}
   -2\mathring R^{T,v},
\end{align*}
where $q(R^{T,v})$ is the two-form Weitzenb\"ock curvature endomorphism.
Because derivatives include the flow direction, both operators have
principal symbol $|\zeta|_{G_v}^2\Id$ at every covector
$\zeta\in T^*S^7$ on their respective fixed bundles.

Recall that the rough Laplacian associated with
$\nabla^{T,v}$ is given by
\[
 (\nabla^{T,v})^*\nabla^{T,v}s
 =-\sum_{i=1}^7
 \left(
 \nabla^{T,v}_{e_i}\nabla^{T,v}_{e_i}s
 -\nabla^{T,v}_{\widehat\nabla_{e_i}e_i}s
 \right),
\]
where $(e_1,\ldots,e_7)$ is a local $G_v$-orthonormal
frame with $e_7=H_v$. For a basic section $s$, the last
summand vanishes since $\nabla^{T,v}_{H_v}s=0$ and
$\widehat\nabla_{H_v}H_v=0$. The remaining six terms
give the transverse rough Laplacian. Thus for an orbifold two-form $\beta$ and
a symmetric two-tensor $h$ on $X_w$, we have
\[
 \widehat P_{2,v}\widetilde\beta
 =\widetilde{\Delta\beta},
 \qquad
 \widehat P_{E,v}\widetilde h
 =\widetilde{\Delta_Eh}.
\]

Fix Sobolev norms on $S^7$ and on $E_2,E_s$. By uniform ellipticity and
smooth parameter dependence on a small closed neighborhood of $v=0$,
each operator $\widehat P_{\bullet,v}$ ($\bullet\in\{2,E\}$) satisfies
\[
 \|u\|_{H^{k+2}}\le C_k
 \bigl(\|\widehat P_{\bullet,v}u\|_{H^k}+\|u\|_{L^2}\bigr),
 \qquad k\ge0,
\]
with constants independent of the integral weights. Iteration gives
uniform bounds on $\widetilde u_j$ in every Sobolev norm. By Rellich
compactness, Sobolev embedding, and a diagonal argument, we may assume
that $\lambda_j\to\lambda$ and $\widetilde u_j\to s$ in $C^\infty$.
Since $H_{v_j}\to H$ and $G_{v_j}\to G_0$ smoothly, $s$ is basic for
the Hopf fibration and has unit norm in $L^2(S^7,G_0)$. Write
$s=\pi^*u$. Passing to the limit in the lifted eigenvalue equation
gives $Pu=\lambda u$ on $\CP^3$. The transverse almost complex
structures, two-forms, and connections converge smoothly, so the
conditions defining $\mathscr E$ and $\mathscr T$ pass to the limit.

For two orbifold sections $s_1,s_2$ of the same bundle on $X_w$,
fiber integration with the finite stabilizer factor gives
\[
 \langle\widetilde s_1,\widetilde s_2\rangle_{L^2(S^7,G_v)}
 =2\pi\mu\,\langle s_1,s_2\rangle_{L^2_{\mathrm{orb}}(X_w,g_w)}.
\]
Thus orthogonality is preserved by lifting to $S^7$ and, by smooth
convergence of $G_{v_j}$, by passage to the limit.

For either restricted operator, let $m$ be the number of eigenvalues
in $[\lambda_-,\lambda_+]$ on $\CP^3$, counted with multiplicity.
If the bound failed for infinitely many $j$, we could choose $m+1$
mutually orthogonal eigensections on each such $X_{w_j}$ with
eigenvalues in $[\lambda_-,\lambda_+]$. Taking a common subsequence
of their normalized lifts would give $m+1$ nonzero mutually orthogonal
eigensections on $\CP^3$ with eigenvalues in the same interval,
a contradiction.
\end{proof}

The compactness argument gives an upper bound on the number of
eigenvalues counted with multiplicity.  To obtain the spectral
gap below, we use $b_2(|X_w|)=1$ to account for the zero eigenvalue.

\begin{theorem}\label{sup:primitive-gap}
There is $\delta_*>0$ such that every metric $g_w$ on $X_w$ obtained
from either construction in Theorem~\ref{thm:near}, with
$\|v\|_\infty<\delta_*$, satisfies
\[
 \operatorname{Spec}(\Delta|_{\mathscr E(X_w)})\cap(0,12]
 =\varnothing.
\]
The space of real harmonic two-forms on $(X_w,g_w)$ is one-dimensional
and consists of primitive $(1,1)$-forms.
\end{theorem}
\begin{proof}
By Lemma~\ref{sup:characteristic-classes} and orbifold Hodge theory,
the space of real harmonic two-forms has dimension $b_2(|X_w|)=1$.
Every such form is primitive of type $(1,1)$ by
\cite[Theorem~6.2, Remark~6.4 and Section~7]{sup:Verbitsky},
and hence belongs to $\mathscr E(X_w)$. By
Lemma~\ref{sup:homogeneous-spectrum}, $\Delta|_{\mathscr E(\CP^3)}$
has at most one eigenvalue in $[0,12]$, counted with multiplicity.
By Lemma~\ref{sup:lifted-compactness}, the same bound holds on $X_w$
for $\|v\|_\infty$ sufficiently small. Since $0$ is an eigenvalue,
there are no eigenvalues in $(0,12]$.
\end{proof}

\subsection{The Einstein operator}
\begin{citedproposition}[{Special case of Schwahn \cite[Lemma~3.1]{sup:Schwahn}}]
Let $(M,g,J)$ be a nearly K\"ahler six-manifold normalized by
\eqref{eq:nk}. If a real primitive $(1,1)$-form $\eta$ satisfies
$d\eta=d^*\eta=0$, then $h(X,Y)=-\eta(JX,Y)$ is a TT tensor and
$\Delta_Lh=6h$.
\end{citedproposition}

\begin{lemma}\label{sup:harmonic-negative-mode}
For a real harmonic two-form $\eta$ on a compact nearly K\"ahler
orbifold, the tensor
$h_\eta(X,Y)=-\eta(JX,Y)$ is TT and satisfies
$\Delta_Eh_\eta=-4h_\eta$. The map $\eta\mapsto h_\eta$ is injective.
\end{lemma}
\begin{proof}
The harmonic form $\eta$ is closed and coclosed, and is
primitive of type $(1,1)$ by
\cite[Theorem~6.2, Remark~6.4 and Section~7]{sup:Verbitsky}.
The preceding proposition applies in each orbifold chart,
since its proof uses only local tensor identities.
Hence $h_\eta$ is TT and $\Delta_Lh_\eta=6h_\eta$.
By \eqref{sup:eq:Einstein-operator},
\[
 \Delta_Eh_\eta=(\Delta_L-10)h_\eta=-4h_\eta.
\]
Injectivity follows from $\eta(X,Y)=h_\eta(JX,Y)$.
\end{proof}

\begin{theorem}\label{sup:Einstein-spectrum}
After decreasing $\delta_*$ if necessary, every metric $g_w$ on $X_w$
obtained from either construction in Theorem~\ref{thm:near}, with
$\|v\|_\infty<\delta_*$, satisfies, on all orbifold TT tensors,
\[
 \operatorname{Spec}(\Delta_E)\cap(-\infty,0)=\{-4\},\qquad
 \dim\ker(\Delta_E+4)=1,\qquad\ker\Delta_E=0.
\]
The negative eigenspace consists of the tensors
$-\eta(J\cdot,\cdot)$ for harmonic two-forms $\eta$.
\end{theorem}
\begin{proof}
Let $\eta$ span the space of real harmonic two-forms given by
Theorem~\ref{sup:primitive-gap}. By Lemma~\ref{sup:harmonic-negative-mode},
$h_\eta=-\eta(J\cdot,\cdot)$ is a nonzero TT tensor with eigenvalue
$-4$. Since the transverse curvatures are uniformly bounded near
$v=0$, integration by parts gives
\[
 \kappa\|h\|_{L^2}^2
 =\|\nabla h\|_{L^2}^2-2\langle\mathring Rh,h\rangle_{L^2}
 \ge -C\|h\|_{L^2}^2
\]
for every TT eigentensor $h$ of $\Delta_E$ with eigenvalue $\kappa$,
with $C$ independent of $v$. All nonpositive eigenvalues thus lie in
$[-C,0]$. On $\CP^3$ the only such eigenvalue is $-4$, with
multiplicity one, by Lemma~\ref{sup:homogeneous-spectrum}. Applying
Lemma~\ref{sup:lifted-compactness} to $[-C,0]$ gives
$\ker(\Delta_E+4)=\R h_\eta$ and excludes all other nonpositive
eigenvalues for $\|v\|_\infty$ sufficiently small.
\end{proof}

\subsection{Deformations and rigidity}

We use the orbifold analogue of the definition of infinitesimal
deformations modulo diffeomorphisms in \cite[Section~4]{MNS} and
\cite[Sections~4.1--4.3]{Foscolo}.

\begin{definition}\label{sup:infinitesimal-deformation-definition}
Let $W$ be a compact connected effective six-orbifold without
boundary, and fix a nearly K\"ahler structure
$(\omega,\rho,\widehat\rho)$ satisfying \eqref{eq:nk}.
An \emph{infinitesimal nearly K\"ahler deformation} is a first
variation $(\dot\omega,\dot\rho,\dot{\widehat\rho})$ of a smooth
curve of positive $\SU(3)$-structures through
$(\omega,\rho,\widehat\rho)$ on the fixed orbifold, satisfying
\[
 d\dot\omega=3\dot\rho,\qquad
 d\dot{\widehat\rho}=-4\omega\wedge\dot\omega.
\]
It is \emph{trivial} if it equals
$(\Lie_V\omega,\Lie_V\rho,\Lie_V\widehat\rho)$ for a smooth
orbifold vector field $V$. These are the tangent directions to
the pullback action of $\Diff^{\mathrm{orb}}_0(W)$, the orbifold
diffeomorphisms isotopic to the identity. The space of infinitesimal
deformations modulo diffeomorphisms is the vector-space quotient
by the trivial variations. The structure is \emph{infinitesimally
rigid} if this quotient is zero.
\end{definition}

\begin{corollary}\label{sup:infinitesimal-rigidity}
Let $X_w$ carry a nearly K\"ahler structure obtained from
Theorem~\ref{thm:near}, with $\|v\|_\infty<\delta_*$ as in
Theorem~\ref{sup:Einstein-spectrum}. Every solution
$(\dot\omega,\dot\rho,\dot{\widehat\rho})$ of the linearized algebraic
and nearly K\"ahler equations on the fixed orbifold has the form
\[
 (\dot\omega,\dot\rho,\dot{\widehat\rho})
 =(\Lie_X\omega,\Lie_X\rho,\Lie_X\widehat\rho)
\]
for a smooth orbifold vector field $X$. In particular, the nearly
K\"ahler structure on $X_w$ is infinitesimally rigid.
\end{corollary}
\begin{proof}
By Definition~\ref{sup:infinitesimal-deformation-definition},
$(\dot\omega,\dot\rho,\dot{\widehat\rho})$ is the first variation of a
smooth curve $(\omega_s,\rho_s,\widehat\rho_s)$ of positive orbifold
$\SU(3)$-structures through $(\omega,\rho,\widehat\rho)$. The
linearized equations say
\[
 d\omega_s-3\rho_s=O(s^2),\qquad
 d\widehat\rho_s+2\omega_s^2=O(s^2)
\]
in every $C^k$ norm.

Let $g_s$ be the induced metrics, put $g=g_0$ and $h=\dot g$, and form
$\varphi_s=r^2dr\wedge\omega_s+r^3\rho_s$ with cone metric
$g_{C,s}=dr^2+r^2g_s$ (so $g_C=g_{C,0}=dr^2+r^2g$).

Applying $d$ to $d\omega_s-3\rho_s=O(s^2)$ gives
\[
 d\rho_s=-\tfrac13d(d\omega_s-3\rho_s)=O(s^2),
\]
and the algebraic relation $\rho_s\wedge\omega_s=0$ gives
\[
 d(\omega_s^2)=2(d\omega_s-3\rho_s)\wedge\omega_s=O(s^2),
\]
so $d\varphi_s=O(s^2)$ and $d(*_{C,s}\varphi_s)=O(s^2)$ on compact
radial annuli.

Consequently the $G_2$ torsion and $\nabla^{g_{C,s}}\varphi_s$
are $O(s^2)$. Since the Ricci tensor of a $G_2$-structure involves only
first derivatives of torsion and quadratic torsion terms
\cite[Proposition~1, equations~(3.7), (4.30)]{sup:Bryant}, we have
$\operatorname{Ric}(g_{C,s})=O(s^2)$ and hence
\begin{equation}\label{sup:eq:linearized-Einstein}
 D_g(\operatorname{Ric}-5g)(h)=0.
\end{equation}

Next, consider the elliptic operator $2\mathscr D\mathscr D^*$ on
one-forms, whose principal symbol is positive definite and whose kernel
consists of the Killing one-forms. For every Killing vector field $Y$,
\[
 \langle\mathscr Dh,Y^\flat\rangle
 =\langle h,\mathscr D^*Y^\flat\rangle
 =\tfrac12\langle h,\Lie_Yg\rangle=0,
\]
so orbifold Fredholm theory provides a smooth vector field $X$ solving
$2\mathscr D\mathscr D^*(X^\flat)=\mathscr Dh$. Then
$h'=h-\Lie_Xg$ is divergence-free and still satisfies
\eqref{sup:eq:linearized-Einstein}.

Taking the trace yields
$\Delta f-5f=0$ for $f=\operatorname{tr}_gh'$, and integrating by parts
with Bochner's formula gives
\[
 0=\int_{X_w}\bigl((\Delta f)^2-5|df|^2\bigr)\vol_g
   =\int_{X_w}|\nabla^2f|^2\vol_g,
\]
so $f=0$ and $h'$ is TT. On TT tensors,
\[
 D_g(\operatorname{Ric}-5g)(h')
 =\tfrac12(\Delta_L-10)h'=\tfrac12\Delta_Eh',
\]
so Theorem~\ref{sup:Einstein-spectrum} forces $h'=0$.

Let $F_s$ be the flow of $X$. For $\eta_s\in\{\omega_s,\rho_s,\widehat\rho_s\}$
we have $\left.\frac{d}{ds}\right|_{s=0}F_{-s}^*\eta_s
=\dot\eta-\Lie_X\eta$. The variation of $F_{-s}^*g_s$ is likewise
$h-\Lie_Xg=0$. Retaining the same notation for the pulled-back
curve, we now have $\dot g=0$ and $\dot g_C=0$.

Extending $F_s$ to the cone by
$(r,p)\mapsto(r,F_s(p))$ preserves the estimate
$\nabla^{g_{C,s}}\varphi_s=O(s^2)$. Since $\dot g_C=0$, the first
variation of the Levi--Civita connection vanishes. Differentiating
at $s=0$ gives
\[
 \nabla^{g_C}\dot\varphi=0.
\]

Because $\operatorname{Hol}(g_C|_{C(X_w)_{\mathrm{reg}}})=G_2$ by
Theorem~\ref{sup:cone-holonomy} and $\Lambda^3_1=\R\varphi$ is the
unique trivial summand in
$\Lambda^3(\R^7)^*=\Lambda^3_1\oplus\Lambda^3_7\oplus\Lambda^3_{27}$
\cite[Section~2.6]{sup:Bryant}, parallelism $\nabla^{g_C}\dot\varphi=0$
forces $\dot\varphi=c\varphi$ for a constant $c\in\R$ (on
$C(X_w)_{\mathrm{reg}}$, hence on all orbifold charts by continuity).
Since the algebraic map $\varphi_s\mapsto g_{C,s}$ from positive
three-forms to cone metrics is homogeneous of degree $2/3$,
differentiating at $s=0$ gives $0=\dot g_C=\tfrac23 c\,g_C$, whence
$c=0$ and $\dot\varphi=0$.

From $0=\dot\varphi=r^2dr\wedge\dot\omega+r^3\dot\rho$, contracting
with $\partial_r$ gives $\dot\omega=0$ and then $\dot\rho=0$, and
algebraic dependence of $\widehat\rho_s$ on $\rho_s$ gives
$\dot{\widehat\rho}=0$. Thus the original variation equals
$(\Lie_X\omega,\Lie_X\rho,\Lie_X\widehat\rho)$, as required.
\end{proof}

\begin{definition}\label{sup:local-deformation-rigidity-definition}
Fix an integer $k\geq6$ and $0<\alpha<1$. A nearly K\"ahler structure
satisfying \eqref{eq:nk} on a fixed compact orbifold is \emph{locally
rigid in $C^{k,\alpha}$} if it has a $C^{k,\alpha}$ neighborhood such
that every smooth nearly K\"ahler structure in that neighborhood,
satisfying \eqref{eq:nk} and inducing the same orientation, is the
pullback of the given structure by an orbifold diffeomorphism isotopic
to the identity.
\end{definition}

\begin{proposition}\label{sup:local-rigidity}
Every nearly K\"ahler structure on $X_w$ obtained from either
construction in Theorem~\ref{thm:near}, with $\|v\|_\infty<\delta_*$
as in Theorem~\ref{sup:Einstein-spectrum}, is locally rigid among
structures satisfying \eqref{eq:nk} in $C^{k,\alpha}$ for every
integer $k\geq6$ and every $0<\alpha<1$.
\end{proposition}
\begin{proof}
Fix one such structure on $W=X_w$, with metric $g$. Following the local
rigidity argument for Einstein metrics \cite[Proposition~2.5]{sup:Koiso}
together with the orbifold slice theorem
\cite[Theorem~3.6.3]{sup:Lund}, set $L=D_g(\operatorname{Ric}-5g)$. The
proof of Corollary~\ref{sup:infinitesimal-rigidity} shows that
$\ker L\cap\ker\mathscr D=0$. Indeed, if $Lh=\mathscr Dh=0$, then
$\Delta\operatorname{tr}_g h=5\operatorname{tr}_g h$, so
$\operatorname{tr}_g h=0$ by the Bochner formula. Thus $h$ is TT and
$\Delta_Eh=0$, whence $h=0$ by Theorem~\ref{sup:Einstein-spectrum}.
Since $L+\mathscr D^*\mathscr D$ is elliptic, orbifold elliptic
estimates on invariant lifts in orbifold charts
\cite[Section~3.3]{sup:Lund} and compactness give
\begin{equation}\label{sup:eq:local-inverse-estimate}
 \|h\|_{H^6}\leq C\|Lh\|_{H^4},
 \qquad \mathscr Dh=0.
\end{equation}

Since $6>\dim W/2+2$, the orbifold slice theorem
\cite[Theorem~3.6.3]{sup:Lund} applies in $H^6$.
Let $\mathcal O_g$ denote the orbit of $g$ under the
pullback action of the $H^7$ orbifold diffeomorphisms.
Since the infinitesimal action is given by
$\Lie_Xg=2\mathscr D^*(X^\flat)$, we have
\[
 T_g\mathcal O_g=\im(2\mathscr D^*).
\]
In the proof of \cite[Theorem~3.6.3]{sup:Lund},
the slice $S$ is constructed by applying the exponential
map to a neighborhood of zero in the $H^6$-normal
space to $\mathcal O_g$ at $g$. Hence $N=T_gS$ is a
closed complement of $\im(2\mathscr D^*)$, giving
\[
 H^6(\operatorname{Sym}^2T^*W)
 =\im(2\mathscr D^*)\oplus N.
\] Since the range of $\mathscr D$ is orthogonal to
the Killing one-forms, taking the inverse of $2\mathscr D\mathscr D^*$
on their $L^2$-orthogonal complement defines a bounded projection
\[
 P=\Id-2\mathscr D^*(2\mathscr D\mathscr D^*)^{-1}\mathscr D
\]
with image $\ker\mathscr D$ and kernel $\im(2\mathscr D^*)$.
Thus $P|_N:N\to\ker\mathscr D$ has a bounded inverse, and
diffeomorphism invariance gives $LP=L$. For $u\in N$, applying
\eqref{sup:eq:local-inverse-estimate} to $Pu$ yields
\[
 \|u\|_{H^6}\le C_1\|Pu\|_{H^6}
 \le C_2\|L(Pu)\|_{H^4}=C_2\|Lu\|_{H^4}.
\]

Write a local chart of $S$ as $g+h(u)$ with $h(u)=u+O(\|u\|_{H^6}^2)$
in $H^6$. Since the Ricci operator is smooth from $H^6$ metrics to
$H^4$ tensors, Taylor expansion at $u=0$ gives
\[
 \operatorname{Ric}(g+h(u))-5(g+h(u))=Lu+O(\|u\|_{H^6}^2)
 \quad\text{in }H^4.
\]
If $\operatorname{Ric}(g+h(u))=5(g+h(u))$, then
\[
 \|u\|_{H^6}\leq C\|Lu\|_{H^4}\leq C'\|u\|_{H^6}^2,
\]
so $u=0$ for $\|u\|_{H^6}$ sufficiently small. Thus for any smooth
metric $g'$ sufficiently close to $g$ in $H^6$ with
$\operatorname{Ric}(g')=5g'$, the slice theorem gives an $H^7$
orbifold diffeomorphism $f$ close to the identity with $f^*g'=g$.
By elliptic regularity in orbifold charts, $f$ is smooth. Since $f$
is $C^1$-close to the identity, it is smoothly isotopic to the identity.

Let $(\omega',\rho',\widehat\rho')$ be a smooth nearly K\"ahler
structure satisfying \eqref{eq:nk}, inducing the same orientation,
and sufficiently close to $(\omega,\rho,\widehat\rho)$ in
$C^{k,\alpha}$. Its metric $g'$ is close to $g$ in $H^6$, since
the metric depends smoothly on the structure and
$C^{k,\alpha}\hookrightarrow H^6$ for $k\geq6$.
As $\operatorname{Ric}(g')=5g'$, we can choose $f$ with $f^*g'=g$
as above. Since $f$ preserves orientation, Lemma~\ref{sup:metric-uniqueness}
gives
\[
 f^*(\omega',\rho',\widehat\rho')=(\omega,\rho,\widehat\rho). \qedhere
\]
\end{proof}

\section{Isometries}\label{sup:symmetry}

The metrics constructed in Theorem~\ref{thm:near} admit the isometric
action of the two-torus $\widetilde T/S^1_w$. To determine the identity
component of the isometry group, we first bound its dimension for
an arbitrary nearly K\"ahler metric on $X_w$. The local isotropy group
at a coordinate point of largest weight gives the bound in most cases.
For the remaining weights we compare the stabilizers of a singular
point and a regular point fixed by a maximal torus.

Let $g$ be a nearly K\"ahler metric on $X_w$ and put
$G=\operatorname{Isom}_0(X_w,g)$. By the orbifold Myers--Steenrod
theorem \cite[Theorem~4.3.2]{sup:Caramello}, the isometry group is
a Lie group acting properly on $X_w$, hence is compact.
By Lemma~\ref{sup:metric-uniqueness}, $G$ preserves the nearly
K\"ahler structure. For a left action we identify $\xi\in\operatorname{Lie}(G)$
with the Killing field
$X_\xi(p)=\left.\frac{d}{dt}\right|_{t=0}\exp(-t\xi)\cdot p$,
so that $[X_\xi,X_\eta]=X_{[\xi,\eta]}$.

\subsection{First jets and torus actions}

\begin{lemma}\label{sup:isotropy-centralizer}
Let $\mathfrak l$ be a Lie algebra of Killing fields preserving the
nearly K\"ahler structure on a connected six-orbifold $Q$. At $p\in Q$
choose a lift $\widetilde p$ in an orbifold chart $\widetilde W$ and
identify $V_p=T_{\widetilde p}\widetilde W$ with $\C^3$ by an
$\SU(3)$-frame. Let $\Gamma_p\subset\SU(3)$ be the local isotropy
group, $V_p^{\Gamma_p}$ its fixed subspace, and
$Z_p$ its centralizer in $\SU(3)$. Then
\[
 \dim\mathfrak l\leq\dim_{\R}V_p^{\Gamma_p}+\dim Z_p.
\]
On the subalgebra of fields vanishing at $p$, the map
$X\mapsto B_{p,X}=-(\nabla\widetilde X)_{\widetilde p}$
is an injective Lie algebra homomorphism into $\operatorname{Lie}(Z_p)$.
Here $\widetilde X$ denotes the local lift of $X$.
\end{lemma}

\begin{proof}
By equivariance, evaluation at $\widetilde p$ takes values in
$V_p^{\Gamma_p}$. If $\widetilde X(\widetilde p)=0$, its local flow
fixes $\widetilde p$, preserves the $\SU(3)$-structure and commutes
with $\Gamma_p$. Thus $B_{p,X}\in\operatorname{Lie}(Z_p)$.
For $u\in V_p$ and any local extension $U$ of $u$,
\[
 B_{p,X}u=[\widetilde X,U]_{\widetilde p}
 =-(\nabla_u\widetilde X)_{\widetilde p}.
\]
The Jacobi identity now gives $B_{p,[X,Y]}=[B_{p,X},B_{p,Y}]$ for
fields vanishing at $p$.

If also $B_{p,X}=0$, the restriction of $\widetilde X$ to each
geodesic from $\widetilde p$ is a Jacobi field with zero initial
value and derivative. Hence $X$ vanishes near $p$. The set where
both $X$ and $\nabla X$ vanish is therefore open as well as closed,
so $X=0$ on $Q$. Applying the dimension formula to the evaluation
map proves the bound.
\end{proof}

We shall also need the stabilizer as a group. Let $G_p$ be the
stabilizer of $p\in X_w$ in $G$, and let $\widetilde G_p$ be the
group of lifts of elements of $G_p$ to an invariant orbifold chart
at $p$. We denote their identity components by $G_p^0$ and
$\widetilde G_p^0$, respectively.
By \cite[Proposition~2.12 and Corollary~2.13]{sup:GKRW},
there is an exact sequence
\[
 1\longrightarrow\Gamma_p\longrightarrow\widetilde G_p
 \longrightarrow G_p\longrightarrow 1,
\]
and $\widetilde G_p^0$ commutes with $\Gamma_p$.
The kernel $\Gamma_p$ is finite, so $\widetilde G_p^0$ maps onto
$G_p^0$. Moreover, $\Gamma_p$ is cyclic by
Lemma~\ref{sup:fundamental-groups} and hence lies in the center of $Z_p$.
The differentials at $\widetilde p$ of two lifts of the same element
differ by an element of $\Gamma_p$. Thus taking the differential of
a lift in $\widetilde G_p^0$ gives an injective homomorphism
\[
 G_p^0\longrightarrow Z_p/\Gamma_p.
\]
In normal coordinates, any lift whose differential belongs to
$\Gamma_p$ agrees locally with an element of $\Gamma_p$ and hence
induces the identity on $X_w$.

\begin{citedtheorem}[{Euler characteristic of the fixed point set
\cite[p.~163]{sup:Bredon}, \cite[proof of Lemma~3.6]{sup:GKRW}}]
If a torus $T$ acts smoothly on a compact orbifold $Q$ without
boundary, the ordinary Euler characteristics satisfy
$\chi(|Q|^T)=\chi(|Q|)$.
\end{citedtheorem}

\begin{theorem}\label{sup:torus-fixed-points}
Let $g$ be a nearly K\"ahler metric on $X_w$.
\begin{enumerate}
 \item Every effective isometric torus has dimension at most two.
 \item Every effective isometric two-torus has exactly four fixed
 points, all isolated.
 \item For such a two-torus,
 \begin{equation}\label{sup:weighted-fixed-point-count}
  \sum_{p\in X_w^{T^2}}\frac1{|\Gamma_p|}
  =\frac1a+\frac1b+\frac1c+\frac1d.
 \end{equation}
\end{enumerate}
\end{theorem}

\begin{proof}
Let $T$ act effectively by isometries. The fixed point formula and
Lemma~\ref{sup:characteristic-classes} give
$\chi(|X_w|^T)=\chi(|X_w|)=4$. At any fixed point $p$,
Lemma~\ref{sup:isotropy-centralizer} embeds
$\mathfrak t=\operatorname{Lie}(T)$ into $\mathfrak{su}(3)$ by
$\xi\mapsto B_{p,X_\xi}$. Since $\mathfrak t$ is abelian,
$\dim T\le2$.

If $\dim T=2$, the image is a Cartan subalgebra. In a suitable
unitary frame its elements are
\[
 i\operatorname{diag}(x,y,-x-y),\qquad x,y\in\R.
\]
Choosing $x,y,x+y$ all nonzero gives a field $X_\xi$ with a
nondegenerate zero at $p$. Every $T$-fixed point is a zero of this
field, so $p$ is isolated. Thus $X_w^T$ is finite and its cardinality
is its Euler characteristic four.

Now choose a single $\xi\in\mathfrak t$ generating a dense
one-parameter subgroup of $T$ such that $B_{p,X_\xi}$ is invertible
at all four points. This excludes only the countably many rational
directions and three lines for each fixed point. The zero set of
$X_\xi$ is then precisely $X_w^T$. At each zero the real determinant
of the linearization is $x^2y^2(x+y)^2>0$, so the orbifold index is
$1/|\Gamma_p|$. Satake's Poincar\'e--Hopf theorem
\cite[Theorem~3, p.~482]{sup:Satake} and \eqref{sup:eq:integration}
give \eqref{sup:weighted-fixed-point-count}.
\end{proof}

\begin{proposition}\label{sup:natural-torus-orbits}
Let $w=(a,b,c,d)$ be primitive positive integral weights satisfying
$a+d=b+c$. Let $\widetilde T$ be as in \eqref{eq:balanced-torus}.
The two-torus $T=\widetilde T/S^1_w$ acts effectively on $X_w$ and preserves
each nearly K\"ahler structure constructed in Theorem~\ref{thm:near}.
Its fixed points are the four coordinate points, with local isotropy
groups $\mu_a,\mu_b,\mu_c,\mu_d$, respectively. The orbits have
dimension one where exactly two coordinates are nonzero.
Where at least three coordinates are nonzero, the orbifold is regular
and the action is free.
\end{proposition}

\begin{proof}
The invariance follows from Section~\ref{sec:descent}. For $z\in S^7$
put $I(z)=\{i:z_i\ne0\}$. In $\widetilde T$ any three phases can
be prescribed freely and determine the fourth by $u_1u_4=u_2u_3$.
Since the weighted circle has one-dimensional orbits,
\[
 \dim T[z]=\dim\widetilde Tz-1=\min\{|I(z)|,3\}-1.
\]
If $|I(z)|\ge3$ and $u\in\widetilde T$ fixes $[z]$, then
$u_i=t^{w_i}$ for all $i\in I(z)$ and some $t\in S^1$. The same
relation holds for the remaining phase, if any, so $u\in S^1_w$.
Thus the action is free there and in particular effective.
By Lemma~\ref{sup:fundamental-groups}, the local group has order
$\gcd(w_i:i\in I(z))$, which is one whenever $|I(z)|\ge3$.
\end{proof}

\subsection{A global bound for the dimension of the isometry group}

\begin{theorem}\label{sup:global-symmetry-bound}
Let $w$ be a primitive positive integral four-tuple with
$w\ne(1,1,1,1)$. For any nearly K\"ahler metric $g$ on $X_w$,
\[
 \dim\operatorname{Isom}_0(X_w,g)\le 4.
\]
\end{theorem}

\begin{proof}
Suppose that $\dim G>4$ and order the weights as $a\le b\le c\le d$.
By Theorem~\ref{sup:torus-fixed-points}, $G$ has rank at most two.
We first determine the possibilities for $G$ at the coordinate point
$p=[0:0:0:1]$.

\smallskip
\noindent\emph{The stabilizer at $p$.}
By \eqref{sup:eq:local-isotropy}, a generator $\gamma$ of $\Gamma_p=\mu_d$
acts in the standard complex coordinates by
$\operatorname{diag}(\zeta^a,\zeta^b,\zeta^c)$, where
$\zeta=e^{2\pi i/d}$. This determines the real fixed subspace.
We compute the centralizer $Z_p$ with respect to the nearly K\"ahler
complex structure $J$.

If $c<d$, the fixed subspace is zero. Thus every Killing field
vanishes at $p$, so $G_p^0=G$. Unless $\gamma$ is scalar with
respect to $J$, its three complex eigenvalues have multiplicities
$1+1+1$ or $2+1$, giving $\dim Z_p=2$ or $4$. Both contradict
Lemma~\ref{sup:isotropy-centralizer}. Hence $\Gamma_p$ lies in the
center of $\SU(3)$. As the action is faithful and $d>1$, we have
$d=3$ and $Z_p=\SU(3)$. The weight relations in
Theorem~\ref{spin:thm:classification} leave only $(1,1,1,3)$ and
$(1,2,2,3)$.

If $c=d$, the same weight relations give $a=b<d$. The fixed
subspace is a complex line. On its orthogonal complement $\gamma$
belongs to $\SU(2)$ and has order $d$. If $d>2$, the two eigenvalues
there are distinct and reciprocal, neither equal to $1$. Hence
$\dim Z_p=2$ and Lemma~\ref{sup:isotropy-centralizer} gives
$\dim G\le2+2=4$. We are left with $w=(1,1,2,2)$. In this case
$\gamma$ has eigenvalues $1,-1,-1$ and
\[
 Z_p=\{\operatorname{diag}((\det A)^{-1},A):A\in\mathrm U(2)\}
 \cong\mathrm U(2),\qquad \dim G\le 2+4=6.
\]

In particular, $4<\dim G\le8$. The classification of compact Lie
algebras of rank at most two now gives
\begin{equation}\label{sup:eq:rank-two-algebra}
 \mathfrak g:=\operatorname{Lie}(G)
 \cong\mathfrak{su}(2)\oplus\mathfrak{su}(2)
 \quad\text{or}\quad \mathfrak{su}(3).
\end{equation}
Indeed, a rank-one simple factor has dimension three, and the
rank-two simple algebras have dimensions $8,10,14$.

We recall that a connected closed subgroup of $\SU(3)$ containing
a maximal torus is, up to conjugacy, the torus itself, $\mathrm U(2)$
embedded as above, or $\SU(3)$. To see this, choose a unitary frame in which the maximal torus
$T$ is diagonal. Write $\mathfrak t=\operatorname{Lie}(T)$ and
let $E_{ij}$ denote the standard matrix units. Then
\[
 \mathfrak{su}(3)
 =\mathfrak t\oplus V_{12}\oplus V_{13}\oplus V_{23},
 \qquad
 V_{ij}=\{zE_{ij}-\bar z E_{ji}:z\in\C\}.
\]
Conjugation by $\operatorname{diag}(t_1,t_2,t_3)\in T$
acts on $V_{ij}$ by $z\mapsto t_it_j^{-1}z$. Thus the three
planes are pairwise inequivalent irreducible real
$T$-modules. Any Lie subalgebra containing $\mathfrak t$ is
invariant under the adjoint action of $T$ and hence is the
direct sum of $\mathfrak t$ and some of these planes.
Since
\[
 [V_{ij},V_{jk}]=V_{ik}
 \qquad\text{for distinct }i,j,k,
\]
a subalgebra containing two of the planes contains all three.
The three possibilities have dimensions $2$, $4$ and $8$,
respectively.

For $d=3$, the injection $G\hookrightarrow\SU(3)/\mu_3$ therefore
has full image. Indeed, the identity component of the inverse image
in $\SU(3)$ has rank two by \eqref{sup:eq:rank-two-algebra} and
dimension greater than four.

For $d=2$, we have $\dim G=6$. The orbit $G\cdot p$ lies in the
singular locus $\{[0:0:z_3:z_4]\}$, so $\dim(G\cdot p)\le2$. Since
$\dim G_p^0\le4$, equality holds in both bounds. Thus
$G_p^0\hookrightarrow Z_p/\Gamma_p$ is onto. Under
the identification $Z_p\cong\mathrm U(2)$, $\gamma$ corresponds to
$-I_2$. We have proved
\[
 \begin{aligned}
 d=3&:\quad G\cong\mathrm{PSU}(3),\\
 d=2&:\quad \dim G=6,\qquad G_p^0\cong\mathrm U(2)/\{\pm I_2\}.
 \end{aligned}
\]

\smallskip
\noindent\emph{A regular point fixed by a maximal torus.}
Let $T$ be a maximal torus of $G$. It has dimension two.
For the three remaining weight tuples, the right-hand side of
\eqref{sup:weighted-fixed-point-count} is greater than two. If all
four $T$-fixed points were singular, each would contribute at most
$1/2$. Thus there is a regular fixed point $q$.

Let $O=G\cdot q$. The isotropy representation embeds $G_q^0$ in
$\SU(3)$ and maps $T$ onto a maximal torus. In a frame diagonalizing
$T$, the three complex coordinate lines in $T_qX_w$ are pairwise
inequivalent as real $T$-modules, since the weights $x,y,-x-y$ are
distinct up to sign. Hence the $T$-invariant subspace $T_qO$ is a
sum of complex lines. As $G$ preserves $J$, the whole orbit $O$
is $J$-invariant.

If $\dim O=4$, then $\widehat\rho|_O=0$ since $\widehat\rho$ has
type $(3,0)+(0,3)$, whereas $\omega^2|_O$ is twice the volume form
of $O$. This contradicts $d(\widehat\rho|_O)=-2\omega^2|_O$.
If $\dim O=6$, then $O$ is open and, by compactness, closed in
$X_w$. This is impossible since $O$ misses the singular point $p$.
Thus $\dim O$ is zero or two.

If $d=3$, a two-dimensional orbit would give a six-dimensional
stabilizer in $\SU(3)$ containing a maximal torus, which we have
excluded above. Hence $G$ fixes $q$. By dimension its faithful
isotropy representation identifies $G$ with $\SU(3)$. This
contradicts $G\cong\mathrm{PSU}(3)$, which has trivial center.

If $d=2$, then $\dim G=6$, so $G$ cannot fix $q$ for the same
reason. Thus $\dim O=2$ and $G_q^0\cong\mathrm U(2)$.
We show that this is incompatible with the stabilizer at $p$.

By \eqref{sup:eq:rank-two-algebra}, write
$G=(\SU(2)\times\SU(2))/F$ with $F\subset\{\pm I_2\}^2$.
Every four-dimensional connected closed subgroup of $G$ has rank
two, since a compact Lie algebra of rank one has dimension at most
three. The identity component of its inverse image in
$\SU(2)\times\SU(2)$ therefore contains a maximal torus. Conjugate
this torus to the product of the diagonal circles. The two factors
give inequivalent real root planes, and the four-dimensional
subalgebra contains exactly one of them. Thus the lifted subgroup
is $\SU(2)\times S^1$ or $S^1\times\SU(2)$, both of which contain $F$.

Interchanging factors if necessary, we obtain
$G_q^0\cong(\SU(2)\times S^1)/F$. If $F$ projected trivially onto
the first factor, this quotient would be a product of $\SU(2)$
and a circle. Its center would be disconnected, whereas the center
of $\mathrm U(2)$ is a circle. Thus some element of $F$ has first
component $-I_2$.
Since the commutator subgroup of $\mathrm U(2)$ is $\SU(2)$,
$F$ cannot contain $(-I_2,I_2)$, which would give the commutator
subgroup $\mathrm{SO}(3)$. It follows that
$F=\langle(-I_2,-I_2)\rangle$. Interchanging the two factors preserves
this subgroup, so all four-dimensional connected closed subgroups
of $G$ are isomorphic to $\mathrm U(2)$. But
$G_p^0\cong\mathrm U(2)/\{\pm I_2\}$ has commutator subgroup
$\mathrm{SO}(3)$. This contradiction proves the theorem.
\end{proof}

\subsection{The connected isometry group near equal weights}

For $v=(x,y)$, recall that $A_v=i\operatorname{diag}(x,y,-y,-x)$.
The following lemma shows in particular that every element of
$\Sp(2)$ commuting with $A_v$ preserves the structure at $v$.

\begin{lemma}\label{sup:sp2-equivariance}
Fix one of the two constructions in Sections~\ref{sec:analytic}
and~\ref{sec:direct}. Let $\|v\|_\infty,\|v'\|_\infty<\delta$,
where $\delta$ is as in Theorem~\ref{thm:main}. If $h\in\Sp(2)$
satisfies $hA_vh^{-1}=A_{v'}$, then
\[
 h^*k_{v'}=k_v,\qquad
 h^*(\omega_{v'},\rho_{v'},\widehat\rho_{v'})
 =(\omega_v,\rho_v,\widehat\rho_v).
\]
\end{lemma}
\begin{proof}
Since $h$ preserves the Hopf connection $\alpha$ and sends $H_v$
to $H_{v'}$, we have $h^*k_{v'}=k_v$ and
$h^*d_{v'}=d_vh^*$ by \eqref{eq:de}.

In the first construction, $h$ preserves the homogeneous structure
and hence the chart $\chi$, the background operators in \eqref{eq:G}
and the Sobolev norm \eqref{eq:sobolev-norm}.
Thus $h^*\gamma_*(v')$ solves \eqref{eq:G} at $v$ in the same ball
as $\gamma_*(v)$. Uniqueness in Proposition~\ref{prop:analytic-normal}
gives $h^*\gamma_*(v')=\gamma_*(v)$.

In the second construction, write $U(A_v)=(s_v,Z_v,\psi_v)$ as
in Lemma~\ref{direct:lem:smoothness}. The equivariance proved there
gives $h^*U(A_{v'})=U(h^{-1}A_{v'}h)=U(A_v)$.
The formulas \eqref{direct:eq:unknowns} then give the asserted
identities for the forms.
\end{proof}

\begin{theorem}\label{sup:maximal-symmetry}\label{sup:full-cohomogeneity-two}
Let $w=(a,b,c,d)$ be primitive positive integral weights with
$a\le b\le c\le d$, $a<d$, $a+d=b+c$ and $d/a<3/2$.
For every nearly K\"ahler metric $g$ on $X_w$,
\[
 \dim\operatorname{Isom}_0(X_w,g)\le
 \begin{cases}
  2,&\text{if all four weights are distinct},\\
  4,&\text{if some weights coincide}.
 \end{cases}
\]
If $(d-a)/(d+a)<\delta$ as in Theorem~\ref{thm:near}, each metric
constructed there attains this bound. For such a metric
with $a<b<c<d$, $\operatorname{Isom}_0(X_w,g)$ is the two-torus
$\widetilde T/S^1_w$ of Proposition~\ref{sup:natural-torus-orbits}
and the  isometry group has cohomogeneity four.
If some weights coincide, the  isometry group has cohomogeneity
two and
\[
 \operatorname{Isom}_0(X_w,g)\cong
 \begin{cases}
  \mathrm U(2),&a<b=c<d,\quad a\text{ odd},\\
  \mathrm{SO}(3)\times S^1,&a<b=c<d,\quad a\text{ even},\\
  \mathrm U(2),&a=b<c=d,\quad a+c\text{ odd},\\
  \mathrm{SO}(3)\times S^1,&a=b<c=d,\quad a+c\text{ even}.
 \end{cases}
\]
\end{theorem}

\begin{proof}
By Theorem~\ref{sup:global-symmetry-bound}, $\dim G\le4$ for
every nearly K\"ahler metric on $X_w$. Suppose first that
$a<b<c<d$. At $p=[0:0:0:1]$ the generator of $\mu_d$ acts in the
standard coordinates with eigenvalues $\zeta^a,\zeta^b,\zeta^c$,
where $\zeta=e^{2\pi i/d}$. Since $2d/3<a<b<c<d$, none is real
and no two are equal or complex conjugate. The three real rotation
planes are therefore inequivalent. As $J$ commutes with $\mu_d$,
it preserves each plane and agrees there with the standard complex
structure or its negative. Thus the fixed subspace is zero and
the three eigenvalues with respect to $J$ are distinct.
Lemma~\ref{sup:isotropy-centralizer} gives $\dim G\le2$.

For a metric constructed in Theorem~\ref{thm:near}, the torus
$T=\widetilde T/S^1_w$ acts effectively by
Proposition~\ref{sup:natural-torus-orbits}. Hence $G=T$ in the
distinct-weight case, and the principal orbits have dimension two.

Now suppose that some weights coincide. Since $a+d=b+c$ and $a<d$,
the only possibilities are $a<b=c<d$ and $a=b<c=d$. To attain the
upper bound it suffices to exhibit a connected four-dimensional
group acting effectively by isometries of each constructed metric.

\smallskip
\noindent\emph{The additional $\SU(2)$-action.}
Write $v=(x,y)$ as in \eqref{intro:eq:parameters}. If $a<b=c<d$,
then $y=0$ and $\operatorname{diag}(1,U,1)$ commutes with $A_v$ for
every $U\in\SU(2)$. If $a=b<c=d$, then $x=y$ and
$\operatorname{diag}(U,U)$ commutes with $A_v$.
Both actions preserve the symplectic form \eqref{eq:cross-symplectic},
so they lie in $\Sp(2)$. By Lemma~\ref{sup:sp2-equivariance} they
preserve the forms on $\CP^3$. Since they also preserve $\alpha$
and $H_v$, they preserve the transverse forms on $S^7$ by \eqref{eq:P}.

In each case we combine this action with the two-torus in
$\widetilde T$ acting by scalars on each block. The resulting
homomorphisms $\Phi_i:\SU(2)\times S^1\times S^1\to\mathrm U(4)$
are given by
\[
 \begin{aligned}
 \Phi_1(U,\zeta,\eta)&=\operatorname{diag}(\zeta,\eta U,\eta^2\zeta^{-1})
       &&(a<b=c<d),\\
 \Phi_2(U,\zeta,\eta)&=\operatorname{diag}(\zeta U,\eta U)
       &&(a=b<c=d).
 \end{aligned}
\]
Let $\widetilde G_i=\im\Phi_i$. Both images have dimension five,
since
\[
 \ker\Phi_1=\langle(-I_2,1,-1)\rangle,\qquad
 \ker\Phi_2=\langle(-I_2,-1,-1)\rangle.
\]
In the first case $d=2b-a$, so the weighted circle is the image
of $(I_2,t^a,t^b)$ under $\Phi_1$. In the second it is the image
of $(I_2,t^a,t^c)$ under $\Phi_2$. In either case $S^1_w$ is central
in $\widetilde G_i$, and $\widetilde G_i/S^1_w$ acts isometrically
on $X_w$.

\smallskip
\noindent\emph{Effectiveness and orbit dimension.}
We exhibit a point of $S^7$ with trivial stabilizer in
$\widetilde G_i$. Write $e_1,e_2$ for the standard basis of $\C^2$.
In the first case take $z=(1,e_1,1)/\sqrt3$. If $\Phi_1(U,\zeta,\eta)$
fixes $z$, then $\zeta=1$, $\eta^2=1$ and $Ue_1=\eta^{-1}e_1$.
As $U\in\SU(2)$, this forces $U=\eta I_2$ and $\Phi_1(U,\zeta,\eta)=I_4$.

In the second case take $z=(e_1,e_1+e_2)/\sqrt3$. The equations
$\zeta Ue_1=e_1$ and $\eta U(e_1+e_2)=e_1+e_2$ give
$U=\operatorname{diag}(\zeta^{-1},\zeta)$ and
$\eta\zeta^{-1}=\eta\zeta=1$. Thus $\Phi_2(U,\zeta,\eta)=I_4$.

If $h\in\widetilde G_i$ fixes $[z]$, then $hz=sz$ for some
$s\in S^1_w$. Since $s^{-1}h$ fixes $z$, we have $h=s$.
It follows that $\widetilde G_i/S^1_w$ acts effectively and has
a four-dimensional orbit. The dimension bound now gives
$G\cong\widetilde G_i/S^1_w$, with principal orbits of dimension four.

\smallskip
\noindent\emph{The group structure.}
Put $r=b$ in the first case and $r=c$ in the second.
Primitivity gives $\gcd(a,r)=1$. The surjective homomorphism
\[
 \Psi\colon\SU(2)\times S^1\times S^1\longrightarrow\SU(2)\times S^1,
 \qquad (U,\zeta,\eta)\longmapsto (U,\zeta^r\eta^{-a})
\]
has kernel $\{(I_2,t^a,t^r):t\in S^1\}$. Indeed, if $\zeta^r=\eta^a$
and $am+rn=1$, then $t=\zeta^m\eta^n$ satisfies $t^a=\zeta$ and
$t^r=\eta$. Since $\Phi_i(\ker\Psi)=S^1_w$, we have
$\Phi_i^{-1}(S^1_w)=(\ker\Phi_i)(\ker\Psi)$. Thus
$\widetilde G_i/S^1_w\cong(\SU(2)\times S^1)/\Psi(\ker\Phi_i)$.
The generator of $\ker\Phi_i$ maps under $\Psi$ to
\[
 (-I_2,(-1)^a)\quad\text{if }a<b=c<d,\qquad
 (-I_2,(-1)^{a+c})\quad\text{if }a=b<c=d.
\]
The map $(U,t)\mapsto tU$ identifies the quotient by
$\langle(-I_2,-1)\rangle$ with $\mathrm U(2)$. The quotient by
$\langle(-I_2,1)\rangle$ is $\mathrm{SO}(3)\times S^1$.
This proves the claimed isomorphisms.

Finally, the  isometry group has finitely many components,
so its orbits have the same dimensions as those of $G$.
The cohomogeneity is therefore four for distinct weights and two
for repeated weights.
\end{proof}

\begin{remark}\label{sup:cohomogeneity-two-madnick}
Let $Q$ be a complete connected effective nearly K\"ahler
six-orbifold without boundary satisfying \eqref{eq:nk}.
If a closed connected subgroup
$G\subset\operatorname{Isom}(Q,g)$ preserves the nearly K\"ahler
structure and acts with cohomogeneity two, then
$\operatorname{Lie}(G)\cong\mathfrak{su}(2)\oplus\mathfrak u(1)$.
Equivalently, $G$ is a finite central quotient of
$\SU(2)\times\mathrm U(1)$.

Indeed, $\operatorname{Ric}(g)=5g$, so $Q$ is compact by the
orbifold Bonnet--Myers theorem \cite{sup:Borzellino}. Hence $G$ is
compact. On a principal orbit $O$ in $Q_{\mathrm{reg}}$ the invariant
four-form $\omega^2|_O=-\tfrac12 d(\widehat\rho|_O)$ is exact.
If it were nonzero at one point, transitivity would make it a volume
form on the compact four-manifold $O$, contradicting Stokes' theorem.
Thus $\omega^2|_O=0$, so the principal orbits are coisotropic.

The action on $Q_{\mathrm{reg}}$ is faithful by density, and its image
in the isometry group is closed by compactness. Madnick's theorem
\cite[Theorem~1.1(b), 2018 version]{sup:Madnick} applied to this
smooth locus gives $\dim G=4$ and shows that $G$ is nonabelian.
The assertion follows from the classification of compact Lie algebras.
\end{remark}

\section{Metrics and volume}\label{geo:sec:volume}

Fix one of the two constructions in Sections~\ref{sec:analytic}
and~\ref{sec:direct}. For the resulting metrics we write
\[
 w=(a,b,c,d),\qquad a+d=b+c=2\mu,
 \qquad w=\mu(1+x,1+y,1-y,1-x),\qquad v=(x,y).
\]
Here $w$ is a primitive positive integral four-tuple and $v$ lies in
a sufficiently small neighborhood of zero. We use orbifold volume
and the distance on the underlying metric space.

On $M=\CP^3$, the forms $(\omega_v,\rho_v,\widehat\rho_v)$ satisfy
\eqref{eq:descent-equations} with differential $d_v$. Let $g_v$ and
$\nu_v=\omega_v^3/6$ be the induced metric and volume form on $M$,
and let $g_w$ be the nearly K\"ahler metric on $X_w$ obtained by
descent in Section~\ref{sec:descent}.

\subsection{The transverse metric and a metric on the sphere}

The transverse $\SU(3)$-structure
$(P_v\omega_v,P_v\rho_v,P_v\widehat\rho_v)$ induces a metric
$\widetilde g_v$ on $Q_v=TS^7/\R H_v$. Its pullback by the quotient
map $TS^7\to Q_v$ is the symmetric tensor
\begin{equation}\label{geo:eq:degenerate-lift}
 \begin{aligned}
 g^T_v(A,B)
 &=\widetilde g_v([A],[B])
 =g_v(\widetilde\ell_v A,\widetilde\ell_v B),\\
 \widetilde\ell_{v,p}(A)
 &=d\pi_p\left(A-\frac{\alpha_p(A)}{k_v(p)}H_v(p)\right).
 \end{aligned}
\end{equation}
Here $\widetilde\ell_v$ is the composition of $TS^7\to Q_v$ with the
isomorphism $\ell_v$ in \eqref{eq:transverse-identification}. Thus
\[
 \ker g^T_v=\ker\widetilde\ell_v=\R H_v.
\]
When $v$ corresponds to primitive positive integral weights $w$ with
$a+d=b+c$, we have $g^T_v=q_w^*g_w$, where $q_w:S^7\to X_w$ is the
quotient map.

Recall that $k_v=1+xh_1+yh_2$ and
$\alpha_v=\alpha/k_v$. As in Section~\ref{sup:spectrum-section}, define
\begin{equation}\label{geo:eq:sphere-metric}
 G_v
 =g^T_v+
   \alpha_v\otimes\alpha_v.
\end{equation}
Every tangent vector has a unique decomposition
\[
 A=A^{\mathrm h}+tH_v,\qquad
 A^{\mathrm h}\in\ker\alpha,\qquad t=\alpha_v(A).
\]
Consequently,
\[
 G_v(A,A)
 =g_v(d\pi A^{\mathrm h},d\pi A^{\mathrm h})+t^2.
\]
Since $d\pi:\ker\alpha_p\to T_{\pi(p)}M$ is an isomorphism,
$G_v$ is a smooth Riemannian metric on $S^7$ satisfying
\[
 |H_v|_{G_v}=1,\qquad
 H_v\perp_{G_v}\ker\alpha.
\]
The three-torus
\begin{equation}\label{geo:eq:three-torus}
 \widetilde T=\{\operatorname{diag}(u_1,u_2,u_3,u_4):
                  u_i\in S^1,\ u_1u_4=u_2u_3\}
\end{equation}
preserves $G_v$.

\subsection{An exact volume formula}

Put $V_w=\operatorname{Vol}(X_w,g_w)$. For the Fubini--Study
metric $g_{\mathrm{FS}}$ of holomorphic sectional curvature $4$,
the Hopf projection from the unit sphere is a Riemannian
submersion with fibers of length $2\pi$. By
\eqref{geo:eq:twistor-scale}, $g_0$ doubles $g_{\mathrm{FS}}$
on the four horizontal directions of the twistor fibration
and leaves the vertical metric unchanged. Hence
\[
 V_0=\operatorname{Vol}(\CP^3,g_0)
 =4\operatorname{Vol}(\CP^3,g_{\mathrm{FS}})
 =4\,\frac{\operatorname{Vol}(S^7,g_{\mathrm{round}})}{2\pi}
 =\frac{2\pi^3}{3}.
\]
On $M$ put $p_i([z])=|z_i|^2/\sum_j|z_j|^2$, so that $\sum_i p_i=1$.

\begin{proposition}\label{geo:prop:volume-formula}
Let $w=(a,b,c,d)$ be primitive positive integral weights whose parameter
$v$ lies in the neighborhood where $g_v$ is defined. Suppose that
$a+d=b+c$. Then
\begin{equation}\label{geo:eq:exact-volume}
 V_w=\frac1\mu\int_M\frac{\nu_v}{k_v}
     =\int_M\frac{\nu_v}{ap_1+bp_2+cp_3+dp_4}.
\end{equation}
\end{proposition}
\begin{proof}
The generator of the effective circle action is
$Y_w=\mu H_v=(iaz_1,ibz_2,icz_3,idz_4)$.
Its general orbit has period $2\pi$. The one-form
$\theta_w=\alpha/(\mu k_v)$ satisfies $\theta_w(Y_w)=1$, and
$q_w^*\vol_{g_w}=P_v\nu_v$.
Inserting \eqref{eq:P} gives
\[
 \theta_w\wedge P_v\nu_v
 =\frac{\alpha}{\mu k_v}\wedge\pi^*\nu_v.
\]

Integrating first along the effective weighted circle and then along
the ordinary Hopf circle yields
\[
 V_w
 =\frac1{2\pi}\int_{S^7}
       \theta_w\wedge q_w^*\vol_{g_w}
 =\frac1\mu\int_M\frac{\nu_v}{k_v}.
\]
Since $\mu k_v=ap_1+bp_2+cp_3+dp_4$, the second expression follows.
\end{proof}

\subsection{Volume and diameter under a Ricci lower bound}

\begin{citedtheorem}[{Orbifold Bishop inequality \cite[Theorem~3.11]{geoBP}}]
Let $(Q,g)$ be a complete connected Riemannian $n$-orbifold with
$\operatorname{Ric}(g)\ge(n-1)g$. For $p\in Q$ with local isotropy
group $\Gamma_p$ and any $R>0$,
\[
 \operatorname{Vol}_g(B_R(p))
 \le \frac{\operatorname{Vol}(B_R^{S^n})}{|\Gamma_p|},
\]
where $B_R^{S^n}$ is a ball of radius $R$ in the unit round sphere.
\end{citedtheorem}

\begin{proposition}\label{geo:prop:universal-bounds}
Let $w$ be any primitive positive integral four-tuple, and let $g$
be an orbifold metric on $X_w$ satisfying $\operatorname{Ric}(g)\ge5g$.
Then
\begin{equation}\label{geo:eq:universal-bounds}
 \begin{aligned}
 0<\operatorname{Vol}(X_w,g)&\le\frac{16\pi^3}{15\max_iw_i},\\
 \operatorname{diam}(X_w,g)&\le\pi.
 \end{aligned}
\end{equation}
In particular, both bounds hold for every nearly K\"ahler
metric on $X_w$ normalized by \eqref{eq:nk}.
\end{proposition}
\begin{proof}
The orbifold Bonnet--Myers theorem \cite[Corollary~21]{sup:Borzellino}
gives $\operatorname{diam}(X_w,g)\le\pi$. At a coordinate point $p$
of maximal weight, $|\Gamma_p|=\max_iw_i$ by
Lemma~\ref{sup:fundamental-groups}. Taking $R>\pi$ in the Bishop
inequality gives
\[
 \operatorname{Vol}(X_w,g)\le
 \frac{\operatorname{Vol}(S^6)}{|\Gamma_p|}
 =\frac{16\pi^3}{15\max_i w_i}.\qedhere
\]
\end{proof}

In particular, for any sequence of nearly K\"ahler metrics with
$\max_iw_i\to\infty$, the volume tends to zero.

\subsection{The Weyl group and the volume asymptotic}
Recall the maximal torus
\[
 K=\{\operatorname{diag}(e^{is},e^{it},e^{-it},e^{-is}):s,t\in\R\}
 \subset\Sp(2).
\]
Its normalizer and Weyl group are defined by
\[
 N_{\Sp(2)}(K)=\{n\in\Sp(2):nKn^{-1}=K\},
 \qquad
 \mathcal W=N_{\Sp(2)}(K)/K.
\]
Identify $\R^2$ with the Lie algebra of $K$ by
\[
 v=(x,y)\longmapsto A_v=i\,\operatorname{diag}(x,y,-y,-x).
\]
For $\sigma=nK\in\mathcal W$, the action on the parameters is defined by
\[
 nA_vn^{-1}=A_{\sigma\cdot v}.
\]
Since $K$ is abelian, this definition is independent of the representative $n$. In these coordinates, $\mathcal W$ has eight elements and is generated by
\[
 (x,y)\longmapsto(-x,y),\qquad
 (x,y)\longmapsto(x,-y),\qquad
 (x,y)\longmapsto(y,x).
\]

For $n\in N_{\Sp(2)}(K)$, let $n^*$ denote pullback by the map
$[z]\mapsto[nz]$ on $M$.

\begin{lemma}\label{geo:lem:exchange}
There exists $\delta\in(0,1)$ such that the chosen construction is defined on
\[
 U_\delta=\{(x,y)\in\R^2:\max(|x|,|y|)<\delta\},
\]
and, for every $n\in N_{\Sp(2)}(K)$ with $\sigma=nK$, one has
\begin{equation}\label{geo:eq:exchange-volume}
 n^*\nu_{\sigma\cdot v}=\nu_v,\qquad
 n^*k_{\sigma\cdot v}=k_v
 \qquad(v\in U_\delta).
\end{equation}
The set $U_\delta$ is invariant under $\mathcal W$, and
$k_v(p)\ge1-\delta>0$ for every $v\in U_\delta$ and $p\in M$.
The function
\begin{equation}\label{geo:eq:Phi}
 \Phi(x,y)=\int_M\frac{\nu_{(x,y)}}{k_{(x,y)}},
 \qquad (x,y)\in U_\delta,
\end{equation}
is real analytic and satisfies
\[
 \Phi(-x,y)=\Phi(x,-y)=\Phi(y,x)=\Phi(x,y).
\]
\end{lemma}

\begin{proof}
Choose $\delta\in(0,1)$ small enough that Lemma~\ref{sup:sp2-equivariance}
applies on $U_\delta$. The square $U_\delta$ is invariant under
$\mathcal W$. For $v\in U_\delta$, the identity
$k_v-1=x(p_1-p_4)+y(p_2-p_3)$ gives
\[
 |k_v-1|\le\|v\|_\infty\sum_{i=1}^4p_i=\|v\|_\infty<\delta
 \qquad\text{on }M.
\]
For $n\in N_{\Sp(2)}(K)$ with $\sigma=nK$, we have
$nA_vn^{-1}=A_{\sigma\cdot v}$, so Lemma~\ref{sup:sp2-equivariance}
gives $n^*k_{\sigma\cdot v}=k_v$ and $n^*\omega_{\sigma\cdot v}=\omega_v$,
whence $n^*\nu_{\sigma\cdot v}=\nu_v$. Because $n$ preserves
orientation, change of variables yields
\[
 \Phi(\sigma\cdot v)
 =\int_M\frac{n^*\nu_{\sigma\cdot v}}{n^*k_{\sigma\cdot v}}
 =\int_M\frac{\nu_v}{k_v}
 =\Phi(v).
\]
Applying the three generators of $\mathcal W$ gives the stated
symmetries. Since $v\mapsto\nu_v$ and $v\mapsto k_v^{-1}$ are real
analytic on $U_\delta$, so is $\Phi$.
\end{proof}

\begin{proposition}\label{geo:prop:volume-asymptotic}
Fix either construction in Sections~\ref{sec:analytic} and
\ref{sec:direct}. As $v\to0$ along primitive positive integral
weights satisfying $a+d=b+c$, the volume $V_w$ satisfies
\begin{align}
 V_w&=\frac{2\pi^3}{3\mu}\bigl(1+O(\|v\|_\infty^2)\bigr)
     =\frac{8\pi^3}{3(a+b+c+d)}\bigl(1+O(\|v\|_\infty^2)\bigr),
     \label{geo:eq:volume-sum}\\
 V_w&=\frac{2\pi^3}{3(abcd)^{1/4}}
                 \bigl(1+O(\|v\|_\infty^2)\bigr).
     \label{geo:eq:volume-product}
\end{align}
The constants are uniform on a smaller fixed neighborhood for the
chosen construction.
\end{proposition}
\begin{proof}
By Proposition~\ref{geo:prop:volume-formula}, $V_w=\Phi(v)/\mu$, where
$\Phi(0,0)=V_0=2\pi^3/3$. By Lemma~\ref{geo:lem:exchange}, $\Phi$ is
real analytic, even in each variable and symmetric in $x,y$. Hence
\begin{equation}\label{geo:eq:Phi-even}
 \Phi(x,y)=V_0+c_2(x^2+y^2)+O(\|v\|_\infty^4).
\end{equation}
Since $a+b+c+d=4\mu$, this gives \eqref{geo:eq:volume-sum}, and
$(abcd)^{1/4}=\mu\bigl((1-x^2)(1-y^2)\bigr)^{1/4}=\mu\bigl(1+O(\|v\|_\infty^2)\bigr)$
yields \eqref{geo:eq:volume-product}.
\end{proof}

\section{Gromov--Hausdorff limits}\label{geo:sec:GH}

For primitive positive integral weights $w=(a,b,c,d)$ satisfying
$a+d=b+c$, put
\[
 S^1_w=\{\operatorname{diag}(e^{iat},e^{ibt},e^{ict},e^{idt}):
                         t\in\R\}\subset\widetilde T,
\]
where $\widetilde T$ is the three-torus in \eqref{geo:eq:three-torus}.
We use the parameters $\mu,v$ of \eqref{intro:eq:parameters} and fix
one of the two families of metrics in Section~\ref{geo:sec:volume}.
We measure Hausdorff distances between closed subgroups of
$\widetilde T$ using a fixed flat metric.

\subsection{Convergence of closed subgroups and metric quotients}

\begin{lemma}\label{geo:lem:quotient-convergence}
Let a compact Lie group $T$ act smoothly on a compact manifold $N$.
Let $G_j,G_*$ be $T$-invariant Riemannian metrics on $N$, and let
$L_j,L$ be closed subgroups of $T$. Suppose that
\[
 (1-\epsilon_j)G_*\le G_j\le(1+\epsilon_j)G_*,\qquad
 \epsilon_j<\tfrac12.
\]
Fix a Riemannian metric on $T$ with distance $d_T$, and write
$\eta_j=d_{\mathrm H}^{T}(L_j,L)$ for the Hausdorff distance in
$(T,d_T)$. Then the Gromov--Hausdorff distance satisfies
\[
 d_{\mathrm{GH}}\bigl((N,G_j)/L_j,(N,G_*)/L\bigr)
 \le C(\epsilon_j+\eta_j),
\]
where $C$ is independent of the closed subgroups.
\end{lemma}
\begin{proof}
Let $d_{G_*}$ and $d_{G_j}$ denote the Riemannian distances on $N$
associated with $G_*$ and $G_j$. Compactness bounds the fundamental
vector fields associated with unit Lie algebra vectors, so the orbit
maps are uniformly Lipschitz:
\[
 d_{G_*}(sy,ty)\le C_0d_T(s,t),\qquad s,t\in T,\quad y\in N.
\]
For the fixed metric $G_*$, write $[x]_{L_j}$ and $[x]_L$ for the
orbits of $x\in N$, with quotient distances
\[
 \begin{aligned}
 d_{G_*/L_j}([x]_{L_j},[y]_{L_j})&=\min_{s\in L_j}d_{G_*}(x,sy),\\
 d_{G_*/L}([x]_L,[y]_L)&=\min_{t\in L}d_{G_*}(x,ty).
 \end{aligned}
\]
Choose $s\in L_j$ attaining the first minimum, and then choose
$t\in L$ with $d_T(s,t)\le\eta_j$. Thus
\[
 \begin{aligned}
 d_{G_*/L}([x]_L,[y]_L)
 &\le d_{G_*}(x,sy)+d_{G_*}(sy,ty)\\
 &\le d_{G_*/L_j}([x]_{L_j},[y]_{L_j})+C_0\eta_j.
 \end{aligned}
\]
Interchanging $L_j$ and $L$ yields
\[
 \bigl|d_{G_*/L_j}([x]_{L_j},[y]_{L_j})
       -d_{G_*/L}([x]_L,[y]_L)\bigr|\le C_0\eta_j.
\]

Comparing curve lengths for $G_j$ and $G_*$ and taking infima over
$L_j$-orbits gives
\[
 \sqrt{1-\epsilon_j}\,d_{G_*/L_j}\le d_{G_j/L_j}
 \le\sqrt{1+\epsilon_j}\,d_{G_*/L_j}.
\]
Since $|\sqrt{1\pm\epsilon_j}-1|\le\epsilon_j$, we obtain
$|d_{G_j/L_j}-d_{G_*/L_j}|\le\operatorname{diam}(N,G_*)\epsilon_j$.
Thus the correspondence $\mathcal R=\{([x]_{L_j},[x]_L):x\in N\}$
has distortion
\[
 \begin{aligned}
 \operatorname{dis}(\mathcal R)
 &:=\sup_{x,y\in N}
   \bigl|d_{G_j/L_j}([x]_{L_j},[y]_{L_j})-d_{G_*/L}([x]_L,[y]_L)\bigr|\\
 &\le C_0\eta_j+\operatorname{diam}(N,G_*)\epsilon_j,
 \end{aligned}
\]
and hence
\[
 d_{\mathrm{GH}}\bigl((N,G_j)/L_j,(N,G_*)/L\bigr)
 \le\tfrac12\operatorname{dis}(\mathcal R)
 \le\tfrac12\bigl(\operatorname{diam}(N,G_*)\epsilon_j+C_0\eta_j\bigr). \qedhere
\]
\end{proof}

\begin{lemma}\label{geo:lem:subtorus-limit}
Every sequence of circle subgroups $S^1_{w_j}\subset\widetilde T$ has a
subsequence converging in Hausdorff distance in $\widetilde T$ to a
subtorus $L\subset\widetilde T$.
\end{lemma}
\begin{proof}
Since $\widetilde T$ is compact, passing to a subsequence we may
assume that $S^1_{w_j}$ converges in Hausdorff distance to a nonempty
compact subset $L\subset\widetilde T$.
For $s,t\in L$, choose $s_j,t_j\in S^1_{w_j}$ converging to $s,t$.
Then $s_jt_j^{-1}\to st^{-1}\in L$, so $L$ is a subgroup.

If $L$ were disconnected, two disjoint open sets separating $L$
would also separate $S^1_{w_j}$ for all large $j$, by Hausdorff
convergence. Hence $L$ is a connected closed subgroup of
$\widetilde T$, and thus a subtorus.
\end{proof}

\begin{proposition}\label{geo:prop:GH}
Let $w_j=(w_{j,1},w_{j,2},w_{j,3},w_{j,4})$ be primitive positive
integral weights satisfying $w_{j,1}+w_{j,4}=w_{j,2}+w_{j,3}$ whose
parameters $v_j$ lie in the neighborhood where $g_v$ is defined.
Suppose that
\[
 v_j\longrightarrow v_*,\qquad
 S^1_{w_j}\longrightarrow L
 \quad\text{in Hausdorff distance in $\widetilde T$}
\]
for $v_*$ in the domain of $v\mapsto g_v$ and a closed subgroup
$L\subset\widetilde T$. Then in Gromov--Hausdorff distance
\begin{equation}\label{geo:eq:GH-limit}
 (X_{w_j},g_{w_j})\longrightarrow(S^7,G_{v_*})/L.
\end{equation}
For $v_j,v_*$ in a smaller fixed parameter neighborhood,
\begin{equation}\label{geo:eq:GH-rate}
 d_{\mathrm{GH}}\bigl((X_{w_j},g_{w_j}),(S^7,G_{v_*})/L\bigr)
 \le C\bigl(\|v_j-v_*\|_\infty+d_{\mathrm H}^{\widetilde T}(S^1_{w_j},L)\bigr).
\end{equation}
\end{proposition}
\begin{proof}
For either construction in Sections~\ref{sec:analytic} and
\ref{sec:direct}, analytic dependence in Sobolev spaces and the
continuous embedding into $C^0$ give
\[
 \|G_v-G_{v_*}\|_{C^0(G_{v_*})}
 :=\sup_{p\in S^7}|(G_v-G_{v_*})_p|_{G_{v_*}}
 \le C_1\|v-v_*\|_\infty.
\]
After shrinking the parameter neighborhood,
\begin{equation}\label{geo:eq:metric-comparison}
 (1-C_1\|v-v_*\|_\infty)G_{v_*}\le G_v
       \le(1+C_1\|v-v_*\|_\infty)G_{v_*}.
\end{equation}
Each $G_v$ is $\widetilde T$-invariant. Applying
Lemma~\ref{geo:lem:quotient-convergence} with $N=S^7$,
$L_j=S^1_{w_j}$, and $\epsilon_j=C_1\|v_j-v_*\|_\infty$, and recalling
that $(S^7,G_{v_j})/S^1_{w_j}=(X_{w_j},g_{w_j})$, yields
\eqref{geo:eq:GH-rate}. Both terms on the right tend to zero, proving
\eqref{geo:eq:GH-limit}.
\end{proof}

\subsection{All limits at equal normalized weights}

Let $S^1_H\subset\widetilde T$ denote the Hopf circle. As $v_j\to0$,
the vector fields $H_{v_j}$ converge smoothly to $H$, so their flows
converge to the Hopf flow on bounded time intervals. For primitive
$w_j\ne(1,1,1,1)$, however, the generic period $2\pi\mu_j$ tends to
infinity. Indeed, for each fixed bound on $\mu_j$ there are only
finitely many such tuples, all with $v_j\ne0$.

The orbits may therefore converge to orbits of a larger torus.
To identify the limiting torus along a convergent subsequence of
circles, we study the integer relations among the weights that
persist along this subsequence.

A character of $\widetilde T$ is the restriction of
\[
 \chi_m(u_1,u_2,u_3,u_4)=\prod_{i=1}^4u_i^{m_i},
 \qquad m\in\Z^4.
\]
Two vectors give the same character precisely when their difference
is an integer multiple of $(1,-1,-1,1)$.
In particular,
\begin{equation}\label{geo:eq:character-kernel}
 \chi_m|_{S^1_w}=1\quad\Longleftrightarrow\quad m\cdot w=0.
\end{equation}

\begin{lemma}\label{geo:lem:character-limits}
Suppose that $S^1_{w_j}\to L$ in Hausdorff distance. For every fixed
$m\in\Z^4$,
\[
 \chi_m|_L=1
 \quad\Longleftrightarrow\quad
 m\cdot w_j=0\quad\text{for all sufficiently large $j$}.
\]
\end{lemma}
\begin{proof}
Suppose first that $m\cdot w_j=0$ for all large $j$. Given $u\in L$,
choose $u_j\in S^1_{w_j}$ with $u_j\to u$. Then
$\chi_m(u)=\lim_{j\to\infty}\chi_m(u_j)=1$.
Thus $\chi_m|_L=1$.

Conversely, suppose that $\chi_m|_L=1$. By uniform continuity,
$\chi_m(S^1_{w_j})\to\chi_m(L)=\{1\}$ in Hausdorff distance. Each
image $\chi_m(S^1_{w_j})$ is a connected closed subgroup of $S^1$,
hence either $\{1\}$ or $S^1$; since $S^1$ has positive Hausdorff
distance from $\{1\}$, we must have $\chi_m(S^1_{w_j})=\{1\}$ for all
sufficiently large $j$, and \eqref{geo:eq:character-kernel} yields
$m\cdot w_j=0$.
\end{proof}

For any subtorus $L\subset\widetilde T$, we denote by
$(Y_L)_{\mathrm{reg}}$ the
\emph{regular locus} of $Y_L=(S^7,G_0)/L$, namely the image of the open
dense set on which $L$ acts freely.

\begin{theorem}\label{geo:thm:limit-dimensions}
Let $w_j=(w_{j,1},w_{j,2},w_{j,3},w_{j,4})$ be primitive positive
integral weights satisfying $w_{j,1}+w_{j,4}=w_{j,2}+w_{j,3}$. Suppose
that
\[
 w_j\ne(1,1,1,1),\qquad v_j\longrightarrow0.
\]
\begin{enumerate}
 \item Every subsequence of $(X_{w_j},g_{w_j})$ has a further
 subsequence converging in Gromov--Hausdorff distance to
 \begin{equation}\label{geo:eq:limit-space}
  Y_L=(S^7,G_0)/L=(\CP^3,g_0)/(L/S^1_H),\qquad
  S^1_H\subset L\subset\widetilde T,\qquad\dim L\in\{2,3\}.
 \end{equation}
 Along this subsequence the circles $S^1_{w_j}$ converge in Hausdorff
 distance to the subtorus $L$. Both dimensions can occur.
\end{enumerate}
\end{theorem}
\begin{proof}
Given any subsequence, apply Lemma~\ref{geo:lem:subtorus-limit} to
pass to a further subsequence with $S^1_{w_j}\to L$ for a subtorus
$L\subset\widetilde T$. Writing $v_j=(x_j,y_j)$ and
$\mu_j=(w_{j,1}+w_{j,4})/2$, we have
\[
 \frac{w_j}{\mu_j}=(1+x_j,1+y_j,1-y_j,1-x_j)
 \longrightarrow(1,1,1,1).
\]
For every fixed $t\in\R$, the elements
\[
 \operatorname{diag}\bigl(e^{itw_{j,1}/\mu_j},\ldots,
                          e^{itw_{j,4}/\mu_j}\bigr)
 \in S^1_{w_j}
\]
converge to $e^{it}I_4$, showing that $S^1_H\subset L$.

Suppose that $L=S^1_H$. The characters $\chi_{(1,-1,0,0)}$ and
$\chi_{(1,0,-1,0)}$ of $\widetilde T$ are trivial on $S^1_H$, so
Lemma~\ref{geo:lem:character-limits} gives $w_{j,1}=w_{j,2}=w_{j,3}$
for all sufficiently large $j$. The relation
$w_{j,1}+w_{j,4}=w_{j,2}+w_{j,3}$ then forces all four weights to
coincide, contradicting $w_j\ne(1,1,1,1)$ by primitivity. Consequently
$2\le\dim L\le3$.

Taking the Hopf quotient first gives
\[
 (S^7,G_0)/L=\bigl((S^7,G_0)/S^1_H\bigr)/(L/S^1_H)
            =(\CP^3,g_0)/(L/S^1_H).
\]
Proposition~\ref{geo:prop:GH} gives the metric convergence.
The first two examples in the next subsection show that both
values of $\dim L$ occur.
\end{proof}

\subsection{Three sequences of weights and their limits}

In each sequence we consider $g_w$ for all sufficiently large indices,
so that $v$ lies in the domain of the construction. First let
\[
 w_n=(n^3,n^3+1,n^3+n,n^3+n+1),\qquad n\ge2.
\]
Let $L$ be the Hausdorff limit of any convergent subsequence of
$S^1_{w_n}$.
If a character $\chi_m$, $m\in\Z^4$, is trivial on $L$, then
Lemma~\ref{geo:lem:character-limits} gives
\[
 0=m\cdot w_n
 =n^3(m_1+m_2+m_3+m_4)+n(m_3+m_4)+m_2+m_4
\]
for all sufficiently large indices in that subsequence. Comparing
powers of $n$ gives
\[
 m_1+m_2+m_3+m_4=0,\qquad
 m_3+m_4=0,\qquad m_2+m_4=0,
\]
so $m=m_4(1,-1,-1,1)$, and $\chi_m$ is already trivial on
$\widetilde T$. Since every proper subtorus of $\widetilde T$ is
annihilated by a nontrivial character, we obtain $L=\widetilde T$.

By Lemma~\ref{geo:lem:subtorus-limit} the whole sequence converges
to $\widetilde T$. Proposition~\ref{geo:prop:GH} gives
\begin{equation}\label{geo:eq:four-dimensional-example}
 (X_{w_n},g_{w_n})\longrightarrow
 Y_4=(S^7,G_0)/\widetilde T=(\CP^3,g_0)/K.
\end{equation}

Next, let $a_j,b_j$ be coprime positive integers satisfying
\[
 a_j\ne b_j,\qquad \frac{a_j}{b_j}\longrightarrow1,
\]
and put $w_j=(a_j,a_j,b_j,b_j)$. Define
\[
 B=\{\operatorname{diag}(e^{is},e^{is},e^{it},e^{it}):
       s,t\in\R\}\subset\widetilde T.
\]
In the angular coordinates $(s,t)$ on $B$, the circle $S^1_{w_j}$
is given by $b_js-a_jt\equiv0\pmod{2\pi}$, since $\gcd(a_j,b_j)=1$.
For any $(s,t)$ choose $r\in[-\pi,\pi]$ congruent to $b_js-a_jt$
modulo $2\pi$. Then
\[
 \left(s-\frac{r}{a_j+b_j},\,t+\frac{r}{a_j+b_j}\right)
 \in S^1_{w_j}.
\]
The angular parametrization of $B$ is Lipschitz, so
\[
 d_{\mathrm H}^{\widetilde T}(S^1_{w_j},B)\le\frac{C_0}{a_j+b_j}
 \le C_0\frac{|a_j-b_j|}{a_j+b_j}
 =C_0\|v_j\|_\infty\longrightarrow0,
\]
where $C_0$ is independent of $j$ and we used $|a_j-b_j|\ge1$.
Proposition~\ref{geo:prop:GH} gives
\[
 (X_{w_j},g_{w_j})\longrightarrow
 Y=(S^7,G_0)/B=(\CP^3,g_0)/S^1,
\]
where the circle acts by
\[
 e^{it}\cdot[z_1:z_2:z_3:z_4]
 =[e^{it}z_1:e^{it}z_2:z_3:z_4].
\]
The decomposition $S^7\cong S^3*S^3$ gives
\begin{equation}\label{geo:eq:two-block-join}
 Y\cong(S^3/S^1)*(S^3/S^1)
 \cong S^2*S^2\cong S^5,
\end{equation}
where $*$ denotes the topological join. By \eqref{geo:eq:GH-rate},
there is a constant $C$ independent of $j$ such that, for all
sufficiently large $j$,
\[
 d_{\mathrm{GH}}\bigl((X_{w_j},g_{w_j}),Y\bigr)
 \le C\frac{|a_j-b_j|}{a_j+b_j}.
\]

\section{Diameter estimates}\label{geo:sec:diameter}

\begin{proposition}\label{geo:prop:diameter-asymptotic}
Let $w=(a,b,c,d)$ be primitive positive integral weights satisfying
$a+d=b+c$, and let $g_w$ be either metric constructed in
Theorem~\ref{thm:near}. For all sufficiently small $\|v\|_\infty$,
\begin{equation}\label{geo:eq:diameter-asymptotic}
 \operatorname{diam}(X_w,g_w)=\frac{\pi}{\sqrt2}+O(\|v\|_\infty).
\end{equation}
More precisely, there is $C>0$ such that
\begin{equation}\label{geo:eq:diameter-two-sided}
 \frac{\pi}{\sqrt2}\sqrt{1-C\|v\|_\infty}
 \le\operatorname{diam}(X_w,g_w)
 \le\frac{\pi}{\sqrt2}\sqrt{1+C\|v\|_\infty}.
\end{equation}
Every limit space $Y_L$ in Theorem~\ref{geo:thm:limit-dimensions}
satisfies $\operatorname{diam}(Y_L)=\pi/\sqrt2$.
\end{proposition}
\begin{proof}
The limiting torus in Section~\ref{geo:sec:GH} depends on the
sequence of weights. To obtain a uniform estimate, we keep the
circle $S^1_w$ fixed and replace $G_v$ by $G_0$. We shall see that
the diameter of $(S^7,G_0)/S^1_w$ is independent of $w$.

Let $g_{\mathrm{FS}}$ be the Fubini--Study metric of holomorphic
sectional curvature $4$ on $\CP^3$, with horizontal and vertical
components $g_{\mathrm{FS},H}$ and $g_{\mathrm{FS},V}$ relative to the
twistor fibration $\CP^3\to S^4$. Then
\begin{equation}\label{geo:eq:twistor-scale}
 g_0=2g_{\mathrm{FS},H}+g_{\mathrm{FS},V},
\end{equation}
and the twistor projection is a Riemannian submersion from
$(\CP^3,g_0)$ onto the round four-sphere $S^4(1/\sqrt2)$ of
radius $1/\sqrt2$. For every positive
integral four-tuple $w$ with $a+d=b+c$, we claim that
\begin{equation}\label{geo:eq:comparison-diameter}
 \operatorname{diam}\bigl((S^7,G_0)/S^1_w\bigr)
 =\frac\pi{\sqrt2}.
\end{equation}

Recall that $G_0=\alpha^2+\pi^*g_0$ while the standard unit-sphere
metric on $S^7\subset\C^4$ is $g_{\mathrm{round}}=\alpha^2+\pi^*g_{\mathrm{FS}}$
(with distance $d_{\mathrm{round}}$), so \eqref{geo:eq:twistor-scale}
implies $G_0\le2g_{\mathrm{round}}$. Writing
$e^{itw}\cdot y=(e^{iw_1t}y_1,\ldots,e^{iw_4t}y_4)$, for any
$x,y\in S^7\subset\C^4$ set
\[
 F(t)=\operatorname{Re}
       \sum_{i=1}^4\overline{x_i}e^{iw_it}y_i.
\]
Since all $w_i$ are positive integers, the average of $F$ over
$[0,2\pi]$ is zero. Some $t_0$ therefore satisfies $F(t_0)\ge0$, so
\[
 d_{\mathrm{round}}(x,e^{it_0w}\cdot y)
 =\arccos F(t_0)\le\frac\pi2.
\]
Taking the infimum over the weighted-circle orbit gives
\[
 d_{G_0/S^1_w}([x],[y])\le\sqrt2\,\frac\pi2
 =\frac\pi{\sqrt2}.
\]

For the reverse inequality, take $e_1=(1,0,0,0)$ and $e_2=(0,1,0,0)$ in
$S^7$. We have
${S^1_w e_i=\pi^{-1}([e_i])}$, $i=1,2$,
where $\pi$ is the Hopf projection. For the symplectic form
$dz_1\wedge dz_4-dz_2\wedge dz_3$ in \eqref{eq:cross-symplectic},
the twistor projection sends $[e_1]$ and $[e_2]$ to the quaternionic
lines $\operatorname{span}_{\C}\{e_1,e_4\}$ and
$\operatorname{span}_{\C}\{e_2,e_3\}$, respectively.
These lines are orthogonal and represent antipodal points of
$S^4(1/\sqrt2)$. Because the composite
\[
 (S^7,G_0)\longrightarrow(\CP^3,g_0)
 \longrightarrow S^4(1/\sqrt2)
\]
is distance nonincreasing and constant on each of these two orbits, the
distance between the orbits $S^1_w e_1$ and $S^1_w e_2$ in
$(S^7,G_0)/S^1_w$ is at least
$\pi/\sqrt2$. This proves \eqref{geo:eq:comparison-diameter}.

Finally, applying \eqref{geo:eq:metric-comparison} with $v_*=0$,
comparing curve lengths, and taking infima over the same
weighted-circle orbits gives \eqref{geo:eq:diameter-two-sided}, and hence
\eqref{geo:eq:diameter-asymptotic}. By continuity of diameter under
Gromov--Hausdorff convergence, Theorem~\ref{geo:thm:limit-dimensions}
yields $\operatorname{diam}(Y_L)=\pi/\sqrt2$.
\end{proof}

For each of the three sequences in Section~\ref{geo:sec:GH},
$\|v\|_\infty\to0$ and $\max_i w_i\to\infty$. Propositions
\ref{geo:prop:diameter-asymptotic} and~\ref{geo:prop:universal-bounds}
therefore give
\[
 \operatorname{diam}(X_w,g_w)\longrightarrow\frac{\pi}{\sqrt2},
 \qquad
 \operatorname{Vol}(X_w,g_w)\longrightarrow0.
\]

\subsection{A lower bound under a two-torus symmetry}

\begin{citedtheorem}[{Jiang--Zhang \cite[Theorem~1.2]{geoJZ}}]
Let a compact metric measure space of diameter $D>0$ satisfy the
Riemannian curvature--dimension condition $\operatorname{RCD}^*(0,N)$
for some $1<N<\infty$. Its first positive eigenvalue satisfies
$\lambda_1\ge\pi^2/D^2$.
\end{citedtheorem}

\begin{citedproposition}[{Russo--Swann \cite[Section~2 and Lemma~3.1]{sup:RussoSwann}}]
Let $U,V$ generate a two-torus action preserving a nearly K\"ahler
structure $(\omega,\rho,\widehat\rho)$ on a six-manifold satisfying
\eqref{eq:nk}. For $f=\omega(U,V)$ and $\Delta=d^*d$ one has
\begin{equation}\label{geo:eq:multimoment}
 |df|^2=9\bigl(|U\wedge V|^2-f^2\bigr),\qquad \Delta f=24f.
\end{equation}
\end{citedproposition}

\begin{proposition}\label{geo:prop:symmetric-diameter}
Let $X$ be a compact connected six-orbifold with a nearly K\"ahler
structure $(\omega,\rho,\widehat\rho)$ satisfying \eqref{eq:nk}
and inducing the metric $g$. Suppose that an effective two-torus
preserves $\omega$ and $\rho$ and has two-dimensional principal
orbits. Then
\begin{equation}\label{geo:eq:symmetric-diameter}
 \frac\pi{\sqrt{24}}\le\operatorname{diam}(X,g)\le\pi.
\end{equation}
In particular, these bounds hold for every metric on $X_w$ constructed
in Theorem~\ref{thm:near}.
\end{proposition}
\begin{proof}
Let $U,V$ correspond to a basis of the Lie algebra of the torus.
The identities \eqref{geo:eq:multimoment} are local and hence hold
in orbifold charts. If $f=\omega(U,V)$ were constant, the second
identity would give $f=0$ and the first would give $U\wedge V=0$,
contrary to the dimension of the principal orbits.

Put $D=\operatorname{diam}(X,g)$. Since $\operatorname{Ric}(g)=5g$,
the metric measure space $(X,d_g,\vol_g)$ satisfies
$\operatorname{RCD}^*(0,6)$ by \cite[Theorem~7.10]{geoGKMS}.
Integrating $\Delta f=24f$ gives $\int_X f\,\vol_g=0$.
The function $f$ is Lipschitz and its pointwise slope equals $|df|$
on the regular locus, which has full measure. Combining its Rayleigh
quotient with the Jiang--Zhang bound gives
\begin{equation}\label{geo:eq:sharp-spectral-diameter}
 \frac{\pi^2}{D^2}\le\lambda_1
 \le\frac{\int_X |df|^2\,\vol_g}{\int_X f^2\,\vol_g}=24.
\end{equation}
Thus $D\ge\pi/\sqrt{24}$, and the orbifold Bonnet--Myers theorem
\cite{sup:Borzellino} gives $D\le\pi$.

For the metrics on $X_w$ constructed in Theorem~\ref{thm:near},
$T=\widetilde T/S^1_w$ acts effectively by
Proposition~\ref{sup:natural-torus-orbits}. The action preserves
$\omega$ and $\rho$ by construction and has two-dimensional orbits
where all four coordinates are nonzero. Thus
\eqref{geo:eq:symmetric-diameter} applies.
\end{proof}

\section{A curvature lower bound from the weights}\label{sup:curvature}

\begin{theorem}\label{sup:curvature-bound}
Let $w=(w_1,w_2,w_3,w_4)$ be primitive positive integral weights, and
let $g$ be an orbifold metric on $X_w=\PP(w_1,w_2,w_3,w_4)$ satisfying
\[
 \operatorname{Ric}(g)\ge5g.
\]
In an orthonormal frame on an orbifold chart, set
\[
 |\operatorname{Rm}|^2=\sum_{i,j,k,l=1}^6R_{ijkl}^2.
\]
Then
\begin{equation}\label{sup:curvature-lower-bound}
 \sup_{X_w}|\operatorname{Rm}(g)|^3
 \ge 4\left(\max_iw_i\right)\sum_{i=1}^4\frac1{w_i}.
\end{equation}
\end{theorem}
\begin{proof}
Put $M_w=\max_iw_i$. Proposition~\ref{geo:prop:universal-bounds} gives
\begin{equation}\label{sup:volume-ceiling}
 \operatorname{Vol}(X_w,g)
 \leq\frac{16\pi^3}{15M_w}.
\end{equation}

By Satake's orbifold Gauss--Bonnet theorem
\cite[Theorem~2, p.~482]{sup:Satake} and
Lemma~\ref{sup:characteristic-classes}, the Euler form $e(g)$ satisfies
\[
 \int_{X_w}e(g)=\chi_{\mathrm{ES}}(X_w)
 =\sum_{i=1}^4\frac1{w_i}.
\]
In view of \eqref{sup:volume-ceiling}, it remains to bound the Euler
density pointwise by a multiple of $|\operatorname{Rm}|^3$.
To compute the constant, we express the Pfaffian in terms of the
curvature operator on two-forms.

On an orbifold chart, choose a positively oriented orthonormal frame
$e_1,\ldots,e_6$ with dual coframe $e^1,\ldots,e^6$. Index the fifteen
increasing pairs $A=(i,j)$ ($1\le i<j\le 6$), put $e^A=e^i\wedge e^j$,
and write the curvature matrix on two-forms as
$\mathcal R=(\mathcal R_{AB})=(R_{ijkl})$ for $A=(i,j)$, $B=(k,l)$
with $i<j$ and $k<l$, so that the curvature two-forms
$\Theta_{ij}=\tfrac12\sum_{k,l=1}^6R_{ijkl}e^k\wedge e^l$ satisfy
$\Theta_A=\sum_B\mathcal R_{AB}e^B$.

Define the tensor
$E_{ABC}=*(e^A\wedge e^B\wedge e^C)$ on $(\R^{15})^{\otimes3}$. Direct calculation shows that  its Euclidean norm satisfies $\|E\|^2=90$.

In the Pfaffian expansion
\[
 \operatorname{Pf}(\Theta)
 =\frac{1}{2^3\,3!}\sum_{\sigma\in S_6}
   \operatorname{sgn}(\sigma)\,
   \Theta_{\sigma(1)\sigma(2)}
   \wedge\Theta_{\sigma(3)\sigma(4)}
   \wedge\Theta_{\sigma(5)\sigma(6)},
\]
summing over ordered triples $(A,B,C)$ of increasing pairs cancels the
factor $2^3$ by skew-symmetry of $\Theta_{ij}$, and substituting
$\Theta_A=\sum_B\mathcal R_{AB}e^B$ gives
\[
 *\operatorname{Pf}(\Theta)
 =\frac1{3!}\langle E,\mathcal R^{\otimes3}E\rangle.
\]
Writing $\|\mathcal R\|_{\mathrm{op}}$ for the operator norm on
$\Lambda^2\R^6$, we obtain
\[
 |*\operatorname{Pf}(\Theta)|
 \le\frac16\|\mathcal R\|_{\mathrm{op}}^3\|E\|^2
 =15\|\mathcal R\|_{\mathrm{op}}^3
 \le\frac{15}{8}|\operatorname{Rm}|^3,
\]
where the last inequality follows from
\[
 \|\mathcal R\|_{\mathrm{op}}\le\|\mathcal R\|_{\mathrm{HS}}
 =\left(\sum_{i<j,\ k<l}R_{ijkl}^2\right)^{1/2}
 =\tfrac12|\operatorname{Rm}|.
\]

The Euler form $e(g)=(2\pi)^{-3}\operatorname{Pf}(\Theta)$ therefore
satisfies
\begin{equation}\label{sup:euler-density-bound}
 |e(g)|=(2\pi)^{-3}|*\operatorname{Pf}(\Theta)|
 \le\frac{15}{64\pi^3}|\operatorname{Rm}|^3.
\end{equation}
Combining \eqref{sup:euler-density-bound} with the volume upper bound
\eqref{sup:volume-ceiling} yields
\[
 \sum_{i=1}^4\frac1{w_i}
 \le\int_{X_w}|e(g)|\,\vol_g
 \le\frac{15}{64\pi^3}\cdot\frac{16\pi^3}{15M_w}
       \sup_{X_w}|\operatorname{Rm}|^3
 =\frac{1}{4M_w}\sup_{X_w}|\operatorname{Rm}|^3,
\]
which proves \eqref{sup:curvature-lower-bound}.
\end{proof}

\begin{corollary}\label{sup:curvature-blowup}
Let $w^{(j)}$ be primitive positive integral four-tuples and let $g_j$
be nearly K\"ahler metrics on $X_{w^{(j)}}$ normalized by
\eqref{eq:nk}. Suppose that
\[
 \frac{\max_iw_i^{(j)}}{\min_iw_i^{(j)}}\longrightarrow\infty.
\]
Then
\[
 \sup_{X_{w^{(j)}}}|\operatorname{Rm}(g_j)|\longrightarrow\infty,\qquad
 \sup_{X_{w^{(j)}}}|\operatorname{Weyl}(g_j)|\longrightarrow\infty,
\]
where $\operatorname{Weyl}(g_j)$ denotes the Weyl curvature tensor.
\end{corollary}
\begin{proof}
Each nearly K\"ahler metric satisfies $\operatorname{Ric}(g_j)=5g_j$,
so \eqref{sup:curvature-lower-bound} gives
$\sup|\operatorname{Rm}(g_j)|^3\ge
4\max_i w_i^{(j)}/\min_i w_i^{(j)}\to\infty$. On any six-dimensional
Einstein metric with $\operatorname{Ric}=5g$ (scalar curvature $30$),
the orthogonal curvature decomposition yields
$|\operatorname{Rm}(g_j)|^2=|\operatorname{Weyl}(g_j)|^2+60$, so
$\sup|\operatorname{Weyl}(g_j)|\to\infty$ as well.
\end{proof}

\end{document}